\documentclass[11pt,reqno]{amsart}

\usepackage[T1]{fontenc}
\usepackage[utf8]{inputenc}
\usepackage{lmodern}
\usepackage[margin=1in]{geometry}
\usepackage{microtype}
\usepackage{mathtools,amssymb,amsmath,amsthm}
\usepackage{enumitem}
\usepackage{booktabs,array,needspace}
\usepackage[section]{placeins}
\usepackage{tikz}
\usetikzlibrary{arrows.meta,positioning,fit,calc,decorations.pathmorphing}
\usepackage{url}
\usepackage[hidelinks]{hyperref}
\usepackage{bookmark}
\usepackage{aliascnt}
\theoremstyle{plain}
\newtheorem{theorem}{Theorem}[section]
\newaliascnt{proposition}{theorem}
\newtheorem{proposition}[proposition]{Proposition}
\aliascntresetthe{proposition}
\newaliascnt{lemma}{theorem}
\newtheorem{lemma}[lemma]{Lemma}
\aliascntresetthe{lemma}
\newaliascnt{corollary}{theorem}

\aliascntresetthe{corollary}
\theoremstyle{definition}
\newaliascnt{definition}{theorem}
\newtheorem{definition}[definition]{Definition}
\aliascntresetthe{definition}
\theoremstyle{remark}
\newaliascnt{remark}{theorem}
\newtheorem{remark}[remark]{Remark}
\aliascntresetthe{remark}
\usepackage[capitalise,nameinlink,noabbrev]{cleveref}
\numberwithin{equation}{section}

\newcommand{\R}{\mathbb R}
\newcommand{\Z}{\mathbb Z}
\newcommand{\Pp}{\mathbb P}
\newcommand{\Ee}{\mathbb E}
\newcommand{\1}{\mathbf 1}
\newcommand{\PPP}{\operatorname{PPP}}
\newcommand{\Law}{\mathcal L}
\newcommand{\dist}{\operatorname{dist}}
\newcommand{\cF}{\mathcal F}
\newcommand{\cH}{\mathcal H}
\newcommand{\cP}{\mathcal P}
\newcommand{\cW}{\mathcal W}
\newcommand{\cN}{\mathcal N}
\newcommand{\cS}{\mathcal S}
\newcommand{\cG}{\mathcal G}
\newcommand{\cA}{\mathcal A}
\newcommand{\II}{\mathcal I}
\newcommand{\dd}{\,\mathrm d}
\newcommand{\lc}{\lambda_c^{\mathrm G}}
\newcommand{\Rob}{\mathsf R}
\newcommand{\prin}{\cP^{*}}
\newcommand{\cE}{\mathcal E}

\providecommand{\N}{\mathbb N}

\providecommand{\ind}{\mathbf 1}

\providecommand{\F}{\mathcal F}

\providecommand{\diam}{\operatorname{diam}}

\begin{document}
\title{Survival, propagation, and herd immunity in Brownian SIR epidemics}
\author{Amir Sepehri}
\email{sepehri@alumni.stanford.edu}
\author{Mehdi Afshar}
\address{Department of Mathematics and Statistics, IAUZ}
\email{mehdi.afshar@iau.ac.ir}
\renewcommand{\subjclassname}{\textup{2020} Mathematics Subject Classification}

\begin{abstract}
In the Brownian SIR model of Grimmett and Li, susceptible particles initially form a Poisson process of intensity $\lambda$ in $\R^d$, $d\ge2$, with one infectious particle at the origin. All move as independent Brownian motions. Infectious particles instantly infect susceptible particles within distance $r$ and are removed at rate $\alpha$. We answer a question of Grimmett: at every positive density the probability of infinitely many infections tends to one as $\alpha\downarrow0$.

We also prove herd immunity at all densities except the percolation threshold of the Gilbert graph: with probability tending to one as $\alpha\downarrow0$, infinitely many particles are infected while a positive, rate-dependent density of particles is protected from infection. Below the threshold, infectious particles are eventually confined between two linearly growing spheres. Above it, for each protected particle and finite horizon, every finite subpopulation containing a suitable finite set leaves the particle uninfected through that horizon.
\end{abstract}
\maketitle

\section{Introduction}\label{sec:intro}

Grimmett and Li~\cite{GrimmettLi} introduced the following model of an epidemic in a moving population. Susceptible particles start at the points of a homogeneous Poisson process of intensity $\lambda>0$ in $\R^d$, and one infectious particle, the root, starts at the origin. All particles move as independent standard Brownian motions, whatever their state. An infectious particle infects a susceptible one as soon as their distance is at most $r>0$, and each infected particle is removed at the first ring of its own rate-$\alpha$ Poisson clock after infection. A newly infected particle can transmit at once, so a single encounter can infect a whole connected cluster of susceptible particles at one instant.

On a lattice the analogous model has been studied by Dauvergne and Sly~\cite{DauvergneSlySIR}. There, arbitrarily many particles may share a site, but transmission happens only between particles at the same site. Clusters of simultaneous infections are then finite at every density. In the continuum they need not be. The graph that joins particles at distance at most $r$ is a Gilbert graph, and above its critical intensity $\lc(d,r)$ it has an infinite component. One encounter can then infect infinitely many particles at the same time. Grimmett and Li observed that this possibility makes the construction of the epidemic on the full infinite population nontrivial. Grimmett asked whether, in dimensions $d\ge2$, infinitely many particles can be infected with positive probability when the removal rate is sufficiently small~\cite[Question~6.1(ii)]{GrimmettProblems}. This notion of survival can be formulated without first constructing a complete epidemic history. Below the threshold, at a fixed positive removal rate, it agrees almost surely with survival in time, meaning that infectious particles are present at all times (\cref{subsec:every-survivor}).

\subsection*{Survival}
Our first result gives a positive answer to Grimmett's question. Let $N_\alpha$ be the number of distinct particles ever infected; \cref{subsec:solutions} explains how $N_\alpha$ is defined without first constructing the epidemic for all time. \Cref{thm:main} states that, for every $d\ge2$ and every $\lambda,r>0$,
\[
 \Pp(N_\alpha=\infty)\longrightarrow1\qquad(\alpha\downarrow0).
\]
The density is arbitrary, and in particular may equal the critical density. Hartarsky and Lichev~\cite{HartarskyLichev} proved extinction in dimension one, which settles the other part of Grimmett's question. The proof yields survival for all sufficiently small positive removal rates without relying on monotonicity of the survival probability in \(\alpha\), which remains an open question.

\subsection*{What a surviving epidemic leaves behind}
On the lattice, Dauvergne and Sly proved that at small removal rate, on an event whose probability tends to one as the rate tends to zero, the epidemic survives, its infectious particles are eventually confined to an annulus between two linearly growing spheres, and a positive density of the particles in the inner ball are still susceptible at the observation time~\cite[Theorem~1.3]{DauvergneSlySIR}. Their proof also produces permanently susceptible particles~\cite[Lemma~8.1(3), Proposition~8.3]{DauvergneSlySIR}. This is herd immunity: the infection dies out locally before it has reached everyone.

We prove herd immunity at every density $\lambda\ne\lc(d,r)$ (\cref{thm:noncritical-herd}). With probability tending to one as $\alpha\downarrow0$, infinitely many particles are infected, and the number of protected particles in the ball of radius $c_\alpha t$, divided by $t^d$, has lower limit at least $b_\alpha>0$. Below the threshold the protected particles are never infected. Above it, for each protected particle and each finite time horizon, there is a finite set of original particles containing the root and that particle such that it remains uninfected through the horizon in every finite subpopulation containing this set.

Below the threshold we obtain a fuller picture. Each of the following conclusions holds with probability arbitrarily close to one when the removal rate is sufficiently small. The largest distance $R(t)$ from the origin reached by infection up to time $t$ grows linearly, and the number of distinct particles infected by time $t$ is of order $t^d$ (\cref{thm:growth}). The growth constants can be chosen uniformly over an interval of small positive removal rates. We also prove, with probability tending to one as $\alpha\downarrow0$, that the epidemic never dies out and its infectious particles are eventually confined to an annulus between two linearly growing spheres, with a positive density of never-infected particles inside the inner sphere (\cref{thm:active-annulus}). Further geometric estimates and the dependence of the constants on the removal rate are described in \cref{sec:results-scales} and Appendix~\ref{app:notation}.

These high-probability conclusions are not established on the whole survival event. At any fixed positive removal rate below the threshold, however, we prove weaker bounds that hold almost surely whenever the epidemic survives (\cref{thm:tlogt,prop:radius-lower,prop:radius-log}). The number of infectious particles tends to infinity, at least of order $t\log t$ particles are infected by time $t$, and the radius of the infected region grows at least logarithmically.

The critical density is excluded from herd immunity, though not from survival. The reason is explained in \cref{sec:strategy}: each of our two mechanisms of protection uses a strict inequality between $\lambda$ and $\lc$.

\subsection*{Depletion, shelter and clearance}
Why should a growing epidemic leave anyone uninfected? Infection spreads only through particles that have not yet been removed. If the infection removes most potential carriers near a point before that point is reached, the few remaining carriers may be unable to bring infection there. Both of our proofs of herd immunity follow this idea in three steps.
\begin{enumerate}[label=\textup{(\arabic*)},leftmargin=2.2em,itemsep=0.15em]
\item \emph{Deplete} the particles that could carry infection, by infecting them early and allowing their removal clocks to ring.
\item \emph{Shelter} a designated susceptible particle while depletion is in progress.
\item \emph{Clear}: control the probability that the sparse residual population carries infection to the designated particle afterwards.
\end{enumerate}
Step~(3) is the same in both regimes. It is a theorem about a sparse collection of independent Brownian particles with independent clocks, around a ball kept free of additional particles during a finite time window. The relevant scale of sparsity is suggested by diffusion: during one infectious lifetime, of length of order $\alpha^{-1}$, a Brownian particle typically moves a distance of order $\alpha^{-1/2}$, corresponding to a spatial volume of order $\alpha^{-d/2}$. For a ball of radius $M$, if the number of particles within each distance $jM$, $j\ge1$, of its center is at most a small constant times $\alpha^{d/2}(jM)^d$, then, outside an event of small probability, infection carried by these particles cannot persist locally for long and cannot cross into the ball in a short time (\cref{sec:strategy}). What differs between the two regimes is how we deplete the population and shelter a susceptible particle.

Below the threshold, depletion is produced as the infection spreads outward. We divide space into cubes of side length $L$, called blocks. The proof identifies blocks in which the arrival of infection produces large groups of infectious particles in a short time. These groups infect other potential carriers in the surrounding regions. Subsequent removals help leave a sparse population capable of carrying infection. The proof also controls the contribution of the regions where the required propagation and covering conditions fail.

Above the threshold, depletion relies instead on the presence of an infinite connected component. We use a reservoir of particles whose clocks have no removal marks during a long initial interval. For sufficiently small removal rates, their intensity remains above the percolation threshold. When the infectious root encounters an infinite component of this reservoir, every member of the component can be reached at that instant by a finite chain of contacts. The absence of removal marks keeps the infected members infectious until the end of the interval. For other particles that encounter these infectives and have suitable later removal marks, finite chains of contacts give certificates of removal by a prescribed time. Thus depletion above the threshold does not require a progressively advancing infection front.

Neither confinement of the infectious particles to an annulus nor an estimate on late infectious visits implies herd immunity by itself. These estimates say that the front eventually leaves a region; they say nothing about which particles were infected while it passed. To find particles that are never infected, one must protect them during the passage, and this is the purpose of step~(2). Below the threshold we prepare \emph{refuges}: rare local configurations around a single susceptible particle, in which the particles that could reach it are infected, removed or moved away, while the front still crosses the surrounding region. Above the threshold we prepare a locally isolated susceptible particle at a possible time of activation of the reservoir. Its path stays near a fixed center throughout a finite preparation interval, and with high conditional probability no other particle enters a surrounding ball during that interval. The interval extends beyond the time by which the required removals have taken place.

\subsection*{Construction of the epidemic on the full population}
Defining the epidemic on a finite set of particles presents no fundamental difficulty. For the entire infinite population in $\R^d$, however, it is not clear in advance that the paths and clocks determine a unique epidemic history. We formulate survival through explorations stopped when a prescribed number of distinct particles has been infected, and protection through epidemics on finite subpopulations, without assuming the existence of a complete history. \Cref{subsec:solutions} makes these formulations precise.

Below the percolation threshold, we construct a complete history with finitely many infections on every bounded time interval and establish uniqueness among locally finite causal histories in Section~9. In~\cite{PaperII}, we establish stronger well-posedness results below the threshold and at sufficiently high densities, including uniqueness among all causal histories, finite determination and strong Markov dynamics. The proofs in the present paper do not rely on these results. Well-posedness at intermediate supercritical densities remains open.

\subsection*{Relation to the lattice model and to competing growth}
The survival argument compares an exploration of the epidemic on the blocks with an auxiliary two-color growth process, the Sidoravicius--Stauffer percolation~\cite{SidoraviciusStauffer}. In the comparison, red blocks certify actual infections, and blocks failing prescribed local propagation tests serve as seeds for the competing blue color. We use the encapsulation theorem of Dauvergne and Sly~\cite{DauvergneSlySpread,DauvergneSlySIR}, which controls the spread of blue from sparse seeds. The block construction adapts their trajectory allocation, and our depletion and clearance strategy below the threshold follows theirs~\cite{DauvergneSlySIR}. Several of their steps rely on features of the lattice and do not transfer to the continuum:
\begin{itemize}[leftmargin=1.5em,itemsep=0.15em]
\item Below the threshold an instantaneous cascade can still cross several blocks, and the epidemic itself decides which block first sees each Brownian path. We use a stopped allocation of paths to blocks that produces independent Poisson collections of marked trajectories, called block sources, without assuming that the epidemic exists for all time (\cref{thm:source-decomp}).
\item Transmission happens within a distance rather than at a common site. To estimate the number of distinct particles that meet an infectious path in a local time window of length $T$, we divide the expected total occupation time near that path by an upper bound on the expected occupation time after a first contact, of order $\log T$ (\cref{sec:strategy}).
\item In dimensions $d\ge4$ the resulting number of particles that relay infection across a block face, of order $L^2/(\log L)^C$, is sufficient for propagation but too small for depletion. We therefore start local outbreaks in disjoint smaller boxes within a block and apply our own growth theorem to them. In blocks meeting the additional conditions needed for depletion, this produces infected cohorts of order $L^d$ particles.
\item Dauvergne and Sly locate a permanently susceptible particle in each successful block~\cite[Lemma~8.1(3), Proposition~8.3]{DauvergneSlySIR}. Our protected particles are instead produced by the refuges described above, and the clearance step is a continuous-time estimate for chains of transmissions, including simultaneous cascades.
\end{itemize}
The depletion mechanism using an infinite contact component above the threshold has no counterpart in the lattice model, where clusters of simultaneous infections are finite.

Strictly above the threshold, our activation lemma applies the integer-time encounter estimate of Sinclair and Stauffer~\cite[Theorem~1.2]{SinclairStaufferMobile} for a mobile Poisson population to the long-lived reservoir; see also~\cite[proof of Theorem~1.6]{PeresSinclairSousiStauffer}. Tracing finite contact paths from the root then gives a shorter proof of the survival limit in that regime. The block construction is needed at and below the threshold. Gracar~\cite[Theorem~A]{GracarBrownianSIS} proves survival and positive speed below the threshold for a Brownian SIS model, in which particles recover, only while isolated, and can be reinfected. For infection without removal on the lattice, Kesten and Sidoravicius proved linear spread and a deterministic shape at equal jump rates~\cite{KestenSidoraviciusSpread,KestenSidoraviciusShape}, and Dauvergne and Sly treated unequal jump rates~\cite{DauvergneSlySpread}. Below the threshold, the upper bound on the spread of our epidemic comes from the estimate of Hartarsky and Lichev for Brownian infection without removal~\cite[Appendix~A]{HartarskyLichev}.

\subsection*{Organization}
\Cref{sec:results} defines the model, the notions of history used throughout, and states the results. \Cref{sec:strategy} describes the proofs. Sections~\ref{sec:prelim}--8 prove survival: \cref{sec:survival} sets up the block exploration and gives the survival argument, assuming three inputs whose proofs occupy Sections~6--8. Section~9 proves cumulative growth below the threshold. Section~10 proves the clearance theorem, and Sections~11 and~12 prove herd immunity below and above the threshold. Section~13 proves the bounds on every survivor, and Section~14 discusses open questions. Sections~12 and~13 use neither the block sources nor the competing-growth comparison.

\section{Model and results}\label{sec:results}

\subsection{Particles, contacts and clocks}\label{subsec:model}
Let $\Xi$ be a homogeneous Poisson process of intensity $\lambda>0$ on $\R^d$. Label its points $x_1,x_2,\ldots$ by a fixed measurable enumeration of the initial positions, and add the root, labelled $0$, at $x_0=0$. For each label $i$ let
\[
 X_i(t)=x_i+B_i(t),\qquad t\ge0,
\]
where the $B_i$ are independent standard Brownian motions (generator $\frac12\Delta$), independent of $\Xi$. Every particle follows its path from time zero, whatever its state. We write $|\cdot|$ for the Euclidean norm and $|\cdot|_\infty$ for the maximum norm.

The Gilbert graph on $\Xi$ joins distinct points at distance at most $r$. Its critical intensity is
\[
 \lc(d,r)=\inf\{u>0:\Pp_u(\text{the Gilbert graph on }\Xi\text{ has an unbounded component})>0\},
\]
where $\Pp_u$ is the homogeneous Poisson law of intensity $u$; the root plays no role here. By dilation, $\lc(d,r)=r^{-d}\lc(d,1)$. We call $\lambda<\lc$ the subcritical and $\lambda>\lc$ the supercritical regime.

The root is infectious at time zero. An infectious particle infects every susceptible particle within distance $r$ at that instant, and newly infected particles transmit at once: at each transmission time, including time zero, every particle reachable by a finite chain of such contacts is infected.

Removal uses the same clocks in every construction below. Attach to the labels independent rate-$\alpha$ Poisson processes $Q_i$ on $(0,\infty)$, independent of the positions and paths. A particle infected at time $s$ is removed at its first subsequent ring,
\begin{equation}\label{eq:own-death}
 D_i(s)=\inf\{u>s:u\in Q_i\},\qquad D_i(\infty)=\infty,
\end{equation}
and is infectious on $[s,D_i(s))$. Removal is permanent. The waiting time from infection to removal is exponential of mean $1/\alpha$ in finite and infection-stopped histories~\cite[Section~2.4]{GrimmettLi}. For $\alpha=0$ put $Q_i=\varnothing$ and $D_i(s)=\infty$. We write $b_i$ for the infection time of particle $i$, with $b_i=\infty$ if it is never infected. The finite-population epidemics and the infinite-volume histories below are constructed on these original paths and clocks $(X_i,Q_i)_i$. The survival argument of \cref{sec:survival} works instead on a \emph{sewn} input, in which the unused future of certain labels is replaced by an independent stream; its stopped laws agree with those of the original input (\cref{prop:sewing}), and conclusions are transferred through these laws.

\subsection{Four descriptions of the epidemic}\label{subsec:solutions}
On a finite population the rule above defines the epidemic: there are finitely many events, and they are processed in the order in which they occur. In infinite volume it is not clear that the paths and clocks determine the infection times. Above $\lc$ a contact can infect infinitely many particles at one instant, and for $\alpha>0$ adding particles can prevent an infection, because an earlier infection brings an earlier removal. We therefore formulate each result through a description that does not presuppose more than is known in its regime. There are four of them.

\emph{Infection-stopped histories.} Fix an integer $m\ge1$. The \emph{$m$-stopped history} is the epidemic on the original paths and clocks, tested against every original particle and processed chronologically. Between event times all particles move along their paths; an infected particle is removed at the first ring of its clock after its infection; and an infectious particle infects every susceptible particle that comes within distance $r$ of it. The infections occurring at one event time form a set, possibly infinite, of particles reached by finite contact chains from particles already infectious at that time. They are processed one at a time, in a fixed measurable causal order of these finite chains in which a particle is infected only after a particle that infects it (Appendix~\ref{app:measurability}). The history stops at the first step at which $m$ distinct labels have been infected, and runs for all time if this never happens. Thus an infinite simultaneous outbreak at time $t$ attains at time $t$ every cutoff $m$ that was not attained before $t$, while the cutoffs attained earlier keep their earlier times. If all infectious particles are removed before $m$ labels are infected, the count stays below $m$ forever. For $m<m'$, the $m$-stopped history is the part of the $m'$-stopped history up to its $m$th infection (\cref{lem:stopped-records}). Let $N_\alpha$ be the number of distinct labels infected in the union of these histories, so that $N_\alpha\ge m$ exactly when the $m$-stopped history attains its cutoff, and
\begin{equation}\label{eq:theta-def}
 \Theta_{d,\lambda,r}(\alpha)=\Pp(N_\alpha=\infty).
\end{equation}
Thus $N_\alpha=\infty$ means that every finite cutoff is attained. In any complete history on the same paths and clocks that is contact-complete and exactly causal (see below), every stopped history is an initial part, so this says exactly that infinitely many distinct particles are ultimately infected (\cref{lem:stopped-records}). This is a statement about the number of infections. Its equivalence with survival in time, that infectious particles exist at all times, is established only below the threshold at a fixed positive removal rate (\cref{subsec:every-survivor}); the existence of an all-time history alone does not give it. The same lemma shows that $N_\alpha<\infty$ exactly when the epidemic has a complete realization with finitely many infected particles. Survival (\cref{thm:main}) is stated for $N_\alpha$.

\emph{Finite populations.} A \emph{finite core} is a finite set $D$ of original labels containing the root. Let $T_i(D)$ be the infection time of $i$ in the epidemic run on the particles of $D$ alone, with $T_i(D)=\infty$ if $i\notin D$ or $i$ is not infected there. A sequence of finite cores is \emph{cofinal} if it eventually contains every finite set of labels; nested exhausting sequences are cofinal. Define
\begin{equation}\label{eq:robust-label}
\Rob_i=\bigcap_{m\ge1}\ \bigcup_{\substack{F\ni0,i,\ F\text{ finite}}}\ \bigcap_{\substack{D\supseteq F,\ D\text{ finite}}}\{T_i(D)>m\}.
\end{equation}
In words, $\Rob_i$ says that for every time horizon $m$ there is a finite set $F$ of original particles, containing the root and $i$, such that $i$ is not infected by time $m$ in the epidemic run on any finite population of original particles containing $F$. The condition is inclusion of $F$, not the size of the population, and $F$ may depend on the horizon. We say that $i$ is \emph{robustly protected}. The event is measurable because there are countably many finite cores. It implies $T_i(D_n)\to\infty$ along every cofinal sequence. This is an exact statement about large finite subpopulations of the original population. It says nothing about particles inserted from outside that population, and it does not require the infinite-volume epidemic to exist. These population cutoffs are different from the infection-count cutoffs above.

\emph{The subcritical physical history.} For $\lambda<\lc(d,r)$ and every fixed $\alpha\ge0$, the original epidemic has almost surely a complete locally finite causal history (as defined below), unique among locally finite causal histories on the same paths and clocks; for each finite horizon it is reproduced by every finite core containing a certain finite set of particles (Section~9). Below the threshold, $\Rob_i$ is therefore equivalent to $b_i=\infty$. The growth, annulus and every-survivor results are statements about this history.

\emph{Causal histories.} Above the threshold, a construction of the epidemic in infinite volume is not available throughout the regime. A complete history assigns an infection time $b_i\in[0,\infty]$ to every label, with $b_0=0$, and makes $i$ infectious on $[b_i,D_i(b_i))$. It is \emph{contact-complete} if, whenever an infectious particle is within distance $r$ of a particle $j$ at time $u$, then $b_j\le u$. A \emph{transmission chain} to $(j,v)$ is a finite sequence of labels $0=i_0,i_1,\ldots,i_k=j$ and times $0=t_0\le t_1\le\cdots\le t_k\le v$ such that, for $1\le m\le k$, the particle $i_{m-1}$ is infectious throughout $[t_{m-1},t_m]$ and within distance $r$ of $i_m$ at time $t_m$, the particle $i_m$ is infectious at time $t_m$, and, in a final waiting segment, $j$ is infectious throughout $[t_k,v]$. Infectious intervals are closed at infection and open at removal. Labels may repeat, several steps may occur at the same time, and a step may pass through a particle infected earlier. The history has \emph{exact finite ancestry}, or is \emph{exactly causal}, if every finite $b_j$ is reached by a transmission chain to $(j,b_j)$; for such a chain the final waiting segment is degenerate. We call a contact-complete complete history with exact finite ancestry, on the original paths and clocks, a \emph{causal history}, as in~\cite{PaperII}. In the supercritical regime we show that a designated subfamily of the robustly protected particles, of positive density, escapes infection in every causal history, whenever one exists (\cref{thm:noncritical-herd}).

\begin{table}[htb]
\centering\small
\begin{tabular}{@{}>{\raggedright\arraybackslash}p{0.33\textwidth}>{\raggedright\arraybackslash}p{0.6\textwidth}@{}}
\toprule
Result & Description of the epidemic \\
\midrule
Survival, \cref{thm:main} & infection-stopped histories, through $N_\alpha$ \\
Growth and annulus, \cref{thm:growth,thm:active-annulus} & the subcritical physical history \\
Herd immunity, \cref{thm:noncritical-herd} & finite populations ($\Rob_i$); below $\lc$ also the physical history; above $\lc$ also every causal history, for a designated subfamily \\
Every survivor, \cref{thm:tlogt,prop:radius-lower,prop:radius-log} & the subcritical physical history \\
\bottomrule
\end{tabular}
\caption{Which description of the epidemic each result uses.}
\label{tab:solutions}
\end{table}

\subsection{Survival}

\begin{theorem}[Small-removal survival]\label{thm:main}
For every $d\ge2$ and every $\lambda,r>0$,
\begin{equation}\label{eq:main-limit}
 \lim_{\alpha\downarrow0}\Theta_{d,\lambda,r}(\alpha)=1.
\end{equation}
\end{theorem}

Equivalently, for every $\delta\in(0,1)$ there is $\alpha_0>0$ such that
\begin{equation}\label{eq:main-interval}
 \Theta_{d,\lambda,r}(\alpha)\ge1-\delta
 \quad\text{for every }0<\alpha<\alpha_0.
\end{equation}
The proof gives the whole interval directly, with a block scale that depends on $\delta$ but not on $\alpha$, and does not assume that $\Theta$ is monotone in $\alpha$.

\subsection{Growth below the threshold}\label{subsec:growth}
For the physical history let $\II_t$ be the set of labels infectious at time $t$, and
\[
 \cA(t)=\{X_i(t):i\in\II_t\}
\]
the current infectious positions. We distinguish this set from three cumulative observables:
\begin{align}\label{eq:intro-observables}
 H(t)&=\overline{\bigcup_{0\le s\le t}\{X_i(s):i\in\II_s\}},\nonumber\\
 R(t)&=\sup\{|x|:x\in H(t)\},&
 N(t)&=\#\{i:b_i\le t\}.
\end{align}
Thus $H(t)$ records the positions visited during infectious lifetimes, $R(t)$ is their largest distance from the origin, and $N(t)$ counts the particles infected by time $t$, including those since removed.

For a spatial lower bound we use blocks $B_z=Lz+[-L/2,L/2]^d$, $z\in\Z^d$, at a scale $L$, and put $\eta=1/20$. Let
\begin{equation}\label{eq:visited-blocks-combined}
 V_L(t)=\{z\in\Z^d:\dist_\infty(H(t),B_z)\le\eta L\},
\end{equation}
where $\dist_\infty$ is the distance between sets in the maximum norm. For $A\subset\Z^d$, let $[A]$ be $A$ together with all finite nearest-neighbor components of $\Z^d\setminus A$. The \emph{filled block trace} is
\begin{equation}\label{eq:filled-trace}
 F_L(t)=\bigcup_{z\in[V_L(t)]}B_z.
\end{equation}
Filling adds the finite holes among the visited blocks, so a point of $F_L(t)$ can lie in a block that infection never visited; \cref{sec:results-scales} returns to this.

\begin{theorem}[Cumulative growth below initial percolation]\label{thm:growth}
Fix $d\ge2$, $r>0$, and $0<\lambda<\lc(d,r)$. For every $\delta\in(0,1)$ there exist $L<\infty$, $\alpha_0>0$, and deterministic constants $0<c_1<c_2<\infty$, $0<c_3<c_4<\infty$, chosen before $\alpha$, such that for each $0<\alpha<\alpha_0$ there is an event $\cG_\alpha$ satisfying
\begin{equation}\label{eq:dynamics-prob}
 \Pp(\cG_\alpha)\ge1-\delta.
\end{equation}
On $\cG_\alpha$ the epidemic has a complete locally finite physical history, independent of the exploration grid, and for all sufficiently large $t$,
\begin{equation}\label{eq:dynamics-main}
 c_1t\le R(t)\le c_2t,\qquad c_3t^d\le N(t)\le c_4t^d,
\end{equation}
and the filled block trace of \eqref{eq:filled-trace} satisfies
\begin{equation}\label{eq:dynamics-filled}
 B(0,c_1t)\subset F_L(t)\subset B(0,c_2t).
\end{equation}
Here $B$ denotes an open Euclidean ball, and $N(t)<\infty$ at every finite time. The event $\cG_\alpha$ depends on $\alpha$; the scale $L$ and the constants do not.
\end{theorem}

The upper bounds hold almost surely, at every fixed $\alpha$: they come from the estimate of Hartarsky and Lichev for infection without removal~\cite[Appendix~A]{HartarskyLichev}, which we extend to the root's finite initial cluster (Section~9). The lower bounds count distinct particles infected by the epidemic itself.

\subsection{The active annulus and herd immunity below the threshold}\label{subsec:active-result}
For a Borel set $A\subset\R^d$ let
\[
 S_t^\infty(A)=\#\{i\ge1:b_i=\infty,\ X_i(t)\in A\}
\]
be the number of never-infected particles in $A$ at time $t$.

\begin{theorem}[Active infection annulus and herd immunity]\label{thm:active-annulus}
Fix $d\ge2$, $r>0$, and $0<\lambda<\lc(d,r)$.
For every sufficiently small $\alpha>0$ there are deterministic constants
$0<c_\alpha<C_\alpha<\infty$ and $b_\alpha>0$, and a measurable event
$\mathsf A_\alpha$ of the original labelled epidemic, with
$\Pp(\mathsf A_\alpha)\to1$ as $\alpha\downarrow0$.
On $\mathsf A_\alpha$ the infectious set $\cA(t)$ is nonempty at every
$t\ge0$. For all sufficiently large real $t$,
\begin{equation}\label{eq:main-active-annulus}
 \cA(t)\subset B(0,C_\alpha t)\setminus\overline B(0,c_\alpha t).
\end{equation}
On the same event,
\begin{equation}\label{eq:main-permanent-density}
 \liminf_{t\to\infty}\frac{S_t^\infty(B(0,c_\alpha t))}{t^d}\ge b_\alpha .
\end{equation}
\end{theorem}

Since the inner ball has volume proportional to $t^d$, \eqref{eq:main-permanent-density} gives a positive lower density of never-infected particles behind the front. The speeds and the density bound may depend on $\alpha$, and all three conclusions hold on one event at that rate.

\subsection{Herd immunity away from the threshold}

\begin{theorem}[Robust herd immunity away from the initial percolation threshold]\label{thm:noncritical-herd}
Fix $d\ge2$, $r>0$, and $\lambda>0$ with $\lambda\ne\lc(d,r)$. For every sufficiently small $\alpha>0$ there are deterministic $c_\alpha,b_\alpha>0$ and measurable original-input events $\mathsf H_\alpha$ with $\Pp(\mathsf H_\alpha)\to1$ as $\alpha\downarrow0$, such that on $\mathsf H_\alpha$,
\[
N_\alpha=\infty,\qquad
\liminf_{t\to\infty}t^{-d}\#\{i\ne0:\Rob_i,\ X_i(t)\in B(0,c_\alpha t)\}\ge b_\alpha.
\]
If $\lambda<\lc(d,r)$, the event can also satisfy the nonempty active-annulus conclusion of \cref{thm:active-annulus}, with the same inner radius coefficient. In the strictly supercritical regime the robustly protected labels contain a subfamily attaining the same lower bound whose members escape infection in every causal history, whenever such histories exist.
\end{theorem}

Below the threshold, $\Rob_i$ is the event $b_i=\infty$, and the theorem is the herd-immunity part of \cref{thm:active-annulus} combined with survival. Above the threshold, \cref{thm:noncritical-herd} does not assert that the epidemic exists in infinite volume. It asserts that each robustly protected particle $i$ has the following property: for every finite horizon $U$ there is a finite set $F_U$ of original labels such that $i$ is uninfected through $U$ in the epidemic run on every finite set of original labels containing $F_U$. It also asserts that a designated subfamily of these particles, attaining the same density bound, escapes infection in every causal history that may exist; it does not identify every robustly protected particle with a particle protected in every causal history. Nothing is asserted about particles inserted from outside the original population. At the critical density only survival is proved.

\subsection{Every subcritical survivor}\label{subsec:every-survivor}
The preceding growth and annulus results hold on favorable events whose probability tends to one as $\alpha\to0$. At a fixed removal rate, the whole survival event can be studied directly, with weaker conclusions. Fix $0<\lambda<\lc(d,r)$ and $\alpha>0$, and consider the physical history. Let $J(t)$ be the number of infectious particles at time $t$, $\zeta=\inf\{t:J(t)=0\}$ the extinction time, and
\[
 \cS_\infty=\{\zeta=\infty\}.
\]
On $\cS_\infty$, $J(t)\to\infty$ almost surely (Section~13).

Three survival events appear: $\{N_\alpha=\infty\}$, $\cS_\infty$, and the event $\{N(\infty)=\infty\}$ that the physical history infects infinitely many particles. Below the threshold and at a fixed $\alpha>0$ they agree up to null events. The physical history is a complete contact-complete history with exact finite ancestry, so $N_\alpha=N(\infty)$ by \cref{lem:stopped-records}. If $\zeta<\infty$, no infection occurs after $\zeta$, and $N(\infty)=N(\zeta)<\infty$ by local finiteness. If $N(\infty)<\infty$, each of the finitely many infected particles is removed after an almost surely finite time, so $\zeta<\infty$. Put
\begin{equation}\label{eq:q-extinction}
 p_d=\Pp\left(\sup_{0\le s\le1}|W_s|\le\tfrac18\right)>0,
 \qquad
 q=p_d(1-e^{-\alpha r^2})e^{-C_d\lambda r^d}\in(0,1),
 \qquad b=-\log q,
\end{equation}
where $W$ is a standard Brownian motion and $C_d$ is a dimensional constant bounding the unit-density Brownian visitor intensity of $B(0,9r/8)$ through time $r^2$, divided by $r^d$ (Section~13). At a stopping time of the direct chronological infection record of Section~13 at which exactly $k\ge1$ particles are infectious, $q^k$ bounds from below the conditional probability, given that record, that the epidemic dies out within time $r^2$. This is not a bound conditional on additional information about the susceptible population.

\begin{theorem}[At least $T\log T$ infections on every survivor]\label{thm:tlogt}
Almost surely on $\cS_\infty$,
\begin{equation}\label{eq:logarithmic-growth}
 \liminf_{T\to\infty}
 \frac{\int_0^T J(s)\,ds}{T\log(T/r^2)}\ge\frac1b,
 \qquad
 \liminf_{T\to\infty}
 \frac{N(T)}{T\log(T/r^2)}\ge\frac\alpha b>0.
\end{equation}
These are unconditional physical-law statements restricted to survival;
they do not assume the earlier favorable growth event.
\end{theorem}

\begin{proposition}[Spatial lower bounds on all survival]\label{prop:radius-lower}
There are deterministic positive constants such that, almost surely on
$\cS_\infty$ and for all sufficiently large $T$,
\begin{equation}\label{eq:survival-radius}
 R(T)\ge
 \begin{cases}
 c\sqrt{T\log(T/r^2)},&d=2,\\
 c\bigl(\log(T/r^2)\bigr)^{1/(d-2)},&d\ge3.
 \end{cases}
\end{equation}
\end{proposition}

The next result concerns the event $\{N(\infty)=\infty\}$ that infinitely many particles are infected. On this event the physical history has a live particle at each finite time.

\begin{proposition}[Repeated excursions of a live particle]\label{prop:radius-log}
For every fixed $\alpha>0$,
\[
 \Pp\!\left(\{N(\infty)=\infty\}\cap
 \left\{\liminf_{t\to\infty}\frac{R(t)}{\log(t/r^2)}
                    <\frac{1}{\sqrt{2\alpha}}\right\}\right)=0 .
\]
The coefficient uses coordinate Brownian variance $t$. The assertion applies
also at rates for which the survival event has probability zero.
\end{proposition}

These bounds are far from the linear growth of \cref{thm:growth}. Whether linear growth, or the annulus of \cref{thm:active-annulus}, holds on the whole survival event at a fixed removal rate is open.

\subsection{Constants, scales and two quantitative estimates}\label{sec:results-scales}
\Cref{tab:regimes} summarizes the regimes. Two kinds of constants appear. In \cref{thm:main,thm:growth} the block scale $L$ and the growth constants are chosen from the error tolerance $\delta$, before $\alpha$, and then work for every rate in an interval $(0,\alpha_0)$. Only the favorable event depends on $\alpha$. In \cref{thm:active-annulus,thm:noncritical-herd} the speeds and the density bound depend on $\alpha$. Below the threshold this is because the block scale itself is tied to the rate.

The reason is visible in the last-visit estimate behind \cref{thm:active-annulus}. Let $\tau_z$ be the time at which the exploration of \cref{sec:survival} first colors the block $B_z$, and let $\Upsilon_z$ be the last time an infectious particle is in $B_z$. Section~11 shows that, at unit range and for rates in the window
\[
 L^{-(d+4)}\le\alpha\le2^{d+4}L^{-(d+4)},
\]
a strengthened favorable event $\mathcal E_\alpha$ of the block construction, of probability tending to one, satisfies, for every $p>0$,
\[
 \Pp\bigl(\mathcal E_\alpha\cap\{\Upsilon_z>\tau_z+u\}\bigr)\le C_p(1+u)^{-p}
\]
uniformly in $z\in\Z^d$ and $u\ge1$. Every small rate is covered by taking $L=\lceil\alpha^{-1/(d+4)}\rceil$. The window balances two requirements. At the upper end, the particles that a block's source can contribute, of which there are of order $L^d$, are all free of removal marks through time $L^3$ except with probability $O(L^{-1})$; this keeps the early infected cohorts infectious long enough to deplete nearby sources. At the lower end, $\alpha L^{d+5}\ge L$, so the depletion argument, which waits until time $L^{d+5}$ after a block is reached, leaves time for the infected particles to be removed. The same event carries the estimate of Section~11 on the unfilled trace: for every fixed $0<c<L/(\xi\sqrt d)$, where $\xi=\varepsilon L^2$ is the exploration's forcing delay,
\[
 \sup_{|x|\le ct}\dist(x,H(t))\le t^{o(1)}\qquad\text{eventually,}
\]
so every point of a linearly growing ball lies within $t^{o(1)}$ of a place actually visited by infection (Section~11). This concerns the physical trace $H(t)$, which at a finite time is contained in finitely many Brownian path ranges and does not itself contain a ball; the ball inclusions of \cref{thm:growth} concern the filled block trace $F_L(t)$.

The four favorable events are different objects. The growth event $\cG_\alpha$ has constants fixed before $\alpha$. The strengthened construction event $\mathcal E_\alpha$ is defined at unit range for rates in the window tied to $L$, and carries the last-visit and trace estimates. It is an auxiliary event, defined through the block sources and the resampled ignition paths of \cref{sec:survival}, and is internal to the proofs of Section~11. The annulus event $\mathsf A_\alpha$ is an event of the original input below the threshold. The protection event $\mathsf H_\alpha$ is an event of the original input away from the threshold, and below the threshold it can be taken equal to $\mathsf A_\alpha$. Where several conclusions are claimed on one event, the event is constructed as an intersection, with the error tolerances chosen accordingly.

\begin{table}[ht]
\centering\small
\begin{tabular}{@{}>{\raggedright\arraybackslash}p{0.2\textwidth}>{\raggedright\arraybackslash}p{0.13\textwidth}>{\raggedright\arraybackslash}p{0.16\textwidth}>{\raggedright\arraybackslash}p{0.2\textwidth}>{\raggedright\arraybackslash}p{0.22\textwidth}@{}}
\toprule
Result & Density & Removal rate & Event & Constants \\
\midrule
\Cref{thm:main} & every $\lambda>0$ & $0<\alpha<\alpha_0(\delta)$ & probability $\ge1-\delta$ & $L$ fixed by $\delta$ \\
\Cref{thm:growth} & $\lambda<\lc$ & $0<\alpha<\alpha_0(\delta)$ & $\cG_\alpha$, $\Pp\ge1-\delta$ & $L,c_1,\ldots,c_4$ fixed by $\delta$ \\
\Cref{thm:active-annulus} & $\lambda<\lc$ & small $\alpha$ & $\mathsf A_\alpha$, $\Pp\to1$ & $c_\alpha,C_\alpha,b_\alpha$ depend on $\alpha$ \\
\Cref{thm:noncritical-herd} & $\lambda\ne\lc$ & small $\alpha$ & $\mathsf H_\alpha$, $\Pp\to1$ & $c_\alpha,b_\alpha$ depend on $\alpha$ \\
Every survivor, \S\ref{subsec:every-survivor} & $\lambda<\lc$ & every fixed $\alpha>0$ & almost surely on survival & depend on $\alpha$ \\
Last visit, trace (internal to Section~11) & $\lambda<\lc$ & window tied to $L$ & $\mathcal E_\alpha$, $\Pp\to1$ & depend on $L$ \\
\bottomrule
\end{tabular}
\caption{Regimes, events and constants. At $\lambda=\lc$ only \cref{thm:main} applies.}
\label{tab:regimes}
\end{table}

\section{Strategy of the proofs}\label{sec:strategy}

\subsection{Survival}
Divide space into blocks of side $L$. The infection colors blocks as it reaches them, and every colored block forces its neighbors to be colored after a deterministic delay $\xi=\varepsilon L^2$, whether or not infection gets there. A block is \emph{good} if, whenever infection ignites it, then within a much shorter time $T=\xi/\log\log L$ either the infection cutoff under consideration is attained, or all its neighboring blocks are colored and an accepted infected witness from the block's own source population is obtained. Coloring a neighboring block does not mean that a particle in that block has been physically infected. Bad blocks are rare, and the field of bad blocks is stochastically dominated by an independent Bernoulli field of small density. This domination is a consequence of, and different from, the independence of the completed block sources. This is a race between two colors: good ignited blocks spread infection quickly, while bad blocks act as seeds of a slower competing color. Dauvergne and Sly proved that in the Sidoravicius--Stauffer competing growth process, sparse independent seeds are encapsulated: the slow color stays in small enclosures and infinitely many sites are taken by the fast color~\cite{DauvergneSlySpread,DauvergneSlySIR}.

The proof of survival is short once this is set up, and it is a proof by contradiction. Suppose only finitely many particles are infected. Then the coloring reaches only finitely many blocks by each time, and its coloring times define an admissible competing growth process whose seeds are the bad blocks. The embedding is deterministic and works because $T<\xi$: a good ignited block colors its neighbors before forcing could, so every block colored by the fast color is good and ignited. On the encapsulation event the fast color takes infinitely many blocks, and each of them supplies an infected particle from its own source. If distinct blocks have distinct sources, infinitely many particles are infected, a contradiction. The encapsulation event has probability close to one when bad blocks are sparse, which happens when $L$ is large and then $\alpha$ is small. This is how survival holds at every density, the critical one included. The argument runs on the sewn input of \cref{subsec:model}, and the conclusion passes to the original input through the probabilities $\Pp(N_\alpha\ge M)$, which are the same for both. \Cref{sec:survival} carries out this argument, assuming three inputs that are stated there precisely.

The first input, and the main technical one, is that the block sources are independent Poisson processes of Brownian paths, even though the epidemic decides which paths each block sees. A Brownian path crosses many blocks. We assign it to the block whose collar first exposes it, record exactly what each exploration step has tested, and complete the untested part of each source with independent paths. Poisson stopping-set arguments then show that the completed sources are independent, while every particle actually used by the exploration is an atom of exactly one source (\cref{thm:source-decomp}). The second input is a uniform estimate for one block (\cref{prop:block-propagation}). The ignition path must meet a relay particle that then leaves through a prescribed face. A relay is counted by the time it spends near the ignition path. After a first contact a Brownian path stays near a moving point for an expected time of at most order $\log T$, so the expected number of distinct relays is at least the expected total occupation divided by $\log T$, of order $L^2/(\log L)^C$ per face. The third input is the encapsulation theorem for competing growth (\cref{thm:ssp}).

\subsection{Growth below the threshold}
Below $\lc$ the epidemic without removal spreads at most linearly~\cite[Appendix~A]{HartarskyLichev}. Every chain of transmissions with removal is also a chain without removal, which gives the upper bounds in \cref{thm:growth} at every fixed rate, and also a complete locally finite history (Section~9). The lower bounds come from the competing growth comparison: the fast color occupies a linearly growing region, which gives the inner ball for the filled block trace and the linear lower bound on $R(t)$, and each fast block supplies its own infected particle, which gives the lower bound on $N(t)$.

\subsection{Clearance}\label{subsec:strategy-clearance}
Suppose a sparse population of Brownian particles with independent futures and independent clocks surrounds a ball $B(0,M)$, and that no other particle enters $B(0,2M)$ during the time window $[0,4M^2]$. Could infection be present in $B(0,M)$ late in the window? Follow the infectious ancestry of such a visit backward. Either a chain stays local and keeps infection alive for a time of order $M^2$, or a chain crosses from radius $3M/2$ to radius $M$ in a short time.

The hypothesis on the population is a radial cap: for each $j\ge1$, at most $\delta(jM)^d$ initial positions lie within distance $jM$ of the center, with $\delta\le c_0\alpha^{d/2}$. A small average density alone would not suffice. The cap still allows many particles to be bunched together at time zero, and then the initial configuration may carry very many simultaneous contact chains, so we do not count chains there. Instead we look at the particles at a deterministic window start $t\ge M^2/8$, after they have moved for a time of order $M^2$. Brownian smoothing dominates those then in $B(0,2M)$, with their future paths and clocks, by a homogeneous Poisson population of intensity $C_s\delta$ (\cref{lem:lc-smoothing}). In this comparison population we count chains with a weighted contact kernel, which includes an atom at time zero for simultaneous cascades and is bounded by a constant times $\alpha^{-d/2}$: an infectious lifetime has length of order $\alpha^{-1}$, during which a Brownian particle explores a volume of order $\alpha^{-d/2}$. Since $C_s\delta J_\alpha\le1/4$, the weighted witness integrals for chains of length $k$ decay geometrically in $k$, and both alternatives fail outside an event of probability at most $CM^{d+1}e^{-c_1\alpha M}$, for $M\ge M_0$ and $\alpha\le1$ (Section~10). The polynomial prefactor comes from the volume of the ball of possible roots and the number of windows. The estimate is uniform over the initial states of the particles. It also holds for routes that use only parts of the private paths, and in the presence of arbitrary additional particles that stay away from $B(0,2M)$. These robustness clauses are what the two applications need.

\subsection{Herd immunity below the threshold}
Below the threshold, depletion is produced by the advancing front, on a strengthened favorable event and for rates in the window of \cref{sec:results-scales}. The relay count of the survival argument suffices to carry infection across a face, but in dimensions $d\ge4$ it is too small for the covering argument below. We therefore send relays inward into disjoint mesoscopic boxes of a block's core and start a local outbreak in each. By \cref{thm:growth}, applied at an auxiliary removal rate, a fixed fraction of these outbreaks succeed, and an ignited block satisfying the strengthened certificate supplies an infected cohort of at least $\lfloor c_*L^d\rfloor$ particles of its source. Depletion of a given target source combines the cohorts of several blocks. If the fast color has positive density near the target and a covering test holds, the witnesses from the nearby fast blocks infect every path of the target source that has not already ended, and a later removal mark, or a change of driver at an ignition, ends each such path by age $L^{d+5}$ after the target block is colored. The sources failing these tests are rare, and a separate sparsity argument shows that they carry few particles. At a later physical stopping time the particles that can still carry infection near a block therefore satisfy the radial cap, and clearance applies. With a polynomial bound on late infectious visits this gives the annulus.

The annulus does not give herd immunity. The front infects the particles it meets, and an estimate on late visits only says that the front eventually leaves a region. To produce particles that are never infected, we prepare refuges. A refuge is a rare configuration of finitely many sources around a block whose restricted owner packet consists of a single particle near its center; other physical visitors to that block are not excluded. This central singleton deliberately fails the cohort test, so its block is a seed of the competing growth, although it may still undergo a physical ignition. The surrounding prepared sources pass their tests whenever they ignite; not all of them need ignite, and sites colored only by forcing or lying in an enclosure are treated as exceptions. At an actually ignited noncentral site, the particles still present gather and are infected; their drivers end, by switching or at prescribed clock rings; and they are moved away from the central particle before it is released. Refuges occur with positive frequency, the central particle survives the passage of the front, and clearance protects it afterwards. A counting argument over refuges and over the failures of clearance gives a positive density of never-infected particles.

\subsection{Herd immunity above the threshold}
Above the threshold we use the percolation of long-lived particles instead of a front. Fix $\lc<\lambda_0<\lambda$. For small $\alpha$, the particles with no clock ring during an initial interval of length $A$, which tends to infinity as $\alpha\to0$, still have intensity above $\lambda_0$; we thin them to a reservoir of intensity exactly $\lambda_0$. At each fixed time the reservoir is a supercritical Poisson population, so it has a unique infinite cluster, and a finite-box crossing estimate of Penrose~\cite[Proposition~10.13]{Penrose} gives local control of the cluster. The root meets the infinite cluster at some integer time before its own clock rings, with probability tending to one, by an encounter estimate for mobile Poisson populations~\cite{PeresSinclairSousiStauffer,SinclairStaufferMobile}. The whole cluster is then infected at once and stays infectious through time $A$. Particles that meet a nearby member of the cluster soon afterwards and have a clock ring in a later interval are certified to be removed by a time $T$. Each removal certificate is a finite chain of contacts, so it holds in every finite population containing that chain and in every complete contact-complete history. The uncertified population is sparse.

The sheltered particle is a \emph{tag}. It is prepared at a candidate activation time $k$: at time $k$ it is the only particle in a large cube around a fixed center $x_z$, and its path stays within distance $r/10$ of $x_z$ throughout $[0,T+S_R]$, where $S_R$ is a further interval depending on a refuge radius $R$. With high conditional probability no other path enters the ball of radius $2r$ about $x_z$ during $[0,T+S_R]$; the root is treated separately. From time $T$ on, clearance applies to the uncertified residual population around the tag. Protection through a finite horizon $U$ then holds in every finite population containing a finite set $F_U$ of original labels, made of the root, the tag and the removal witnesses of the finitely many certified visitors to the comparison regions during the windows covering the protection horizon; these windows may extend beyond $U$; the clearance certificates concern the private paths of the residual population. The comparison requires care, because the preparation event changes the configuration near the tag. We compare with a homogeneous reference population refilled independently near the tag, and certify removals through a conservative set of representatives of the infinite cluster that is stable under such local changes. A spatial ergodic theorem then gives a positive density of protected tags.

\subsection{The critical density}
Each mechanism needs a strict inequality. Below the threshold, the linear bound on the spread of the epidemic without removal uses strict subcriticality. Above the threshold, the reservoir must remain supercritical after removing particles with early clock rings. At $\lambda=\lc$ its intensity is at most $\lc e^{-\alpha A}<\lc$ for every $\alpha>0$ and $A>0$. Survival does not need either inequality, since the block argument works at every density.

\subsection{Conditioning conventions}\label{subsec:conditioning}
Three different conditional statements are used, and they must not be confused. The exploration of \cref{sec:survival} conditions a Poisson process of paths on what has been tested; the untested part keeps its Poisson law (Section~6). The herd-immunity arguments restart the physical dynamics at a physical stopping time, using only the information elapsed by then: below the threshold at $\sigma_s=\tau_z+s/2$ and at the integer-valued but random time $T_{z,s}=\lceil\tau_z+s/2\rceil$ (Section~11), above the threshold at the deterministic time $T$ (Section~12). The selected particles keep their actual positions, and their future increments and clocks are fresh, but no Poisson law is asserted for their positions, and the restart is never conditioned on later events such as eventual source success, clearance or survival. These restarts differ from the deterministic smoothing times of Section~10, at which a population with prescribed positions is compared with a Poisson population. The bounds on every survivor use a third fact. Given the direct chronological infection record at a stopping time, the susceptible particles form a Poisson process with a depleted intensity and fresh futures (Section~13). That statement conditions only on the infection record, not on the full state of the system.

No monotonicity of the SIR dynamics, in the removal rate or in the population, is used anywhere in the paper. The only comparisons are with infection without removal, in which earlier infection and additional particles preserve reachability, and the counting of path-and-clock witnesses, which are preserved when particles are added.

\section{Preliminaries}\label{sec:prelim}

\subsection{Brownian scaling}

\begin{proposition}[Scaling]\label{prop:scaling}
For $d\ge1$ and $\lambda,r,\alpha>0$,
\begin{equation}\label{eq:scaling}
  \Theta_{d,\lambda,r}(\alpha)
  =\Theta_{d,\lambda r^d,1}(\alpha r^2).
\end{equation}
\end{proposition}

\begin{proof}
Apply the space-time change $X(t)\mapsto r^{-1}X(r^2t)$. Brownian scaling preserves the law of standard Brownian motion, the image of the Poisson population has intensity $\lambda r^d$, the contact range becomes one, and an exponential lifetime of rate $\alpha$ divided by $r^2$ is exponential of rate $\alpha r^2$.
\end{proof}

The same change of variables applies to the growth observables. Write tildes for the coupled unit-range model with density $\lambda r^d$ and removal rate $\alpha r^2$. If $L=r\widetilde L$, then
\[
\begin{aligned}
 H(t)&=r\widetilde H(t/r^2), & R(t)&=r\widetilde R(t/r^2),\\
 N(t)&=\widetilde N(t/r^2), & F_L(t)&=r\widetilde F_{\widetilde L}(t/r^2).
\end{aligned}
\]
Scaling both the block side and its collar preserves the visited indices and hence their lattice filling. Thus speeds scale by $r^{-1}$, counts per $t^d$ by $r^{-2d}$, and the small-rate endpoint by $r^{-2}$. We use unit range in the survival and growth proofs. Section~11 applies the same scaling to the active annulus and its never-infected population. The supercritical argument of Section~12 keeps the original range $r$.

\subsection{A stationary marked Brownian soup}\label{subsec:pathspace}
The exploration assigns each particle to a block by inspecting its path, so we represent the Poisson population by trajectories carrying their removal clocks. Blocks become active at different times, and we express each marked path relative to the activation time of its block. For this we extend paths and clocks to the whole time axis; the epidemic itself starts at time zero. At a finite stopping time of the physical history, the future increments of the clocks are independent of that history and have their original rate-$\alpha$ Poisson laws. The exploration may reveal an entire marked trajectory, but the physical history used in this stopping-time argument contains only information up to the stopping time.

Let $C(\R,\R^d)$ carry the topology of uniform convergence on compact sets and let $\mathcal M_{\mathrm{loc}}(\R)$ be the space of locally finite counting measures on $\R$. We work on the full-measure measurable subspace
\begin{equation}\label{eq:path-space}
\cW=\left\{(w,Q):
  w\in C(\R,\R^d),\quad
  \lim_{|t|\to\infty}\frac{|w(t)|}{1+|t|}=0,
  \quad Q\in\mathcal M_{\mathrm{loc}}(\R)
\right\}.
\end{equation}
The sublinear growth condition is used in Section~6: in the continuation used to assign trajectories, the active collars expand linearly and eventually meet every such path.

We use the standard marked Poisson construction and mapping rules of \cite[Chapters~4--5]{LastPenrose}. Conditional on $w(0)=x$, let $\mathbb W_x^{\mathrm{two}}$ be the law of independent standard Brownian motions run forward and backward from $x$, and let $\mathbb Q_\alpha$ be the stationary rate-$\alpha$ Poisson process on $\R$. Define the $\sigma$-finite measure
\begin{equation}\label{eq:mu}
  \mu_\alpha
  =\lambda\int_{\R^d}\mathbb W_x^{\mathrm{two}}\otimes\mathbb Q_\alpha\,\dd x,
\end{equation}
and for $t\in\R$ the time shift
\begin{equation}\label{eq:theta-shift}
  \theta_t(w,Q)=\bigl(w(t+\cdot),Q-t\bigr).
\end{equation}

\begin{lemma}[Stationarity]\label{lem:stationarity}
For every deterministic $t\in\R$, $(\theta_t)_*\mu_\alpha=\mu_\alpha$. This is the usual stationarity of the Lebesgue-initialized Brownian path intensity.
\end{lemma}

\begin{proof}
For times $t_0<\cdots<t_k$, after integrating the position at the earliest time against Lebesgue measure, the joint intensity of the path positions is
\[
  \lambda\,\dd x_0\prod_{j=1}^k p_{t_j-t_{j-1}}(x_{j-1},x_j)\,\dd x_j,
\]
where $p_s$ is the standard Brownian transition density. This depends only on time differences. Cylinder sets therefore have shift-invariant intensity, and continuity determines the path law. The independent Poisson clock law is stationary as well.
\end{proof}

In the allocation argument we fix the exploration record first. The resulting sets of paths and their time shifts are then deterministic, so \cref{lem:stationarity} applies to the intensity on each set.

\begin{lemma}[Local finiteness]\label{lem:local-finite}
For $0\le R<\infty$ and $0\le t<\infty$,
\begin{equation}\label{eq:encounter-mass}
\mu_\alpha\left\{(w,Q):w(s)\in[-R,R]^d\text{ for some }s\in[0,t]\right\}<\infty.
\end{equation}
More precisely, the left-hand side is at most
\begin{equation}\label{eq:encounter-bound}
\lambda\Ee\left(2R+2\sup_{s\le t}|W(s)|_\infty\right)^d.
\end{equation}
\end{lemma}

\begin{proof}
Write $w(s)=x+W(s)$ for $s\ge0$. If the trajectory meets $[-R,R]^d$ by time $t$, then $x$ belongs to the cube $[-R-M,R+M]^d$, where $M=\sup_{s\le t}|W(s)|_\infty$. Integrating first over $x$ yields \eqref{eq:encounter-bound}. Brownian maximal tails give all finite moments of $M$.
\end{proof}

By \cref{lem:local-finite}, almost surely only finitely many trajectories enter a bounded region during a bounded time interval. The exploration can therefore test for encounters in a bounded collar even when the total number of infections is infinite.

\section{Block exploration and the survival argument}\label{sec:survival}\label{sec:block-construction}

This section proves \cref{thm:main}. We first describe the block exploration, then state the three inputs of the argument: the independent Poisson sources (\cref{thm:source-decomp}), the one-block propagation estimate (\cref{prop:block-propagation}) and the encapsulation theorem for competing growth (\cref{thm:ssp}). The survival argument itself is in \cref{subsec:survival-argument}. Sections~6--8 prove the inputs. Throughout Sections~5--8 the contact range is one; \cref{prop:scaling} reduces the general case to this one.

\subsection{Blocks and coloring}\label{subsec:blocks}
Fix
\begin{equation}\label{eq:eta}
  \eta=\frac1{20}.
\end{equation}
Choose the spatial scale $L>40$, increasing it further whenever required below. For $z\in\Z^d$ set
\begin{equation}\label{eq:block-defs}
  B_z=Lz+[-L/2,L/2]^d,
  \qquad
  D_z=B_z+[-2,2]^d,
  \qquad
  A_z=Lz+[-L/8,L/8]^d.
\end{equation}
The closed cube $B_z$ is a \emph{block}, $D_z$ is its \emph{exposure collar}, and $A_z$ is its \emph{core}. The forcing delay is
\begin{equation}\label{eq:xi}
  \xi=\varepsilon L^2,
\end{equation}
where $\varepsilon>0$ depends only on $d$ and is fixed in~\eqref{eq:eps-choice} below.

\subsubsection*{Coloring rules}
Initially $B_0$ is colored and ignited by the root. When $B_z$ is colored, each nearest-neighbor block is scheduled to be colored after delay $\xi$ unless it is colored earlier.

Suppose an infectious particle reaches an uncolored block, or a particle is infected at a point lying in an uncolored block. Choose one such block as the \emph{primary block} by a fixed measurable tie-breaking rule. If the triggering particle is at $x$, color every block in
\begin{equation}\label{eq:Ux}
  U_x=\bigcup\{B_z:\dist_\infty(x,B_z)\le\eta L\}.
\end{equation}
The blocks newly colored in this operation are \emph{ignited}; they share the same ignition particle and ignition position. For an ignition caused by a new infection, the triggering particle is the newly infected recipient, and that transmission does not cause its transmitter to be resampled. Since $\eta<1/2$, $U_x$ is a rectangle containing one or two blocks in each coordinate, and
\begin{equation}\label{eq:Ux-ball}
  \{y:|y-x|_\infty\le\eta L\}\subset U_x.
\end{equation}
Every constituent block of $U_x$ has at least one face-neighbor outside $U_x$.

The construction is first interpreted through its reached chronological records and finite infection cutoffs. On a history that reaches every finite physical horizon, let $\tau_z$ be the first coloring time of $B_z$. Forced coloring then gives finite coloring times and the deterministic Lipschitz bound
\begin{equation}\label{eq:tau-lipschitz}
  |\tau_z-\tau_y|\le\xi |z-y|_1.
\end{equation}
At a stopped record we use only the corresponding reached-time comparisons. A complete coloring profile is justified on the event of finitely many infections in \cref{lem:finite-speed}, and below the threshold by the outer bound of Section~9. We do not extend chronological coloring past a possible accumulation of event times merely to define these times.

\subsubsection*{Exposure and equal-time operations}
A Poisson particle is \emph{exposed} the first time it lies in an active collar, including the instant a collar becomes active around it. Its full two-sided path and clock are then revealed for the allocation of Section~6. If several active collars qualify, its \emph{owner} is chosen by activation order, with ties within one activation broken by a deterministic order of blocks. For example, if $D_z$ becomes active at $\tau_z$ and first exposes a particle at a later time $s$, then its owner is $z$, and its path is shifted by $\tau_z$, so that the encounter occurs at relative time $s-\tau_z$. Crossing another collar or later igniting another block leaves this ownership in place.

\emph{Exposure causality.} The exposure collar contains every possible contact neighborhood of a particle in the block: if an infectious particle lies in $B_z$, its entire range-one contact neighborhood is contained in $D_z$. Hence a particle that has not yet been exposed cannot infect or be infected before its first exposure.

Operations at a common physical time are processed by a fixed measurable causal queue. We use the same ordering for the first coloring, for the resulting assignment of streams and owners, and for the clocks of the competing growth comparison; the set of infections completed at a tied time alone need not determine these auxiliary records. A collar activation first reveals its previously unexposed batch. If a newly revealed particle becomes infected in an uncolored block, the resulting block ignition is the next queue operation, before that particle is allowed to propagate infection farther. A query never enlarges itself in response to the particle it has just discovered; any such enlargement is the next query, possibly at the same physical time.

Each newly ignited block other than the root's can be ordered after a nearest-neighbor predecessor that was already colored or was earlier in the same equal-time batch. For a movement ignition, continuity gives a previously colored block meeting the ignition point. For an infection ignition, a block containing the transmitter belongs to $U_x$, because the transmission range is one and $\eta L>1$. A graph traversal of the connected rectangle $U_x$ then gives the required causal order. A block colored only by forcing has a predecessor colored exactly $\xi$ earlier.

\begin{figure}[htbp]
\centering
\begin{tikzpicture}[scale=1.0]
  \draw[step=1.8cm,gray!50,thin] (-1.8,-1.8) grid (5.4,3.6);
  \draw[very thick] (0,0) rectangle (1.8,1.8);
  \draw[thick,dashed] (-.18,-.18) rectangle (1.98,1.98);
  \draw[thick] (.675,.675) rectangle (1.125,1.125);
  \draw[very thick,rounded corners] (0,0) rectangle (3.6,3.6);
  \fill (1.75,1.75) circle (2pt) node[above right] {$x$};
  \draw[thick] (1.75,1.75) .. controls (1.5,1.55) and (1.55,1.2) .. (1.35,1.05);
  \draw[-{Latex[length=2mm]},thick,dotted] (.9,.9) .. controls (1.0,1.3) and (1.2,1.25) .. (1.35,1.05)
    .. controls (.8,.55) and (.25,.5) .. (-.55,.5);
  \node at (.9,-.48) {$B_z$};
  \node at (-.48,1.45) {$D_z$};
  \node[below] at (.9,.67) {$A_z$};
  \node at (3.1,3.25) {$U_x$};
  \node[align=center] at (-1.0,-.75) {relay exit};
  \draw[-{Latex[length=2mm]},thin] (-.95,-.45) -- (-.08,.45);
\end{tikzpicture}
\caption{An ignition near a block corner colors the four-block rectangle $U_x$. The solid path begins at the ignition point $x$; the dotted relay starts in the core $A_z$, meets that path, and exits through an outward face of $B_z$. The collar width is enlarged for visibility.}
\label{fig:block-geometry}
\end{figure}
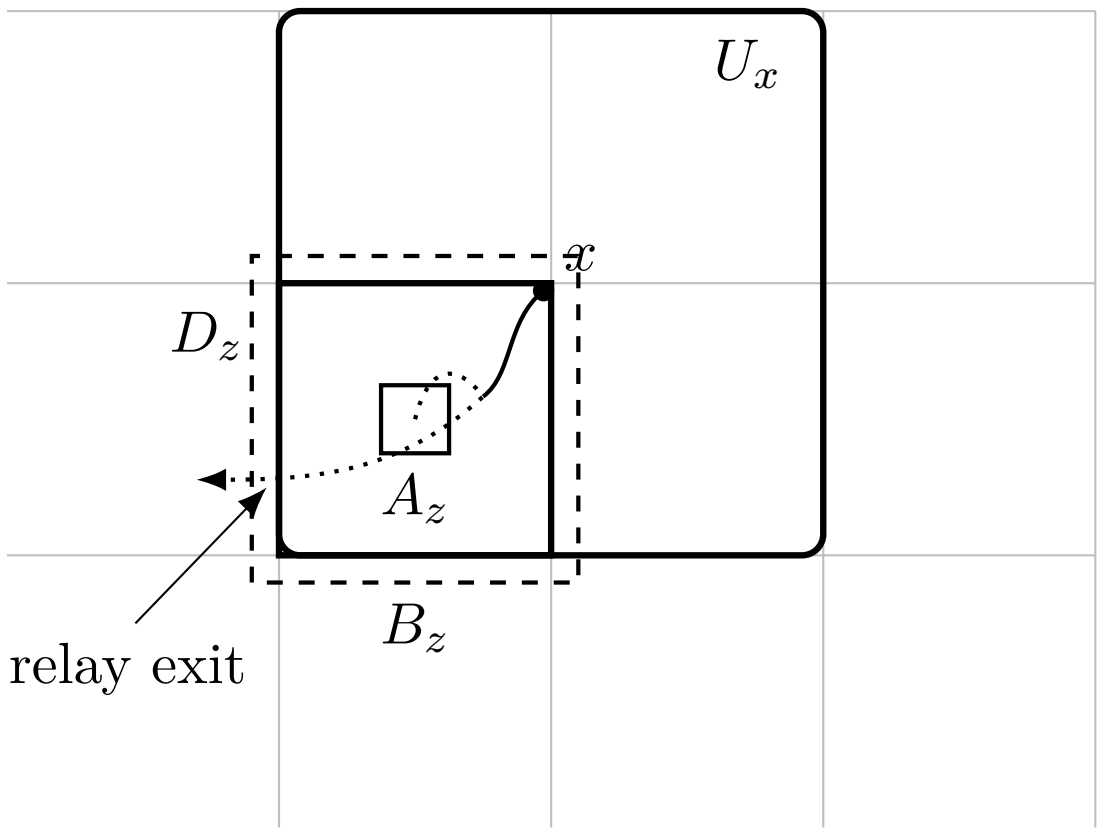

\subsection{Ignition streams and independent sources}\label{subsec:inputs-sources}\label{sec:sewing}
The block estimate needs an ignition trajectory whose future is independent of the particles from which relays are drawn. We obtain one by resampling the future of the particle that first ignites a block. For each $z\in\Z^d$ sample independently an \emph{ignition stream}
\begin{equation}\label{eq:ignition-stream}
  F_z=(W_z,Q_z),
\end{equation}
where $W_z$ is a standard Brownian motion started at zero and $Q_z$ is a rate-$\alpha$ Poisson process on positive relative time. The family $(F_z)_z$ is independent of the Poisson population, and the root uses $F_0$ from time zero.

Two filtrations appear. At physical time $t$, $\cF_t^{\mathrm{phys}}$ records the physically relevant paths and clocks up to $t$ and the portions of ignition streams already used. The choice of which particle triggers an ignition and which unused stream it receives is made from this history. The allocation argument of Section~6 instead uses a record that includes the entire stream family as an initial parameter, independent of the Poisson population, and may include whole paths and clocks revealed at exposure. That record determines first ownership. The resampling argument below uses $\cF_t^{\mathrm{phys}}$ only.

Suppose that a primary ignition occurs in block $c$ at physical time $\tau_c$, with triggering particle at position $x$. Replace the entire unused path and potential clock of that particle at that instant: until another replacement of the same label, use
\begin{equation}\label{eq:sewing-rule}
  X(\tau_c+s)=x+W_c(s),
  \qquad
  \text{future potential removal marks}=\tau_c+Q_c.
\end{equation}
We call this \emph{sewing}. Every physical position and clock ring through the sewing time is kept, and the increments and strictly future rings in \eqref{eq:sewing-rule} are appended. Removal ends infectious activity, and a removed label is never sewn again, so its position and potential rings continue on its last stream for all later times. A label never sewn keeps its original path and clock. Its original path still identifies the particle in its owner's source. Its label, infection time and physical history through $\tau_c$ are preserved. Conditional on the physical past at ignition, the infectious particle's waiting time to its next ring is exponential of rate $\alpha$. Each stream is used at most once, because its block can be primary only while uncolored.

\begin{proposition}[Sewing lemma]\label{prop:sewing}
For every fixed integer $M\ge1$, the joint law of the labelled physical input and epidemic history stopped when the $M$th distinct label is infected is the same for the sewn and original Brownian SIR epidemics. Here the physical input includes the positions, paths and clocks of all particles up to the stopping time, including particles not yet infected. Moreover, a fixed label is sewn only finitely many times on every bounded physical time interval, almost surely.
\end{proposition}

\begin{proof}
Localize to a finite time horizon, a finite number of infected labels, and at most $K$ sewings. At each sewing time the triggering label and the unused stream index are measurable in the physical stopped filtration, and the choice has not inspected the replacement stream. The strong Markov property of Brownian motion and the memorylessness of the exponential clock give exactly the original conditional joint law of the unused path increments and future rings; see the standard facts in \cite{RevuzYor,LastPenrose}. Induction over the $K$ replacements preserves the localized law. This argument uses the physical filtration only.

After a primary ignition at $x$, the ball $\{|y-x|_\infty\le\eta L\}$ is colored. Before the same label can ignite again, it must leave that ball. Each replacement supplies a fresh independent Brownian motion, so the successive waiting times dominate independent copies $\zeta_j$ of its exit time. For some $b_0>0$, $\Pp(\zeta_j\ge b_0)>0$; hence
\begin{equation}\label{eq:exit-sum}
 \sum_j\zeta_j=\infty\quad\text{almost surely}.
\end{equation}
Thus no fixed label is sewn infinitely often on a bounded time interval. Intersect over the countably many labels. Before the $M$th infection only finitely many labels occur, so the cutoff on the number of sewings becomes irrelevant as $K\to\infty$. Removing the spatial and time localizations gives the stated identity of stopped laws.
\end{proof}

The ambient population is represented by a Poisson process of marked trajectories,
\begin{equation}\label{eq:raw-soup}
  \Pi\sim\PPP(\mu_\alpha),
\end{equation}
independent of all ignition streams; its restriction to nonnegative times is the Poisson Brownian population of the model. Each exposed path receives an owner and is shifted by its owner's activation time. Section~6 completes the paths assigned to each block into a full Poisson process, its \emph{source}.

\begin{theorem}[Poisson source decomposition]\label{thm:source-decomp}
On an extension of the probability space there exist processes
\begin{equation}\label{eq:sources}
  \cP_z\sim\PPP(\mu_\alpha),\qquad z\in\Z^d,
\end{equation}
which are mutually independent and independent of the ignition streams. The identifications in \textup{(a)} and \textup{(b)} hold almost surely.
\begin{enumerate}[label=\textup{(\alph*)},leftmargin=2.2em,itemsep=0.25em]
\item If the exploration first exposes a path $w$ of $\Pi$ through $D_z$, then $\theta_{\tau_z}w$ is an atom of $\cP_z$, where $\tau_z$ is the activation time of $D_z$.
\item Every first-owner acceptance reached by the exploration corresponds to an actual particle of $\Pi$, including an acceptance recorded at the terminal time. Distinct accepted atoms correspond to distinct labels of $\Pi$. If every bounded time interval contains only finitely many exploration steps, this correspondence holds for every atom satisfying the full first-owner rule.
\item The construction fills the unused parts of the sources even on histories with a finite accumulation time and unbounded infection counts. Under the probability measure on the extension, the completed field has the product of the laws in \eqref{eq:sources}.
\end{enumerate}
\end{theorem}

The construction completes the part of each source that the exploration never tests with independent paths. This completion is bookkeeping, not an extra physical population: every atom that the epidemic actually uses was tested, and therefore came from $\Pi$. Section~6 gives the proof.

\subsection{Competing growth}\label{subsec:ssp}
We use the Sidoravicius--Stauffer percolation process (SSP)~\cite{SidoraviciusStauffer}, in the convention of Dauvergne and Sly~\cite{DauvergneSlySpread,DauvergneSlySIR}. Sites of $\Z^d$ are colored red or blue from the origin outward, through clocks on directed nearest-neighbor edges. Red edge clocks lie in $[0,1]$ and blue edge clocks in $[0,\kappa]$. A set $S$ of \emph{seeds} is given; a seed is always blue. A red arrival at a nonseed makes it red. A blue arrival through a clock strictly shorter than $\kappa$ makes a nonseed red, whereas a full blue clock $\kappa$ makes it blue. Blue wins simultaneous ties. Every SSP considered here starts from the origin at time zero, which is red unless it is a seed. Zero-clock edges are allowed provided they contain no directed cycle.

\begin{theorem}[Dauvergne--Sly encapsulation consequence]\label{thm:ssp}
For every $d\ge2$ there is $\kappa_d>1$ and a function $\psi_d:[0,1]\to[0,1]$ with $\psi_d(p)\to0$ as $p\downarrow0$ such that the following holds. If the seed set $S\subset\Z^d$ is stochastically dominated by independent Bernoulli-$p$ sites, then there is an event $E(S)$ depending only on $S$ with
\begin{equation}\label{eq:ssp-good-prob}
  \Pp(E(S))\ge1-\psi_d(p),
\end{equation}
and on $E(S)$ every admissible SSP with parameter $\kappa_d$ and seed set $S$ has infinitely many red vertices. Here admissible means that only finitely many vertices are colored before each finite time.
\end{theorem}

The theorem rests on the deterministic encapsulation and sparse-seed estimates of Dauvergne and Sly~\cite[Theorem~2.1, Lemmas~2.12--2.13, Theorem~2.14]{DauvergneSlySpread}, see also~\cite[Section~3]{DauvergneSlySIR}, and on a transfer from the dominating independent field to the actual seeds. Section~8 gives this justification and the quantitative form used for growth. The point for us is that $E(S)$ depends only on the seeds and works for every admissible choice of clocks.

\subsection{Good blocks}\label{subsec:good-blocks}
Let $\kappa_d$ be the constant of \cref{thm:ssp}. For large $L$ set
\begin{equation}\label{eq:scales}
  h=\log\log L,
  \qquad
  T=\frac{\xi}{h}=\frac{\varepsilon L^2}{h},
  \qquad
  \cN_z=\{c\in\Z^d:|c-z|_\infty\le1\},
  \qquad m=3^d.
\end{equation}
We always take $L$ so large that $h\ge\kappa_d$. Constants $c,C\in(0,\infty)$ may change from line to line and depend on $d$ and on the fixed constants $\eta,\varepsilon$, but not on $\alpha$ or $L$. The local window $T$ is much shorter than the forcing delay $\xi$; this separation drives the comparison of \cref{subsec:survival-argument}.

\begin{definition}[Principal particles]\label{def:principal}
An atom $(w,Q)$ of $\cP_z$ is \emph{principal} if $w(0)\in A_z$ and
\begin{equation}\label{eq:backward-cone}
  |w(-s)-w(0)|_\infty
  \le \frac L8+\frac{L}{8d\xi}s
  \qquad\text{for every }s\ge0.
\end{equation}
Let $\prin_z$ be the set of principal atoms of $\cP_z$.
\end{definition}

A principal path lies in the core at the activation of $D_z$ and, looking backward, stays inside a cone that cannot reach any collar activated earlier. Section~7 shows that, at an activation of $D_z$ reached by the exploration, every principal atom is accepted from its own source and corresponds to a particle not infected before that activation's infection cascade. On a history whose exploration stops accumulating, the completed source can also contain principal filler atoms in regions whose activation is never reached; these are never used. The principal particles form a Poisson process on $A_z$ of intensity $\lambda q$ with $q\ge1-2d\exp\{-1/(32d\varepsilon)\}$, and their forward paths and clocks keep their original independent laws. We fix $\varepsilon>0$, depending only on $d$, so small that
\begin{equation}\label{eq:eps-choice}
  2d e^{-1/(32d\varepsilon)}\le\frac14 .
\end{equation}

The epidemic decides where a block is ignited and which neighboring stream is used. A good-block event read from the sources and streams must therefore supply a relay for every admissible ignition. For fixed $z$, the rectangles $U_x$ containing $B_z$ fall into finitely many classes: in each coordinate their block-index set is $\{z_i\}$, $\{z_i-1,z_i\}$ or $\{z_i,z_i+1\}$. For such a rectangle $U$ let
\[
 \mathcal X_U=\{x\in\R^d:U_x=U\},
\]
and for each nonempty $\mathcal X_U$ choose a deterministic Euclidean $1/8$-net $\mathcal Q_U\subset\mathcal X_U$ with $|\mathcal Q_U|\le CL^d$. For $u\in\mathcal Q_U$ and a possible primary index $c\in\cN_z$, consider the path $b(s)=u+W_c(s)$. Its motion is \emph{regular} if
\begin{equation}\label{eq:regular-motion}
 \sup_{s\le T}|W_c(s)|_\infty\le\eta L/4.
\end{equation}
An \emph{outside face-neighbor} of $B_z$ for $U$ is a block $V=B_y$ with $|y-z|_1=1$ that is not a constituent of $U$; its shared face $F_{z,V}=B_z\cap V$ with $B_z$ lies on $\partial U$. An ignition stream $F_c=(W_c,Q_c)$ is \emph{regular} if \eqref{eq:regular-motion} holds and
\begin{equation}\label{eq:regular-marks}
  Q_c\cap[0,T]=\varnothing.
\end{equation}
The regularity events are independent over $c$. The reflection bound $\Pp(\sup_{s\le T}|W(s)|_\infty\ge u)\le4de^{-u^2/(2T)}$ and $1-e^{-\alpha T}\le\alpha T$ give
\begin{equation}\label{eq:beta}
  \beta:=\Pp(F_c\text{ is irregular})
  \le \beta_0(L)+\alpha T,
  \qquad
  \beta_0(L)=4d\exp\left\{-\frac{\eta^2h}{32\varepsilon}\right\}.
\end{equation}

For $z\in\Z^d$, let $G_z$ be the event that
\begin{enumerate}[label=\textup{(G\arabic*)},leftmargin=2.4em,itemsep=0.2em]
\item every ignition stream $F_c$, $c\in\cN_z$, is regular;
\item no principal particle in $\prin_z$ has a removal mark in $[0,T]$; and
\item for every rectangle class $U$ containing $B_z$ with $\mathcal X_U\ne\varnothing$, every $u\in\mathcal Q_U$, every $c\in\cN_z$ and every outside face-neighbor $V$ of $B_z$ for $U$, some principal path of $\prin_z$ comes within distance $1/4$ of $u+W_c(s)$ at some $s\in[T/4,T/2]$, stays in $U$ until that contact, and first leaves $U$ through the face $F_{z,V}$ before time $T$.
\end{enumerate}
A block is \emph{good} if $G_z$ occurs and \emph{bad} otherwise. Section~7 shows that, conditional on a regular ignition path, the number of relays in (G3) for a given face is Poisson with mean at least $c\lambda L^2/(\log L)^C$. With a union bound over the finitely many classes, net points and faces this gives the geometric failure bound
\begin{equation}\label{eq:gamma}
 \gamma_L=CL^d\exp\left\{-\frac{c\lambda L^2}{(\log L)^C}\right\}\longrightarrow0 .
\end{equation}

\begin{proposition}[One-block propagation]\label{prop:block-propagation}
Conditional on the full ignition-stream family, whenever all streams in $\cN_z$ are regular,
\begin{equation}\label{eq:rho}
  \Pp(G_z^c\mid(F_c)_c)
  \le \rho_L(\alpha)
  :=\gamma_L+\alpha\lambda|A_z|T.
\end{equation}
At any actual ignition record with $G_z$, the stopped propagation assertion is: for every finite infection cutoff $M$, either $M$ distinct labels have been infected by $\tau_z+T$, or all neighbors are colored and a certified accepted principal label from source $z$ is infected by that deadline. Consequently, suppose that only finitely many particle labels are infected by time $\tau_z+T$. If $B_z$ is ignited and $G_z$ occurs, then every nearest-neighbor block of $B_z$ is colored by time $\tau_z+T$, and at least one actual principal particle from source $z$ is infected.
\end{proposition}

A block can fail in two ways. An irregular ignition stream $F_y$ makes every block whose test uses that stream bad; write $I_y$ for this indicator. If all streams used by $z$ are regular, its own source can still fail the relay or removal-mark test; write $C_z$ for this second failure, with $C_z=0$ if a required stream is irregular. Conditional on the streams, the $C_z$ depend on independent sources. Product domination for finite-range dependence is standard~\cite{LiggettSchonmannStacey}; the following coupling gives an explicit density for an independent set covering both kinds of failure.

\begin{lemma}[Star-cover coupling]\label{lem:star-cover}
Let $(I_y)_{y\in\Z^d}$ be independent Bernoulli variables with parameter $\beta$. Let $\mathcal A$ contain the entire ignition-stream family, with each $I_y$ measurable in $\mathcal A$. Conditional on $\mathcal A$, let $(C_z)_z$ be independent indicators with conditional probabilities at most $\rho<1$. Suppose
\begin{equation}\label{eq:star-assumption}
  \1_{\{z\in S\}}
  \le C_z\vee\bigvee_{y\in\cN_z}I_y.
\end{equation}
Then $S$ is stochastically dominated by an independent Bernoulli field with parameter
\begin{equation}\label{eq:p-cover}
  p=1-(1-\rho)(1-\beta^{1/m})^m
  \le \rho+m\beta^{1/m},
  \qquad m=3^d.
\end{equation}
\end{lemma}

\begin{proof}
Let $q_z=\Pp(C_z=1\mid\mathcal A)\le\rho$. Using independent uniforms, enlarge $C_z$ to $Z_z\ge C_z$ so that, conditional on $\mathcal A$, the variables $Z_z$ are independent Bernoulli-$\rho$. This conditional product law is constant, so $(Z_z)_z$ is independent of the entire ignition-stream family.

Put $b=\beta^{1/m}$. For each $y$, construct $m$ Bernoulli-$b$ variables $(Y_{y,z}:z\in\cN_y)$ whose product equals $I_y$. One explicit construction is to sample an independent product Bernoulli-$b$ vector conditional on all entries being one when $I_y=1$, and conditional on not all entries being one when $I_y=0$. Since $b^m=\beta$, the unconditional vector has exactly the independent product Bernoulli-$b$ law. Do this independently for different $y$ and independently of $(Z_z)_z$.

Now define
\[
  Y_z=Z_z\vee\bigvee_{y\in\cN_z}Y_{y,z}.
\]
If $I_y=1$, every bit leaving $y$ is one, so \eqref{eq:star-assumption} gives $\1_{\{z\in S\}}\le Y_z$. Distinct targets use disjoint auxiliary bits and distinct $Z_z$, hence the $Y_z$ are independent. Their common probability of being zero is $(1-\rho)(1-b)^m$, which gives \eqref{eq:p-cover}. The inequality follows from $1-(1-b)^m\le mb$.
\end{proof}

Let
\begin{equation}\label{eq:bad-set}
  S=\{z\in\Z^d:G_z^c\}
\end{equation}
be the set of bad blocks. By \cref{prop:block-propagation} the conditional probability of each source failure is at most $\rho_L(\alpha)$, so \cref{lem:star-cover} covers $S$ by an independent Bernoulli field of parameter
\begin{equation}\label{eq:pL}
  p_L(\alpha)
  \le \rho_L(\alpha)+m\beta^{1/m}.
\end{equation}
The order of choices matters. First take $L$ large, so that missing a relay and excessive ignition motion are both unlikely; this makes $\gamma_L$ and $\beta_0(L)$ small. With $L$ and hence $T$ fixed, take $\alpha$ small, so that removal marks on the ignition streams and principal particles are unlikely. In this order \eqref{eq:pL} makes the density of the covering field as small as required.

\subsection{The survival argument}\label{subsec:survival-argument}\label{sec:main-proof}
We now prove \cref{thm:main}, assuming \cref{thm:source-decomp,prop:block-propagation,thm:ssp}. Throughout this subsection the epidemic, the coloring and $N_\alpha$ are those of the sewn input of \cref{subsec:inputs-sources}; the raw source paths need not coincide with the sewn physical paths after a replacement. Forced coloring can continue after the infection dies out, so the coloring does not by itself witness survival. On the event that only finitely many particles are infected, however, the coloring is an admissible SSP whose seeds are the bad blocks, and the seed event then gives infinitely many red blocks, each supplying an infected particle from its own source.

\begin{proposition}[Seed event implies epidemic survival]\label{prop:seed-survival}
Assume $p_L(\alpha)$ is small enough for \cref{thm:ssp}. On the seed-measurable event $E(S)$ of that theorem,
\begin{equation}\label{eq:E-implies-survival}
  N_\alpha=\infty
\end{equation}
almost surely.
\end{proposition}

\begin{proof}
We work on the sewn realization. Suppose instead that $E(S)$ occurs and $N_\alpha<\infty$. By \cref{lem:finite-speed}, the block coloring is admissible. Apply \cref{lem:ssp-embedding} below with seed set $S$. On $E(S)$ the resulting SSP has infinitely many red vertices. Every red block is good and ignited. By \cref{prop:block-propagation}, applied with a cutoff larger than $N_\alpha$, each such block supplies an infected principal particle accepted from its own source.

Choose one certified principal particle for every red block, using any fixed measurable ordering of the finitely many principal particles in bounded source windows. By \cref{thm:source-decomp}, accepted particles from distinct sources have distinct labels. Hence infinitely many distinct labels are infected, contradicting $N_\alpha<\infty$.
\end{proof}

The clocks of the comparison are read off the realized coloring times. A good ignited block colors all its neighbors within time $T$, whereas a forcing step takes time $\xi>T$. The embedding uses this difference to ensure that every red vertex is both good and ignited, while reproducing the coloring times up to a common rescaling.

\begin{lemma}[Embedding lemma]\label{lem:ssp-embedding}
Suppose every $z\in\Z^d$ has a finite coloring time $\tau_z$, a good/bad tag, and an ignited/forcing-only tag. Assume the sublevel sets of $\tau$ are finite, $\tau_0=0$, the root is ignited, and for constants $0<T\le a<\xi$:
\begin{enumerate}[label=\textup{(E\arabic*)},leftmargin=2.4em,itemsep=0.2em]
\item neighboring coloring times differ by at most $\xi$;
\item every nonroot ignited vertex has a neighboring predecessor earlier in time or earlier in a fixed causal order at a time tie;
\item every forcing-only vertex has a neighbor colored exactly $\xi$ earlier;
\item if $z$ is good and ignited, then every neighbor $y$ satisfies $\tau_y\le\tau_z+T$.
\end{enumerate}
Set $\kappa=\xi/a$. Then there is an admissible SSP with seed set equal to the bad vertices, parameter $\kappa$, and coloring times $\tau_z/a$. Every red vertex is good and ignited.
\end{lemma}

\begin{proof}
Fix a causal order $\prec$ among vertices colored at the same time. For a directed nearest-neighbor edge $(z,y)$ write $\Delta_{zy}=\tau_y-\tau_z$ and define unscaled red and blue clocks by
\begin{equation}\label{eq:red-clock}
R(z,y)=
\begin{cases}
\min\{\Delta_{zy},a\},&\Delta_{zy}>0,\\
0,&\Delta_{zy}=0\text{ and }z\prec y,\\
a,&\text{otherwise},
\end{cases}
\end{equation}
and
\begin{equation}\label{eq:blue-clock}
B(z,y)=
\begin{cases}
\Delta_{zy},&\Delta_{zy}>0,\\
0,&\Delta_{zy}=0\text{ and }z\prec y,\\
\xi,&\text{otherwise}.
\end{cases}
\end{equation}
After division by $a$, red clocks lie in $[0,1]$ and blue clocks in $[0,\kappa]$. Every zero edge points forward in the tie order, so zero edges are acyclic.

Proceed by induction over coloring time and then through the finite tie order. A previously red vertex is good and ignited. If $y$ is colored later, (E4) gives $0<\Delta_{zy}\le T\le a$, so the red clock on $(z,y)$ is exactly $\Delta_{zy}$; it cannot produce a premature arrival. A blue edge toward a later vertex also has clock exactly $\Delta_{zy}$. Thus no already colored vertex can color a target before its prescribed time.

Every ignited vertex has a predecessor by (E2), and the corresponding red or blue edge rings at the prescribed time. A forcing-only vertex $y$ has, by (E3), a predecessor $z$ with $\tau_y=\tau_z+\xi$. That predecessor cannot be red, because (E4) would imply $\tau_y\le\tau_z+T<\tau_z+\xi$. It is therefore blue, and its full blue clock colors $y$ blue at the prescribed time. Seeds are blue by definition. Hence every red vertex is good and ignited. Finiteness of time sublevel sets gives admissibility.
\end{proof}

To use the embedding on the event $\{N_\alpha<\infty\}$, we follow the coloring for all time. This is justified by \cref{lem:stopped-records}(b), applied on the sewn input: $N_\alpha<\infty$ is equivalent to the existence of a \emph{complete finite realization}, a history on the given paths and clocks with finitely many infected labels, which is contact-complete against all particles for all time and has exact finite ancestry, in the sense of \cref{subsec:solutions}.

\begin{lemma}[Finite infection implies finite-speed coloring]\label{lem:finite-speed}
On the event $\{N_\alpha<\infty\}$, only finitely many blocks are colored before every fixed finite time.
\end{lemma}

\begin{proof}
Fix $t<\infty$. Only finitely many labels are ever infected, and by \cref{prop:sewing} each is sewn finitely many times on $[0,t]$. Their physical paths on $[0,t]$ therefore have compact union. All primary ignition centers before time $t$ lie in a bounded set, hence all directly ignited rectangles lie in a bounded region of the lattice. Forced coloring can move at most $\lfloor t/\xi\rfloor$ additional nearest-neighbor steps. Therefore only finitely many blocks are colored by time $t$.
\end{proof}

\begin{proof}[Proof of \cref{thm:main}]
By \cref{prop:scaling}, it suffices to take $r=1$. Fix $d\ge2$, $\lambda>0$ and $\delta\in(0,1)$. Choose
\begin{equation}\label{eq:a-clock}
  a=\frac{\xi}{\kappa_d}.
\end{equation}
Since $T=\xi/h$ and $h\ge\kappa_d$, we have $T\le a<\xi$. On the event $\{N_\alpha<\infty\}$, only finitely many labels are infected by every deadline. The coloring rules give conditions (E1)--(E3) of \cref{lem:ssp-embedding}, \cref{lem:finite-speed} gives admissibility, and the finite-deadline form of \cref{prop:block-propagation} gives (E4) at every good ignited block. This is the setting of \cref{prop:seed-survival}.

It remains to make the covering density small. Choose $\bar p>0$ so small that the first inequality holds, and then define $b$ by the second:
\begin{align}
 \psi_d(\bar p)&<\delta,\label{eq:pbar}\\
 b&=\left(\frac{\bar p}{2m}\right)^m.\label{eq:b-choice}
\end{align}
Since $\beta_0(L)\to0$ and $\gamma_L\to0$, choose one finite $L$ so large that all preceding geometric requirements hold and
\begin{equation}\label{eq:L-choice}
  \beta_0(L)<\frac b2,
  \qquad
  \gamma_L<\frac{\bar p}{4}.
\end{equation}
For this fixed $L$, define
\begin{equation}\label{eq:alpha0}
  \alpha_0(d,\lambda,1,\delta)
  =\min\left\{
    \frac{b}{2T},
    \frac{\bar p}{4\lambda|A_0|T}
  \right\}>0.
\end{equation}
For every $0<\alpha<\alpha_0$, \eqref{eq:beta} and \eqref{eq:rho} give $\beta<b$ and $\rho_L(\alpha)<\bar p/2$. Thus \cref{lem:star-cover} gives
\begin{equation}\label{eq:pL-small}
  p_L(\alpha)
  \le \rho_L(\alpha)+m\beta^{1/m}
  <\bar p.
\end{equation}
The event $E(S)$ and \cref{prop:seed-survival} concern the sewn input. Its law and that of the original input agree for the epidemic stopped at its $M$th infection (\cref{prop:sewing}), and $\{N_\alpha\ge M\}$ is determined by that stopped epidemic. Hence
\begin{equation}\label{eq:sewn-transfer}
 \Pp_{\rm sewn}(N_\alpha=\infty)
 =\lim_{M\to\infty}\Pp_{\rm sewn}(N_\alpha\ge M)
 =\lim_{M\to\infty}\Pp_{\rm orig}(N_\alpha\ge M)
 =\Pp_{\rm orig}(N_\alpha=\infty)=\Theta_{d,\lambda,1}(\alpha).
\end{equation}
Therefore \cref{thm:ssp,prop:seed-survival} imply
\begin{equation}\label{eq:survival-lower}
  \Theta_{d,\lambda,1}(\alpha)
  \ge \Pp(E(S))
  \ge 1-\psi_d(p_L(\alpha))
  \ge 1-\psi_d(\bar p)
  >1-\delta,
\end{equation}
where $\psi_d$ may be replaced by its nondecreasing envelope. The same $L$ works throughout $(0,\alpha_0)$, so $\Theta_{d,\lambda,1}(\alpha)\to1$ as $\alpha\downarrow0$. Finally, scaling gives
\begin{equation}\label{eq:alpha0-range}
  \alpha_0(d,\lambda,r,\delta)
  =r^{-2}\alpha_0(d,\lambda r^d,1,\delta),
\end{equation}
which proves the theorem for every $r>0$.
\end{proof}

Nothing in this argument uses the value of $\lambda$ beyond the block estimates, which hold at every density; in particular the critical density is included. The inputs are proved as follows. Section~6 constructs the sources and proves \cref{thm:source-decomp}. Section~7 proves the freshness of principal particles, the relay estimate behind \eqref{eq:gamma}, and \cref{prop:block-propagation}. Section~8 justifies \cref{thm:ssp} from the work of Dauvergne and Sly and records the quantitative estimates on the enclosure used for growth and depletion below the threshold.

\section{Independent particle sources}\label{sec:sources}\label{sec:allocation}

First ownership prevents double counting. The epidemic itself determines which collar finds each particle, so independence of the block sources needs a separate argument. We track the Poisson law on untested paths through each query, then complete the undecided part of each source with independent filler.
The tagging, time shift and independent refill adapt the lattice trajectory construction of Dauvergne and Sly~\cite[Section~5, Proposition~5.1]{DauvergneSlySpread}.

Soft local times provide another coupling of trajectory collections with Poisson points~\cite[Section~4]{PopovTeixeira2015}.

The argument has three parts. \Cref{lem:stopped-query} identifies the conditional law of the untested part of the population after each step of the exploration. \Cref{lem:predictable-owner,lem:refill-invariant} assign the tested paths to their first owners and complete each source by independent filler, so that at every finite stage the completed sources are independent Poisson processes. \Cref{lem:source-stabilization} shows that the completed sources stabilize locally, which passes the product law to the limit. We call the atoms of $\Pi$ in \eqref{eq:raw-soup} \emph{raw paths}, to distinguish them from the atoms of the sources.

\subsection{A stopped Poisson query}
Consider one step of the exploration. From the record so far, fix the active collars, the rule for encountering an unexposed path, and the next scheduled operation if no encounter intervenes. Keep this plan fixed until the first encounter or the scheduled deadline. Record all paths revealed at that instant, including the full batch in any collar activated at the deadline. The record also tells us which earlier encounters were tested for and found absent. If a newly revealed particle triggers an ignition, the resulting collar test starts a new query at the same physical time. The following lemma identifies the law on paths left untested by this procedure.

\begin{lemma}[Stopped query]\label{lem:stopped-query}
Let $\Pi_0$ be a Poisson random measure on a standard measurable space $E$ with sigma-finite intensity $\mu$, and let $Z$ be independent initial randomness. Start with $\mathcal A_0=\varnothing$ and $\mathcal H_0=\sigma(Z)$. At each finite stage $n$, select the query plan measurably from the recorded history $\mathcal H_n$, with the encounter rule jointly measurable in the history and $x$, and with a measurable scheduled deadline and test batch. Assume that the bounded-time encounter tests, including any scheduled batch, have finite intensity. Freeze this plan until the query ends at the first new encounter or the scheduled deadline. Reveal the entire stopping fiber and any scheduled batch activated at that deadline, retaining the complete exposed configuration and all tested absence information. Write $D_n\subset\mathcal A_n^c$ for the newly tested set and set $\mathcal A_{n+1}=\mathcal A_n\cup D_n$. Define $\mathcal H_{n+1}$ to be exactly the sigma-field generated by the previous history, the chosen plan, the query stop and $\Pi_0|_{D_n}$. Then, at every finite completed stage, $\Law(\Pi_0|_{\mathcal A_n^c}\mid\mathcal H_n)=\PPP(\mu|_{\mathcal A_n^c})$. In particular, each next query preserves this conditional remainder law. All records are represented by measurable versions; the sigma-fields here are generated by those versions.
\end{lemma}

\begin{proof}
This is the Poisson stopping-set remainder principle; see \cite[Appendix~A, (A.1) and Theorem~A.3]{LastPeccatiYogeshwaran}. With the previous history fixed, push the current untested intensity forward under $x\mapsto(g(x),x)$, where $g$ is the frozen encounter rule and a scheduled batch is assigned its deadline. Independent restrictions give the strict-future Poisson remainder at grid-valued query stops. Approximate a general stop from above by dyadic grid stops. Finite-intensity localization and conditional Laplace functionals pass to the limit. Removing the entire stopping fiber leaves the strict untested region. Iterate over queries and exhaust the intensity space. The lemma applies because the whole fiber and absence information are recorded, and reactions start a new frozen query.
\end{proof}

\subsection{Exploration stages and the remainder invariant}\label{subsec:exploration-stages}
Let $\mathcal A_n\subset\cW$ be the path-space set tested through stage $n$. Thus $\mathcal A_n$ contains every possible raw path whose presence or absence has been determined, not merely the atoms of $\Pi$ that were actually found. Let $\cH_n$ be exactly the sigma-field generated by the following initial parameter and finite-stage record:
\begin{enumerate}[label=\textup{(\roman*)},leftmargin=2.3em,itemsep=0.15em]
\item the full root and ignition-stream parameter family $(F_z)_z$, sampled independently of the raw Poisson population;
\item all raw atoms exposed through stage $n$;
\item all previous query plans and stopping times, the tested sets $\mathcal A_0,\ldots,\mathcal A_n$, and the ownership assignments on tested trajectories decoded from those records; and
\item all absence information learned from those tests.
\end{enumerate}
We use the measurable histories supplied by this finite causal-record construction. They agree almost surely with the chronological query records of the particle process on one common event for every finite stage. Reaction states, ownership candidates and activation times are measurable decodings of these records; previously assigned owners agree on the already tested domain. Consequently these derived quantities add no information about the untested population. A stage ends immediately after one first-encounter revelation or one scheduled collar activation. If a newly revealed particle causes an infection and hence a new block activation at the same physical time, that activation is the next stage.

The record $\cH_n$ thus determines the plan for the next query. Its bounded-space, finite-time tests have finite intensity by \cref{lem:local-finite}. Applying \cref{lem:stopped-query} gives

\begin{equation}\label{eq:conditional-remainder}
  \Law\bigl(\Pi|_{\mathcal A_n^c}\mid\cH_n\bigr)
  =\PPP\bigl(\mu_\alpha|_{\mathcal A_n^c}\bigr).
\end{equation}
Equation~\eqref{eq:conditional-remainder} is the only place where we use a conditional Poisson law for the unexposed population.

\subsection{Tagged path space and the finite-stage owner map}
Introduce one copy of path space for each block,
\begin{equation}\label{eq:tagged-space}
  \mathcal V=\bigsqcup_{z\in\Z^d}\{z\}\times\cW,
  \qquad
  \nu=\sum_{z\in\Z^d}\delta_z\otimes\mu_\alpha.
\end{equation}
If a tested raw path $w$ is first exposed through block $z$, define
\begin{equation}\label{eq:J-map}
  J_n(w)=\bigl(z,\theta_{\tau_z}w\bigr),
  \qquad
  K_n=J_n(\mathcal A_n).
\end{equation}
The set $K_n$ is the portion of the tagged source space that has already been decided by the raw exploration.  Once a path has received an owner, neither its owner nor the activation time of that owner changes.  Hence
\begin{equation}\label{eq:Kn-increasing}
  K_n\subseteq K_{n+1}.
\end{equation}

To compute the intensity transferred in the next query, we extend $J_n$ to a map $T_n$ on possible paths. With the current record fixed, the extension assigns a hypothetical owner to each untested path. Agreement with the actual exploration is needed only through the next query; its outcome will determine the next map.

\begin{lemma}[Predictable completion of the owner map]\label{lem:predictable-owner}
Fix $n$ and condition on $\cH_n$.  There is a measurable injective map
\[
  T_n:\cW\longrightarrow\mathcal V
\]
with image $M_n=T_n(\cW)$ such that:
\begin{enumerate}[label=\textup{(\alph*)},leftmargin=2.2em,itemsep=0.2em]
\item $T_n=J_n$ on $\mathcal A_n$;
\item $T_n$ agrees with the actual first-owner allocation throughout the entire next exploration query; and
\item
\begin{equation}\label{eq:pushforward}
  (T_n)_*\bigl(\mu_\alpha|_{\mathcal A_n^c}\bigr)
  =\nu|_{M_n\setminus K_n}.
\end{equation}
\end{enumerate}
\end{lemma}

\begin{proof}
Freeze the history $\cH_n$ and the next query described in Section~\ref{subsec:exploration-stages}.  If that query reaches its scheduled operation without encountering a new raw atom, perform that operation and then, for the sole purpose of defining $T_n$, continue the block coloring by deterministic forced expansion only.  No reaction of a hypothetical newly discovered particle is included in this continuation.

Forced expansion reaches lattice distance of order $t/\xi$ by elapsed time $t$.  Every path in $\cW$ has sublinear spatial growth, so the linearly expanding union of collars eventually catches it.  Every raw path therefore receives a first hypothetical owner.  Let $E_z^{(n)}$ be the set of paths whose first hypothetical owner is $z$, and let $t_z^{(n)}$ be the deterministic activation time of that owner under the frozen continuation.  The sets $(E_z^{(n)})_z$ form a countable measurable partition of $\cW$, and we set
\begin{equation}\label{eq:T-piece}
  T_n(w)=\bigl(z,\theta_{t_z^{(n)}}w\bigr),
  \qquad w\in E_z^{(n)}.
\end{equation}
By construction, this map agrees with all already assigned owners and with the actual owner rule until the next query ends.  Distinct owner tags separate the images of different partition elements, while each time shift is invertible on its own element; hence $T_n$ is injective.

For a fixed history the sets $E_z^{(n)}$ and the times $t_z^{(n)}$ are deterministic.  Lemma~\ref{lem:stationarity} gives
\[
  (\theta_{t_z^{(n)}})_*(\mu_\alpha|_{E_z^{(n)}})
  =\mu_\alpha|_{\theta_{t_z^{(n)}}E_z^{(n)}}.
\]
Summing this identity over the disjoint owner classes and attaching the owner tags proves \eqref{eq:pushforward}.  Notice that we have used stationarity only for deterministic shifts after conditioning on $\cH_n$; no assertion about arbitrary random time shifts is needed.
\end{proof}

\subsection{The refill invariant}
Take an independent filler process
\begin{equation}\label{eq:filler}
  \Pi_*\sim\PPP(\nu),
\end{equation}
independent of $(\Pi,(F_z)_z)$, and define
\begin{equation}\label{eq:Pi-hat}
  \widehat\Pi_n
  =J_n(\Pi|_{\mathcal A_n})+\Pi_*|_{K_n^c}.
\end{equation}
Thus the part of tagged path space already decided by the raw exploration is filled with the corresponding raw atoms, while everything not yet decided is filled with the independent process $\Pi_*$.  As $n$ grows, filler atoms are deleted only when the corresponding region of tagged path space becomes decided.

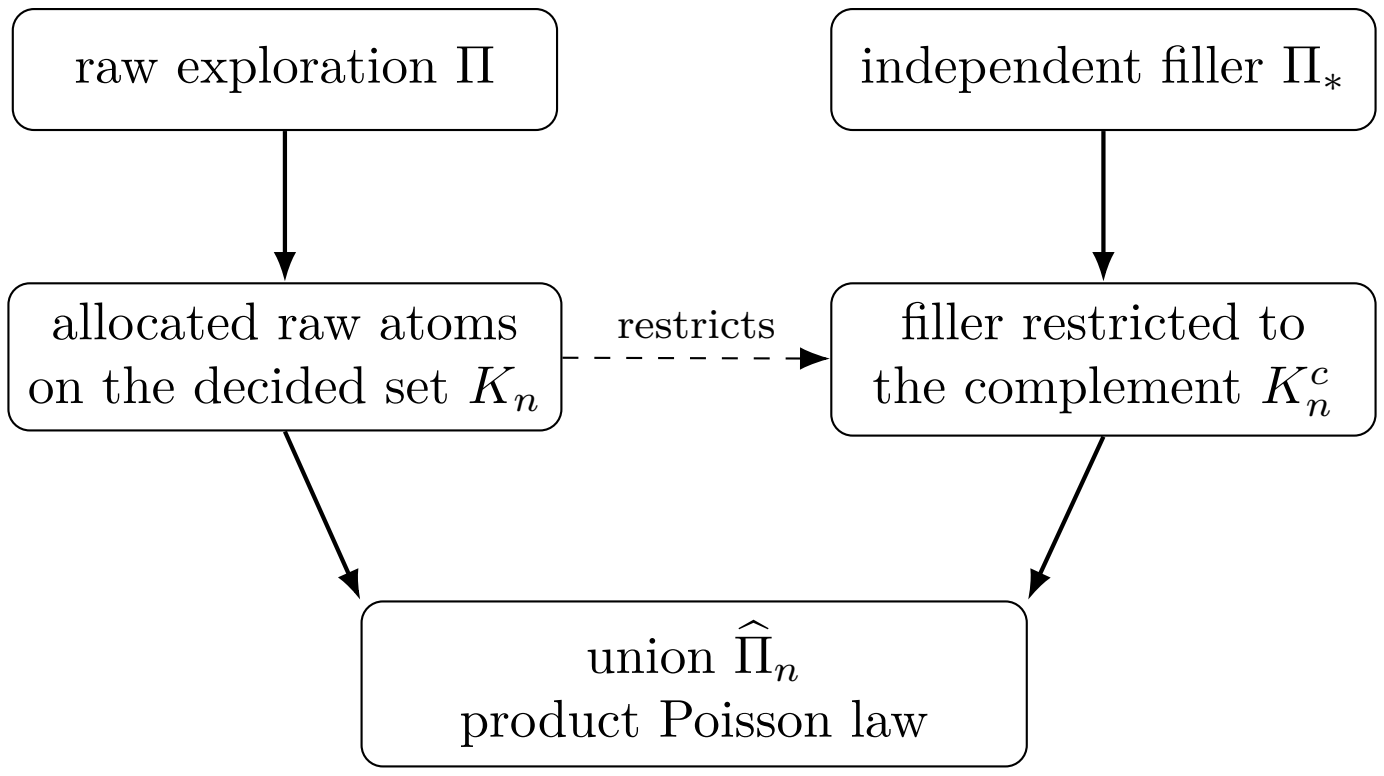
\begin{figure}[htbp]
\centering
\begin{tikzpicture}[node distance=1.0cm and 1.8cm,every node/.style={font=\small,align=center}]
  \node[draw,rounded corners,minimum width=3.6cm,minimum height=.8cm] (raw) {raw exploration $\Pi$};
  \node[draw,rounded corners,right=of raw,minimum width=3.6cm,minimum height=.8cm] (filler) {independent filler $\Pi_*$};
  \node[draw,rounded corners,below=of raw,minimum width=3.6cm,minimum height=.9cm] (decided) {allocated raw atoms\\on the decided set $K_n$};
  \node[draw,rounded corners,below=of filler,minimum width=3.6cm,minimum height=.9cm] (remaining) {filler restricted to\\the complement $K_n^c$};
  \node[draw,rounded corners,below=1.1cm of $(decided.south)!.5!(remaining.south)$,minimum width=4.4cm,minimum height=.9cm] (union) {union $\widehat\Pi_n$\\product Poisson law};
  \draw[-{Latex[length=2mm]},thick] (raw) -- (decided);
  \draw[-{Latex[length=2mm]},thick] (filler) -- (remaining);
  \draw[-{Latex[length=2mm]},dashed] (decided) -- node[above,font=\scriptsize] {restricts} (remaining);
  \draw[-{Latex[length=2mm]},thick] (decided.south) -- (union.north west);
  \draw[-{Latex[length=2mm]},thick] (remaining.south) -- (union.north east);
\end{tikzpicture}
\caption{Allocated raw atoms and independent filler are separate inputs. The exploration determines where filler is retained. Their union has the product Poisson law at every finite stage; local stabilization gives the completed sources. Only accepted raw atoms are used as physical particles.}
\label{fig:source-allocation}
\end{figure}

\begin{lemma}[Finite-stage refill invariant]\label{lem:refill-invariant}
Conditional on the entire ignition-stream family, $\widehat\Pi_n$ has law $\PPP(\nu)$ for every finite stage $n$.
\end{lemma}

\begin{proof}
Fix $n$ and condition first on $\cH_n$.  By \eqref{eq:conditional-remainder} and Lemma~\ref{lem:predictable-owner},
\begin{equation}\label{eq:Yn}
  Y_n=T_n(\Pi|_{\mathcal A_n^c})+\Pi_*|_{M_n^c}
\end{equation}
is a Poisson random measure on $K_n^c$ with intensity $\nu|_{K_n^c}$.  Indeed, the first term is Poisson on $M_n\setminus K_n$ by the mapping theorem and \eqref{eq:pushforward}, the second is an independent Poisson process on the disjoint complement $M_n^c$, and their union fills $K_n^c$.

During the next query, the newly decided tagged set is $K_{n+1}\setminus K_n$.  Lemma~\ref{lem:predictable-owner}(b) says that $T_n$ agrees with the true allocation on this entire query.  Therefore the restriction of $Y_n$ to $K_{n+1}\setminus K_n$ is exactly the image of the newly exposed raw atoms.  Applying the stopped-query lemma to $Y_n$ through the fixed map $T_n$ shows that, conditional on $\cH_{n+1}$, its restriction to $K_{n+1}^c$ is still Poisson with intensity $\nu|_{K_{n+1}^c}$.

Equivalently, for every nonnegative $f$ supported on a finite-$\nu$ set,
\begin{align}\label{eq:refill-Laplace}
&\Ee\left[e^{-\int f\,\dd\widehat\Pi_{n+1}}\mid\cH_n\right]\\
&\quad=
  e^{-\int f\,\dd J_n(\Pi|_{\mathcal A_n})}
  \exp\left\{-\int_{K_n^c}(1-e^{-f})\,\dd\nu\right\}\notag\\
&\quad=
  \Ee\left[e^{-\int f\,\dd\widehat\Pi_n}\mid\cH_n\right].\notag
\end{align}
At stage zero the tested set is empty and $\widehat\Pi_0=\Pi_*$.  Induction in $n$, followed by the tower property, proves that conditional on the ignition streams every $\widehat\Pi_n$ has the $\PPP(\nu)$ law.
\end{proof}

\begin{remark}\label{rem:refill-mental-model}
The filler process is bookkeeping, not an extra physical population.  An atom of $\Pi_*$ is discarded as soon as its location in tagged path space is tested.  Whenever the epidemic later uses a source atom, the first-owner rule will guarantee that the atom lies in a tested part of source space and therefore came from the raw population.  The filler is needed only to make the \emph{unseen} part of each source look like an independent stationary Poisson reservoir.
\end{remark}

\subsection{Passage to full source processes}
The finite-stage invariant must be completed on the infinite tagged space.  Local stabilization gives the required limiting random measure.

\begin{lemma}[Local stabilization]\label{lem:source-stabilization}
Let $D\subset\mathcal V$ be deterministic with $\nu(D)<\infty$.  Then $\widehat\Pi_n|_D$ stabilizes almost surely as $n\to\infty$.
\end{lemma}

\begin{proof}
Let $I_n(D)$ be the number of inserted raw atoms in $D$.  The sequence $I_n(D)$ is nondecreasing.  Since inserted atoms are among the atoms of $\widehat\Pi_n$,
\[
  I_n(D)\le \widehat\Pi_n(D).
\]
Lemma~\ref{lem:refill-invariant} gives $\Ee\widehat\Pi_n(D)=\nu(D)$, and hence
\[
  \sup_n \Ee I_n(D)\le\nu(D)<\infty.
\]
A nondecreasing integer-valued process with uniformly bounded expectation has an almost surely finite limit, so only finitely many raw atoms are ever inserted in $D$.  The filler process has only finitely many atoms in $D$, and each is deleted at most once because $K_n$ is increasing.  After the last insertion and deletion in $D$, the restriction $\widehat\Pi_n|_D$ no longer changes.
\end{proof}

Choose a countable exhaustion $D_1\subset D_2\subset\cdots\uparrow\mathcal V$ with $\nu(D_j)<\infty$.  Lemma~\ref{lem:source-stabilization} defines a locally finite limiting random measure $\widehat\Pi_\infty$.  Since every finite-stage conditional Laplace functional is that of $\PPP(\nu)$, the same is true in the limit on each $D_j$.  Hence, conditional on the ignition streams,
\begin{equation}\label{eq:limit-ppp}
  \widehat\Pi_\infty\sim\PPP(\nu).
\end{equation}
Its fibers over the owner tags are therefore independent copies of $\PPP(\mu_\alpha)$.

\begin{proof}[Proof of \cref{thm:source-decomp}]
Let $\cP_z$ be the $z$th fiber of $\widehat\Pi_\infty$.  Equation~\eqref{eq:limit-ppp} gives the product Poisson law and independence from the ignition streams.

For (a), the first exposure of $w$ inserts its owner tag and its shift by the owner's activation time permanently into $K_n$, hence into the limiting source. The encounter may occur after activation.

For (b), consider the query at which the exploration accepts an atom with first owner $z$. Its inverse shift belongs to the domain tested by that query, where the filler has been removed. The atom is therefore the image of a raw particle. This also applies to a query recorded at the terminal time. The injective owner map and its tags identify distinct raw labels, which are preserved by sewing. On a nonaccumulating history the exploration reaches every finite horizon. Forced expansion grows linearly while every path in $\cW$ is sublinear, so the exploration eventually tests every such path. The reached correspondence then gives the full first-owner correspondence.

For (c), local stabilization in \cref{lem:source-stabilization} also applies when the times of the exploration stages have a finite limit. Equation~\eqref{eq:limit-ppp} gives the product law for the completed field.
\end{proof}

\section{Freshness and one-block propagation}\label{sec:propagation}

This section proves the two facts about one block that the survival argument of \cref{subsec:survival-argument} takes as given. \Cref{lem:freshness} shows that, at an activation of a block reached by the exploration, a principal atom of its source is an original particle that is still susceptible immediately before that activation's infection cascade, and that the principal particles keep independent forward paths and clocks. \Cref{lem:relay-count} counts the relays that carry infection from an ignition path across a prescribed face; with it we prove \cref{prop:block-propagation}. The domination of the bad-block field (\cref{lem:star-cover}) was proved in \cref{subsec:good-blocks}.

\subsection{Susceptible particles from backward cones}\label{sec:fresh}

Look backward from a reached activation of $D_z$. The coloring-time
bound forces any block active $s$ units earlier to be far enough away
that a path satisfying the cone bound below misses its collar. At the
activation time itself the path lies in the core $A_z$, clear of collars
processed earlier at that same time. Its first exposure is thus to $D_z$:
the source atom identifies an original particle, and an earlier infection
would have required an earlier exposure. The selection uses the position
at activation and the backward increments, leaving independent forward
paths and removal clocks for the relay estimate.

\begin{lemma}[Freshness]\label{lem:freshness}
Assume $L>16$. Every principal source atom is accepted from its own source when $D_z$ is activated and, immediately before that activation's infection cascade, its corresponding physical particle has not previously been infected.

Moreover, the positions $w(0)$ of the principal particles form a homogeneous Poisson process on $A_z$ with intensity $\lambda q$, where
\begin{equation}\label{eq:q-lower}
  q\ge 1-2d\exp\left\{-\frac1{32d\varepsilon}\right\}.
\end{equation}
Conditional on these positions, the forward Brownian increments and removal marks of the principal particles retain their original independent laws.
\end{lemma}

\begin{proof}
Fix a path satisfying \eqref{eq:backward-cone}. Suppose another block $B_y$ was colored by absolute time $\tau_z-s$. By \eqref{eq:tau-lipschitz},
\[
  |y-z|_1\ge s/\xi.
\]
Set $u=s/(d\xi)$. Since $y\neq z$, $|y-z|_\infty\ge\max\{1,u\}$. The distance from $Lz$ to the collar $D_y$ is at least
\[
  L\bigl(\max\{1,u\}-1/2\bigr)-2.
\]
On the other hand, the shifted principal path at relative time $-s$ is at infinity-norm distance at most
\[
  |w(0)-Lz|_\infty+|w(-s)-w(0)|_\infty
  \le L\left(\frac14+\frac u8\right)
\]
from $Lz$. The gap is therefore at least
\begin{equation}\label{eq:cone-gap}
  L\left(\max\{1,u\}-\frac34-\frac u8\right)-2
  \ge \frac L8-2>0.
\end{equation}
Hence the path cannot meet any collar that was activated at a strictly earlier physical time.  We also have to exclude collars processed earlier in the same equal-time queue.  Such a collar belongs to a block $y\neq z$.  At time $\tau_z$ the principal position lies in $A_z$, while
\[
  \dist_\infty(A_z,D_y)
  \ge L-\frac L8-\frac L2-2
  =\frac{3L}{8}-2>0
\]
for every nearest possible distinct block $y$, and the separation is larger for more distant blocks.  Thus the position at activation cannot already lie in a previously processed collar.  The path is therefore first exposed through $D_z$ and is accepted by \cref{thm:source-decomp}.  Since every possible unit-distance contact with an infective is contained in an active collar, the exposure-causality observation in \cref{subsec:blocks} rules out any earlier infection.

For the intensity, the cone condition depends only on the backward Brownian increments.  We recall the elementary linear-barrier estimate.  If $B$ is one-dimensional Brownian motion and $a,b>0$, then
\begin{equation}\label{eq:linear-barrier}
  \Pp\bigl(\exists s\ge0:B(s)\ge a+bs\bigr)\le e^{-2ab}.
\end{equation}
Indeed, $M_s=\exp\{2bB(s)-2b^2s\}$ is a nonnegative martingale.  On the event that $B$ first crosses the line $a+bs$, the stopped martingale is at least $e^{2ab}$; optional stopping at the crossing time truncated at $n$ and then Fatou's lemma give \eqref{eq:linear-barrier}.  Apply the estimate with $a=L/8$ and $b=L/(8d\xi)$, and take a union bound over two signs and $d$ coordinates.  Since $\xi=\varepsilon L^2$, the failure probability is at most $2d e^{-1/(32d\varepsilon)}$.  Restricting a Poisson process by this backward-path event gives the claimed principal process.  Finally, conditional on $w(0)$, the backward Brownian increments are independent of the forward increments and of the mark process, so the forward dynamics of the retained particles are unchanged.
\end{proof}

With the choice \eqref{eq:eps-choice} of $\varepsilon$ we have $q\ge3/4$.

\subsection{Propagation through a block}\label{sec:block-estimate}

Fix an ignited block $B_z$ and a face it shares with a neighbor outside
the ignition rectangle. Consider one principal particle on a history
that reaches the relay deadline. The ignition particle stays infectious
inside the colored rectangle. A relay meets it there and then leaves
through the chosen face. If the relay is still susceptible at contact,
it becomes infected; if it was infected earlier, the absence of removal
marks throughout the relay window keeps it infectious. Until it leaves
the rectangle it remains in colored blocks, so its path is still the
source path used in the estimate. It enters the chosen neighbor while
infectious and colors it if necessary.

Neighbors inside the rectangle are already colored at ignition. A relay
for each outward face therefore suffices for all neighbors. On a good
block, \cref{prop:block-propagation} gives the following alternative by
the deadline: either the finite infection cutoff has been reached, or
all neighbors are colored and source $z$ has supplied an actual infected
label. First ownership makes these labels distinct across successful blocks.

\subsubsection{Uniform Brownian relay estimate}
A long total contact time could come from a single particle lingering
near the ignition path. After a path first makes contact, its expected
remaining occupation in the contact neighborhood is at most $J_d(T)$,
defined in \eqref{eq:Jd-def}. Dividing the expected total occupation by
this bound gives a lower bound on the expected number of distinct paths
making contact. We then estimate how many of these paths leave through
the prescribed face.

For $u\ge0$ and $t>0$, we use the usual reflection and Gaussian bridge bounds~\cite{RevuzYor}:
\begin{equation}\label{eq:max-bound}
 \Pp(\sup_{s\le t}|W(s)|_\infty\ge u)\le4d e^{-u^2/(2t)},
 \qquad
 \Pp(\sup_{s\le t}|\beta(s)|_\infty\ge u)\le2d e^{-2u^2/t}.
\end{equation}
Here $\beta$ is a centered Brownian bridge of duration $t$. These standard estimates give the following local SIR certificate.

Recall the rectangle classes, the sets $\mathcal X_U$, the nets $\mathcal Q_U$ and regular motion \eqref{eq:regular-motion} from \cref{subsec:good-blocks}. Since $\mathcal X_U$ lies in a box of side at most $2L$, a maximal separated subset gives a net with
\begin{equation}\label{eq:net-cardinality}
 |\mathcal Q_U|\le CL^d.
\end{equation}
By \eqref{eq:Ux-ball}, every $u\in\mathcal X_U$ has maximum-norm distance at least $\eta L$ from $U^c$. Regularity therefore gives
\[
 \dist_\infty(b(s),U^c)\ge\frac34\eta L>1,\qquad 0\le s\le T.
\]
The source core $A_z$ has clearance at least $3L/8$ from $U^c$. Contact points within Euclidean distance $1/4$ of $b(s)$ consequently also have clearance of order $L$. Fix small geometric constants $a_0,a_f\in(0,\eta/4)$, depending only on $d,\eta$, for the interior clearance and the target cubes used in the proof below.

For an outside face-neighbor $V$ the prescribed exit patch is the full face $F_{z,V}=\partial U\cap B_z\cap V=B_z\cap V$, of side length $L$. The finite relay requirements use these specified shared faces. All contact distances in the relay estimate and its net approximation are Euclidean.

\begin{lemma}[Distinct complete relays]\label{lem:relay-count}
Conditional on a regular ignition path, for each prescribed shared face $F_{z,V}$, the number of principal source paths that contact $b$ within distance $1/4$ during $[T/4,T/2]$, stay in $U$ until that contact, and first leave $U$ through that patch before $T$, is Poisson with mean at least
\begin{equation}\label{eq:relay-mean}
 M_L\ge\frac{c\lambda L^d T^{1-d/2}e^{-Ch}}{\log(T+2)}
 \ge\frac{c\lambda L^2}{(\log L)^C}.
\end{equation}
\end{lemma}
\begin{proof}
The Gaussian density and the bridge estimate give, for interior endpoints with boundary clearance at least $a_0L$ and $s\in[T/16,T]$, the killed-kernel bound
\begin{equation}\label{eq:killed-kernel}
 p_U(s,x,y)\ge cT^{-d/2}e^{-CL^2/T}\ge cT^{-d/2}e^{-Ch}.
\end{equation}
Indeed the endpoint cost is $e^{-CL^2/T}$ and the straight segment stays away from the boundary; a bridge tube has probability bounded below. Campbell's formula~\cite[Chapter~2]{LastPenrose}, applied to
\[
 R(w)=\int_{T/4}^{T/2}\1_{\{s<\tau_U,\ |w(s)-b(s)|\le1/4\}}\,\dd s,
\]
therefore gives
\begin{equation}\label{eq:occupation-lower}
 \Ee\left[\sum_{w\in \prin_z}R(w)\mid b\right]
 \ge c\lambda L^dT^{1-d/2}e^{-Ch}.
\end{equation}
For the occupation estimate after first contact, compare the lattice calculation in~\cite[Lemmas~4.8--4.9]{DauvergneSlySIR} and the Brownian detection calculation in~\cite[proof of Lemma~2.4]{PeresSinclairSousiStauffer}.
To count distinct paths, stop each path at its first contact. The Gaussian upper bound, uniformly in the subsequently prescribed center $b(s)$, bounds its expected further occupation by
\begin{equation}\label{eq:Jd-def}
 J_d(T)=\int_0^T\min\{1,c_ds^{-d/2}\}\,\dd s\le C_d\log(T+2),\qquad d\ge2.
\end{equation}
The strong Markov property thus bounds the expected number of distinct contacts below by \eqref{eq:occupation-lower} divided by $J_d(T)$.

From each contact point, use one interval of length $T/8$ to reach a small cube at distance $a_fL$ inside the chosen face patch, and a second such interval to cross into its outside neighbor. Choose both cubes and the crossing tube away from the other faces and away from the edges of the patch. The killed kernel and the Gaussian bridge estimate give conditional success probability at least $ce^{-Ch}$. These two intervals fit before $T$. Multiplying this factor by the distinct-contact lower bound proves the first inequality in \eqref{eq:relay-mean}; $T=\varepsilon L^2/h$ and $h=\log\log L$ give the second. Conditional on $b$, the complete path condition is a deterministic measurable thinning of a Poisson source, so the count is Poisson~\cite[Chapter~5]{LastPenrose}.
\end{proof}

The zero-count probability is at most $e^{-M_L}$. Taking the union over the finite rectangle and primary-index classes, the $CL^d$ net points, and the bounded number of face patches gives
the bound \eqref{eq:gamma}.
This is one geometric failure bound uniform over all admissible ignition positions and regular neighboring streams. The net slack will convert radius $1/4$ into an actual contact distance at most $3/8$.

\begin{proof}[Proof of \cref{prop:block-propagation}]
Recall the good-block event $G_z$ of \cref{subsec:good-blocks}.
Conditional on regular neighboring ignition streams, the union bound leading to \eqref{eq:gamma} controls all geometric relay requirements.  The source marks are independent of the backward-cone selection and of all forward Brownian data.  By Lemma~\ref{lem:freshness},
\[
  \Ee|\prin_z|=\lambda q|A_z|\le\lambda|A_z|.
\]
For one principal particle the probability of a mark in $[0,T]$ is at most $\alpha T$.  Campbell's formula therefore bounds the expected number of principal particles with such a mark by $\alpha\lambda|A_z|T$.  Markov's inequality and a union bound prove \eqref{eq:rho}.

Fix a finite infection cutoff. If it is reached by the deadline, the alternative is satisfied. Otherwise the stopped history realizes the entire certificate window, in which we verify the following pathwise propagation. The finite-deadline conclusion follows by choosing a cutoff larger than the actual number infected by the deadline. Suppose $B_z$ is ignited at physical location $x$, with primary block $c$.  Then $c\in\cN_z$. Since $B_z$ is newly colored at this ignition, $\tau_z=\tau_c$; thus the relative window $[0,T]$ of $F_c$ is the same physical window $[\tau_z,\tau_z+T]$ used by source $z$. The entire rectangle $U_x$ is colored by time $\tau_z$. Regularity keeps the ignition trajectory at maximum-norm distance at least $3\eta L/4>1$ from $U_x^c$ until time $\tau_z+T$.  Consequently that trajectory cannot trigger another primary ignition during the certificate window, so the physical trajectory used by the epidemic remains exactly the prescribed stream $x+W_c$.  The absence of marks in $Q_c\cap[0,T]$ keeps it infectious.

Choose a net point $u$ belonging to the same rectangle class and satisfying $|x-u|\le1/8$.  The corresponding relay certificate supplies a principal path that comes within distance $1/4$ of $u+W_c(s)$ at some $s\in[T/4,T/2]$.  Therefore its distance from the actual ignition trajectory $x+W_c(s)$ is at most
\begin{equation}\label{eq:contact-slack}
  \frac14+\frac18=\frac38<1.
\end{equation}
At that time the two particles are within infection range.

By Lemma~\ref{lem:freshness}, the principal particle was susceptible immediately before activation of source $z$.  Between activation and the certified contact it may already have been infected by some other infectious particle; this causes no difficulty.  If it is still susceptible, the certified contact infects it.  If it was infected earlier, condition (G2) implies that no removal mark occurs during the whole interval $[0,T]$, so it is still infectious at the certified contact and throughout the remainder of the relay.  Thus competing infections can only make the relay infected earlier; they cannot invalidate the certificate.

Before its designated exit, the relay remains inside $U_x$, whose blocks are already colored. Hence the relay itself cannot trigger a new primary ignition and its physical driver is still the raw source path used in the certificate. It may infect a particle in an uncolored block across the boundary; in that case the newly infected recipient is the triggering label, and the operation colors that block immediately. Such a transmission does not resample the relay's path.  At its first exit through the prescribed face it is infectious and enters the designated outside neighboring block, which is colored immediately unless it was colored already.  The good-block event includes such a relay for every outward face-neighbor, while all neighbors lying inside $U_x$ were colored at the original ignition.  Hence every nearest neighbor of $B_z$ is colored by $\tau_z+T$.

Finally, every constituent block of $U_x$ has at least one face-neighbor outside $U_x$.  For $B_z$ itself, at least one of the outward relay requirements therefore corresponds to a genuine traversal out of the ignition rectangle.  The associated principal particle is an accepted source atom and is infected in the actual epidemic.  This proves the second assertion.
\end{proof}

\begin{remark}\label{rem:block-summary}
Conditional on the regular ignition path, the complete relays for a given
face form a Poisson restriction of the source. A lower bound $M_L$ on
their mean thus bounds the probability of missing that face by $e^{-M_L}$.

\end{remark}

\section{Competing growth}\label{sec:competing-growth}

This section collects what we use about the Sidoravicius--Stauffer process. \Cref{prop:ssp-estimates} records the quantitative consequences of the Dauvergne--Sly multiscale analysis: exhaustion of a sparse seed field, the size and density of its enclosure, and local approximation. It is used for growth in \cref{sec:growth} and for depletion in \cref{sec:subcritical-herd}. We then deduce \cref{thm:ssp}, which was used in the survival argument.

The proof of \cref{thm:ssp} uses exhaustion, enclosure domination and the component and density bounds. For cumulative growth the filled red region and the count of actual red sites give different conclusions. The local approximation and diameter estimates also control depletion and the distance to the physical trace.

\begin{proposition}[Quantitative SSP comparison]\label{prop:ssp-estimates}
Use the SSP parameters and admissibility of \cref{thm:ssp}, with bad seeds coupled inside an independent Bernoulli field of density $p\le p_0(d)$ sufficiently small. Write $D_1(x,R)=\{w:|w-x|_1\le R\}$ and $D_1(R)=D_1(0,R)$. Let $\mathfrak R(s),\mathfrak B(s)$ be the sites colored red and blue by SSP time $s$ and write $S^*$ for the independent covering field. For a seed set $A$, start with all its seeds unassigned. At step $k\ge1$ assign to $A_k$ every remaining seed having no other remaining seed at $\ell^1$-distance in $(0,r_1/3]$ for $k=1$, or in $[r_{k-1},r_k/3]$ for $k\ge2$. Remove this layer before the next step. The field is \emph{exhausted} if $A=\bigcup_k A_k$. The scales are those of \cite[Section~2.2]{DauvergneSlySpread}: integers $r_0=1\le r_1<r_2<\cdots$ with
\[
 \prod_{i\ge0}\Bigl(1+\frac{10^{12}r_i}{r_{i+1}}\Bigr)<2
 \qquad\text{and}\qquad r_{i+1}=(i+1)^2r_i\ \text{for all large }i.
\]
In particular $r_{i+1}\ge10^{12}r_i\ge10^4r_i$ for every $i$, and $r_n/(n!)^2$ is bounded above and below by positive constants. Put
\[
 C(A)=\bigcup_{k\ge1}\bigcup_{x\in A_k}D_1(x,100r_{k-1}),\qquad
 D(A)=\bigcup_{k\ge1}\bigcup_{x\in A_k}D_1(x,r_k/100).
\]
Here $[H]$ adds the finite nearest-neighbor components of $H^c$. The blue enclosure $[C(A)]$ lies in the full outer enclosure $\mathcal D(A)=[D(A)]$. Write $\mathcal D=\mathcal D(S^*)$. If $A\subseteq A'$ and $A'$ is exhausted, then $A$ is exhausted and $\mathcal D(A)\subseteq\mathcal D(A')$.
\begin{enumerate}
\item On the favorable seed event $E(S^*)$ of \cref{thm:ssp} for the covering field, uniformly over admissible clocks with the actual seeds $S\subseteq S^*$, all blue sites lie in $[C(S)]\subseteq\mathcal D$ and
\begin{equation}\label{eq:ssp-dynamic-input}
 D_1\!\left(\frac{s}{2\kappa_d}\right)\subset[\mathfrak R(s)]
 \quad\text{for all sufficiently large }s.
\end{equation}
\begin{equation}\label{eq:ssp-blue-density}
 |\mathcal D\cap D_1(R)|\le\frac13|D_1(R)|
 \quad\text{for all sufficiently large }R.
\end{equation}
All clocks are at most $\kappa_d$, so at every $s\ge0$,
\begin{equation}\label{eq:ssp-colored-ball}
 D_1(s/\kappa_d)\subset\mathfrak R(s)\cup\mathfrak B(s)
\end{equation}
\item Under the independent seed law, let $M(x,R)$ be the largest ambient lattice $\ell^1$-diameter of a component of $\mathcal D$ meeting $D_1(x,R)$ (zero if none meets it). The scale sequence $r_k$ satisfies
\begin{equation}\label{eq:ext-ssp-scales}
 \log r_k\le C_d k\log(k+1).
\end{equation}
\begin{equation}\label{eq:ext-component-tail}
 \Pp(M(x,R)>r_k)\le C_d(1+R)^d(C_dp)^{2^{k-1}}.
\end{equation}
For all large $m$ there is a local approximation $\mathcal D^{[m]}\subseteq\mathcal D$ of dependence radius at most $Cm$. For every finite $A\subset\Z^d$,
\begin{equation}\label{eq:ext-ssp-local-error}
 \Pp\bigl(\mathcal D^{[m]}\cap A\ne\mathcal D\cap A\bigr)
 \le C|A|\exp\{-m^{c/\log\log m}\}
\end{equation}
Uniformly in $x$, for all large $R$,
\begin{equation}\label{eq:ext-ssp-density}
 \Pp\bigl(|\mathcal D\cap D_1(x,R)|>\tfrac13|D_1(x,R)|\bigr)
 \le C\exp\{-R^{c/\log\log R}\}
\end{equation}
Almost surely every enclosure component is finite and, eventually,
\begin{equation}\label{eq:ext-SC}
 M(0,R)\le\exp\{C\log\log R\,\log\log\log R\}=R^{o(1)}.
\end{equation}
\end{enumerate}
The constants in the spatial estimates can be chosen uniformly for $p\le p_0(d)$. The second clause uses the unconditioned product law.
\end{proposition}
\begin{proof}
\emph{Imported inputs.} We use the following results of Dauvergne and Sly~\cite{DauvergneSlySpread}, in the convention of~\cite[Section~3]{DauvergneSlySIR}. They are written there in dimension two, with the remark that the arguments for $d\ge2$ are identical in all dimensions~\cite[Section~1.4]{DauvergneSlySpread}; in dimension $d$ the area factors become volume factors.
\begin{enumerate}[label=\textup{(I\arabic*)},leftmargin=2.4em,itemsep=0.15em]
\item Deterministic encapsulation~\cite[Theorem~2.1 and Remark~2.2]{DauvergneSlySpread}: consider an SSP whose parameter exceeds $4000$ on every edge; here we use a constant parameter $\kappa_d>4000$. The individual blue edge clocks may take any values in $[0,\kappa_d]$, including zero, subject to admissibility (finite speed and no directed cycle of zero clocks). If the seed set is exhausted and the origin lies outside the full outer enclosure $[D]$, then every blue site lies in the blue enclosure $[C]$.
\item Monotonicity~\cite[Lemma~2.11]{DauvergneSlySpread}: if $A\subseteq A'$, then the remaining seed sets of $A$ are contained in those of $A'$ at every step, unconditionally. If moreover $A'$ is exhausted and its full outer enclosure avoids the origin, then $A$ has the same two properties, and $C(A)\subseteq C(A')$ and $D(A)\subseteq D(A')$.
\item Locality and seed survival~\cite[Lemma~2.12]{DauvergneSlySpread}: whether a site still remains at step $k$ is determined by the seeds within distance $r_{k-1}/2$, and for seeds dominated by Bernoulli-$p$ sites this has probability at most $(cp)^{2^{k-1}}$.
\item Enclosure estimates~\cite[Lemma~2.13]{DauvergneSlySpread}: the component tail $\Pp(M(x,R)>r_k)\le CR^d(cp)^{2^{k-1}}$; agreement of the full outer enclosure with its truncation at scale $k$ in $D_1(x,R)$, except with probability $CR^d(cp)^{2^{k-1}}$; and, for small $p$, a bound of the form $C\exp\{-R^{c/\log\log R}\}$ on the probability that the outer enclosure covers a third of $D_1(x,R)$.
\item Random SSP~\cite[Theorem~2.14]{DauvergneSlySpread}: for small $p$, almost surely the seeds are exhausted and the blue enclosure has only bounded components, and on an event of probability at least $1-cp$ the red region satisfies \eqref{eq:ssp-dynamic-input}. We use only the first two assertions; the filled-red conclusion, uniformly over admissible clocks, is deduced below from the component bound.
\end{enumerate}
The localization of the enclosure in~\cite[Lemma~5.1]{DauvergneSlySIR} is the counterpart of (I4) for the SIR model. Everything else below is deduced here: the comparison of two seed fields, \eqref{eq:ssp-colored-ball}, the filled-red conclusion \eqref{eq:ssp-dynamic-input} uniformly over admissible clocks, the stretched-exponential form of the local approximation in terms of the dependence radius, the density bound from (I3)--(I4), and the almost-sure eventual component bound. The density bound is also contained in (I4); we include its short derivation because the same separated-class argument is used again in \cref{sec:subcritical-herd}.

\emph{Colored and filled red balls.} All clocks are at most $\kappa_d$; following a shortest lattice path from the origin, each site of $D_1(s/\kappa_d)$ is colored by time $s$. This is \eqref{eq:ssp-colored-ball}, for every admissible choice of clocks. Now work on $E(S^*)$, which is defined from the covering seeds alone, and fix any admissible choice of clocks with actual seeds $S\subseteq S^*$. By (I1) and the comparison of seed fields below, every blue site lies in $[C(S)]\subseteq\mathcal D$. Suppose that some $x\in D_1(s/(2\kappa_d))$ does not belong to $[\mathfrak R(s)]$. Then $x\notin\mathfrak R(s)$, and the component of $\mathfrak R(s)^c$ containing $x$ is infinite. A nearest-neighbor path in $\mathfrak R(s)^c$ from $x$ to infinity leaves $D_1(s/\kappa_d)$. Before it does, its sites are colored by time $s$ and not red, hence blue, hence in $\mathcal D$. This initial portion is a connected subset of $\mathcal D$ that meets $D_1(s/(2\kappa_d))$ and has $\ell^1$-diameter at least $s/(2\kappa_d)-1$, so $M(0,s/(2\kappa_d))\ge s/(2\kappa_d)-1$. The eventual component bound \eqref{eq:ext-SC}, which is part of $E(S^*)$, excludes this for all $s$ beyond a threshold depending only on $S^*$. Hence \eqref{eq:ssp-dynamic-input} holds on $E(S^*)$ simultaneously for all admissible choices of clocks.

Inclusion of the remaining seed sets holds unconditionally by (I2); inclusion of the full enclosures requires exhaustion of the larger seed field.
To compare two fields, observe that a seed survives a step precisely when another remaining seed witnesses the distance test at that step. Induction preserves inclusion of the remaining sets before every step. If the larger field is exhausted, each seed of the smaller field is consequently assigned in both, no earlier in the larger. Its outer ball there contains its outer ball in the smaller field. Taking the union and filling gives the claimed inclusion. On $E(S^*)$, exhaustion, avoidance of $\mathcal D(S^*)$ by the origin and the component bounds therefore give the deterministic encapsulation hypotheses for $S$. The density estimate used in \eqref{eq:ssp-blue-density} concerns $S^*$ itself.

For a fixed configuration, filling the outer balls through step $k$ gives a truncation $\mathcal D^{(k)}$ increasing to $\mathcal D$ as $k$ grows. Inclusion between different seed fields need not hold at a common cutoff, since the assigned layer may move past it. At scale $k$ the components have diameter at most $r_k$ and local membership uses seeds within $C_dr_k$. Under the product law the probability that a given site remains a seed at the start of step $k$ is at most $(C_dp)^{2^{k-1}}$: the multiscale recursion gives $q_k\le C_dr_{k-1}^dq_{k-1}^2$ and $\sum_k2^{-k}\log r_k<\infty$. Thus a given seed has probability zero of remaining forever. Countability of the sites gives exhaustion almost surely. The corresponding component estimate is \eqref{eq:ext-component-tail} \cite[Section~2]{DauvergneSlySpread}.

Take the largest scale $k$ with $C_dr_k\le m$. The scale sequence in the SSP construction has successive ratios polynomial in $k$, so $r_k=m^{1+o(1)}$. A disagreement at a fixed site between the finite-scale and full enclosing sets requires a component created at some scale $j>k$ to meet that site. Such a component has diameter at most $r_j$ and contains a scale-$j$ seed within distance $C_dr_j$. Hence its probability is at most
\[
 \sum_{j>k}C_dr_j^d(C_dp)^{2^{j-1}}
 \le C\exp(-c2^k)
 \le C\exp\{-m^{c'/\log\log m}\}.
\]
The filled-component version is the same deterministic observation used in the proof of the component estimate: a new filled component contains a seed of its creation scale. A union bound over $A$ proves \eqref{eq:ext-ssp-local-error}. This is also the localization estimate formulated in \cite[Lemma 5.1]{DauvergneSlySIR}.

The same scale sum gives $\Pp(x\in\mathcal D)\le C_dp$. Choose $p_0$ so that this is at most $1/12$. For a ball of radius $R$, approximate at a scale with $r_k=R^{1/2+o(1)}$. Membership indicators of $\mathcal D^{(k)}$ are independent at separations greater than $C_dr_k$. Split the ball into residue classes modulo an integer of that order. Within each class Hoeffding's inequality bounds a density above $1/3$ by an exponential in the number of sites in that class. A union bound over the $O(r_k^d)$ classes gives
\[
 \Pp\bigl(|\mathcal D^{(k)}\cap D_1(x,R)|>\tfrac13|D_1(x,R)|\bigr)
 \le C r_k^d\exp\{-c(R/r_k)^d\}.
\]
The local-approximation error over the ball is at most
$CR^d\exp\{-r_k^{c/\log\log r_k}\}$. Combining the two estimates and reducing $c$ proves \eqref{eq:ext-ssp-density}.

Set $k_n=\lceil2\log_2\log n\rceil$ and $\rho=C_dp<1$.
By \eqref{eq:ext-component-tail},
\[
 \Pp(M(0,n)>r_{k_n})
 \le Cn^d\exp\{-\tfrac12|\log\rho|(\log n)^2\}.
\]
This is summable. Borel--Cantelli and \eqref{eq:ext-ssp-scales} give
$M(0,n)\le r_{k_n}\le\exp\{C\log\log n\log\log\log n\}$ eventually. Monotonicity in $R$ gives the assertion for real $R$. The same component tail, followed by $k\to\infty$ and a countable union over integer $R$, excludes every infinite component.

\end{proof}

\begin{proof}[Proof of \cref{thm:ssp}]
Dauvergne and Sly prove deterministic encapsulation for the SSP together with sparse-seed estimates for the multiscale enclosing set; see in particular \cite[Theorem~2.1, Lemmas~2.12--2.13, Theorem~2.14]{DauvergneSlySpread} and the reformulation used in \cite[Section~3]{DauvergneSlySIR}. Their discussion in \cite[Section~1.4]{DauvergneSlySpread} explains the extension to all $d\ge2$.

Take $E(S)$ to require exhaustion of the seeds, avoidance of the full outer enclosure by the origin, and the almost-sure component bound and eventual density bound of \cref{prop:ssp-estimates} for that enclosure. The small-density estimates give probability at least $1-\psi_d(p)$ for the independent covering field. By the enclosure comparison in the proof of \cref{prop:ssp-estimates}, on exhaustion of that field the actual seeds inherit exhaustion and their full enclosure lies inside the covering enclosure. Each of its components lies within a covering component. Thus the same probability bound applies to the event defined from $S$ alone. Deterministic encapsulation confines every blue vertex to the smaller blue enclosure, uniformly over admissible clocks. The density bound leaves infinitely many sites outside, and bounded clocks eventually color each such site red.
\end{proof}

\section{Cumulative growth below the threshold}\label{sec:growth}\label{sec:dynamical-consequences}

Strictly below the initial percolation threshold, the no-removal epidemic gives an almost-sure upper bound on the spread of infection. For each fixed removal rate this bound yields a complete SIR history, an at-most-linear radius and an $O(t^d)$ cumulative infection count. The matching lower bounds in \cref{thm:growth} hold on a favorable event whose probability can be made arbitrarily close to one by taking the removal rate sufficiently small.

The upper bounds come from comparison with infection without removal. Its spread below the threshold was controlled by Hartarsky and Lichev for an isolated initial particle; we state their estimate in the form we use and extend it to the root's finite initial contact component. For the epidemic without removal, $H(t)$ in the next proposition is the closure of the set of positions $X_i(s)$, $s\le t$, of particles reached by time $s$ by a contact chain; it contains the cumulative infectious trace of the SIR epidemic on the same paths, so the bound for the former implies the bound for the latter.

\begin{proposition}[Outer envelope below the threshold]\label{prop:HL-envelope}
Assume $\lambda<\lc(d,r)$. Then there is a deterministic $V<\infty$ such that, for the no-removal Brownian infection and hence for the SIR epidemic coupled with the same Brownian trajectories,
\begin{equation}\label{eq:HL-envelope}
 H(t)\subset B(0,Vt)
\end{equation}
almost surely for all sufficiently large $t$.
\end{proposition}

\begin{proof}
\emph{The isolated initialization.} Hartarsky and Lichev~\cite[Appendix~A]{HartarskyLichev} consider the epidemic without removal with contact distance $1$, started from a particle at the origin; the other particles form a Poisson process of intensity $\lambda'$ on the complement of the closed unit ball about the origin, and all particles move as independent standard Brownian motions. By~\cite[Proposition~A.1]{HartarskyLichev}, if $\lambda'$ is strictly smaller than the critical intensity of the Gilbert graph with connection distance $1$, there are $c,C>0$ such that, for all large $t$, the positions at time $t$ of the particles infected by time $t$ lie within distance $Ct$ of the origin, except on an event of probability at most $e^{-ct}$. The paragraph following~\cite[Remark~A.2]{HartarskyLichev} extends this to the positions at all times $t'\le t$, with $2Ct$ in place of $Ct$ and another constant $c'$. Under the Brownian scaling $x\mapsto x/r$, $t\mapsto t/r^2$, contact distance $r$ and intensity $\lambda$ become contact distance $1$ and intensity $\lambda r^d$, and $\lambda r^d<\lc(d,1)$ exactly when $\lambda<\lc(d,r)$. We call the scaled configuration, consisting of a particle at $z$ with its Brownian path and a Poisson process of intensity $\lambda$ on the complement of $\overline B(z,r)$ with independent Brownian paths, the \emph{isolated initialization at $z$}. Its initial particle has no other particle within distance $r$ at time zero, so every contact chain from it has positive contact times. Hence there are deterministic $V_1,c_1>0$ such that, for all large $t$, the positions $X_i(s)$, $s\le t$, reached by contact chains from the initial particle lie within distance $V_1t$ of $z$, except with probability $e^{-c_1t}$. By the Borel--Cantelli lemma at integer times this holds almost surely for all large integers. The set of these positions increases with $t$, so for all large real $t$ it lies in the closed ball of radius $V_1\lceil t\rceil$ about $z$; so does its closure, which therefore lies in $B(z,V_0t)$ with $V_0=2V_1$, for $t>1$.

\emph{Reduction from the root's initial component.} Let $\mathcal C_0$ be the initial radius-$r$ contact component of the root, including the root, and let $U=\bigcup_{x\in \mathcal C_0}\overline B(x,r)$, where $\overline B(x,r)$ denotes the closed Euclidean ball. Strict subcriticality makes $\mathcal C_0$ finite almost surely. Reveal this component by successively querying the radius-$r$ balls around discovered points, stopping when no new point is found. The stopping-set Poisson property leaves, conditional on this spatial record, a Poisson population of intensity $\lambda$ on $U^c$. The exploration uses positions alone, so its particles retain independent original Brownian packets. In particular, the unexposed population is not asserted to be an unconditional full-space Poisson process.

For each $x\in \mathcal C_0$, adjoin an independent Poisson refill in $U\setminus\overline B(x,r)$, with independent Brownian packets, to the original population outside $U$. Conditional on $\mathcal C_0$, their union is a Poisson population on $\overline B(x,r)^c$. After translation by $-x$, together with the original Brownian packet of the seed at $x$, this is exactly the isolated initialization at $x$. Hence, conditional on the spatial record of $\mathcal C_0$, each branch violates the eventual bound of the first step with conditional probability zero. These branches may share their original outside particles; independence between branches is unnecessary.

Every finite no-removal contact chain from the root has a last visit to $\mathcal C_0$. Its suffix is a chain from that last seed through original particles outside $\mathcal C_0$, all of which are present in the corresponding refilled branch. Starting that seed at time zero can only enlarge its no-removal reachable trace. Thus the full original trace lies in the union of the finitely many branch traces. By the first step, almost surely each of the finitely many branches eventually lies in the ball of radius $V_0t$ about its seed. Taking the maximum of their finitely many random onset times and absorbing the finite seed offsets gives speed $V_0+1$ about the origin. The conclusion concerns only the original trace, so the auxiliary refill can be integrated out. Finally, every finite infectious SIR chain is a no-removal chain on the same original paths. This proves the asserted envelope, with a harmless further enlargement of speed to use open balls. Its speed depends on the Brownian input, density and range, but not on the removal rate.
\end{proof}

The first step spells out the deduction of an almost-sure eventual bound for the cumulative trace from the probability bounds of~\cite[Appendix~A]{HartarskyLichev}; the reduction to isolated initializations is the argument of~\cite[proof of Proposition~A.1]{HartarskyLichev}, applied to each seed of the initial component.

\begin{remark}\label{rem:no-removal-comparison}
The only comparison used here is between SIR and the process with no removal. Every time-ordered infection chain available in SIR is also available when infected particles are never removed. We do not use monotonicity between two positive removal rates.
\end{remark}

\begin{proposition}[Subcritical finite-horizon stabilization]\label{prop:subcritical-stability}
For every $\lambda<\lc(d,r)$ and fixed finite rate $\alpha\ge0$, almost surely the original epidemic has a complete locally finite causal history. For every finite horizon there is a finite set of relevant visitors, such that every core containing this set and the root reproduces the history on that horizon for its included labels, and no omitted label is infected there. This identifies permanently susceptible labels with \eqref{eq:robust-label}.
\end{proposition}
\begin{proof}
Fix an integer horizon $u$. The no-removal trace is cumulative, so its extent up to $u$ is bounded by its extent at any later time at which \eqref{eq:HL-envelope} holds. Enclose the trace through $u$ and its closed $r$-neighborhood in a ball of integer radius. By \cref{lem:local-finite}, almost surely only finitely many ambient trajectories visit that ball by $u$: the visitor bound holds simultaneously for all integer radii and horizons, so it applies to the radius chosen from the realization.

Run the finite SIR epidemic on those visitors and the root, with their original paths and clocks. Every infectious chain in any finite enlargement is also a no-removal chain. An additional label that could take part in a transmission before or at $u$ would therefore have to visit the ball. Thus at a first possible disagreement both solvers have the same relevant labels, contacts and removal marks, including every finite chain in an equal-time cascade. They agree through $u$. Applying the same comparison on the shorter of any two horizons gives consistent interval histories. Together they define a complete SIR history with finitely many infections by every finite time. The comparison applies to any locally finite physical history on these paths and clocks, giving uniqueness in that class and independence of the exploration grid.

The equivalence with robust protection follows by including a selected label in the finite support for each integer horizon. Conversely, a finite birth is reproduced in every core containing the support for a larger horizon.
\end{proof}

The Hartarsky--Lichev envelope gives $H(t)\subset B(0,Vt)$ eventually. Therefore all blocks in $V_L(t)$ have centers in a coordinate box of radius $Vt+O(L)$. Filling finite lattice holes cannot leave that box, because every site outside it has a nearest-neighbor ray to infinity avoiding $V_L(t)$. This proves
\begin{equation}\label{eq:outer-filled}
 F_L(t)\subset B(0,c_2t)
\end{equation}
for some deterministic $c_2<\infty$. The upper radial bound in \eqref{eq:dynamics-main} follows directly from \cref{prop:HL-envelope}.

For the upper count it suffices to bound all labels whose trajectories visit the outer ball during the observation interval.

\begin{lemma}[Polynomial upper bound on infected labels]\label{lem:poly-count}
On the event that \eqref{eq:HL-envelope} holds eventually, there is a deterministic $C<\infty$ such that
\begin{equation}\label{eq:poly-count}
 N(t)\le Ct^d
\end{equation}
almost surely for all sufficiently large $t$.
\end{lemma}

\begin{proof}
Fix $V'>V+1$. For every sufficiently large integer $n$, every label infected by time $n$ has a Brownian trajectory that visits $B(0,V'n)$ during $[0,n]$. The set of ambient Poisson trajectories with this property is a Poisson restriction. Its mean is bounded by
\[
 \lambda v_d\,\Ee\left(V'n+\sup_{0\le s\le n}|W(s)|\right)^d\le C_0n^d,
\]
where $W$ is standard Brownian motion. Standard Poisson exponential tails and Borel--Cantelli give an almost-sure bound $C_1n^d$ for all sufficiently large integers $n$. Since $N(t)$ is nondecreasing, interpolation between consecutive integers proves the result.
\end{proof}

\begin{proof}[Proof of \cref{thm:growth}]
By Brownian scaling it is enough to work at range one, so we use the parameters already chosen in the proof of \cref{thm:main}. Fix $\delta>0$ and choose the target Bernoulli seed density sufficiently small that \cref{prop:ssp-estimates} applies and $\Pp(E(S^*))\ge1-\delta$. Choose $L$ and then $\alpha_0$ exactly as in \eqref{eq:L-choice}--\eqref{eq:alpha0}. The same choices work simultaneously for every $0<\alpha<\alpha_0$.

Fix a deterministic horizon $u<\infty$, and let $\sigma_M$ be the time the sewn exploration reaches its $M$th infected label (infinity if it never does). By \cref{prop:sewing},
\[
 \Pp_{\rm sewn}(\sigma_M\le u)=\Pp_{\rm orig}(N(u)\ge M)\longrightarrow0.
\]
Indeed, on the original input \cref{prop:subcritical-stability} constructs the history through $u$ from finitely many visitors, so $N(u)<\infty$ almost surely. The sewn probability of reaching every cutoff by $u$ is therefore zero. On $\{\sigma_M>u\}$ the stopped record contains the entire labeled physical input and history through $u$. Its law restricted to that event agrees with the original law there. Letting $M$ increase identifies the joint law through $u$, since the omitted probabilities tend to zero on both sides. First-disagreement comparison in \cref{prop:subcritical-stability} identifies the epidemic on that input. Intersecting over integer horizons yields a complete history on the extended space with the original physical marginal.

There are now only finitely many infected labels on each bounded sewn horizon. Their continuous paths have bounded range there and can directly ignite only finitely many blocks. Deterministic forcing travels at finite lattice speed, so the coloring has finite time sublevels. Thus \cref{prop:block-propagation} applies at the relevant ignition deadlines and the embedding of \cref{lem:ssp-embedding} is admissible.

Recall that physical time equals $a s$ at SSP time $s$, where $a=\xi/\kappa_d$. If $z$ is red at SSP time $t/a$, it is ignited by an actual infectious position $x$ at physical time at most $t$. By the exact definition of $U_x$, $\dist_\infty(x,B_z)\le\eta L$. Consequently
\[
 \mathfrak R(t/a)\subset V_L(t)
\]
with precisely the distance in \eqref{eq:visited-blocks-combined}. Filling is monotone, and \eqref{eq:ssp-dynamic-input} therefore gives
\[
 D_1\!\left(\frac{t}{2\xi}\right)\subset[V_L(t)]
\]
for all sufficiently large $t$. Converting lattice distance to Euclidean distance yields
\begin{equation}\label{eq:inner-filled}
 B(0,c_1t)\subset F_L(t)
\end{equation}
for a deterministic $c_1>0$.

The inclusion \eqref{eq:inner-filled} also bounds the radius reached by the actual trace. Follow a coordinate ray from the origin to the last site of $[V_L(t)]$ on that ray. This site belongs to $V_L(t)$: otherwise its outward neighbor would connect it to infinity in the unvisited set. Its distance is at least linear in $t$, up to the block scale, and a point of $H(t)$ lies within $O(L)$ of its center. Decreasing $c_1$ if necessary gives the lower bound on $R(t)$.

For the lower bound on $N(t)$, count red sites themselves before filling any holes. Put $R_t=\lfloor t/(2\xi)\rfloor$. By \eqref{eq:ssp-colored-ball}, every site of $D_1(R_t)$ is colored by physical time $t/2$ for all sufficiently large $t$. Since every blue site lies in $\mathcal D$, \eqref{eq:ssp-blue-density} shows that at least $2|D_1(R_t)|/3$ of these sites are red. By \cref{prop:block-propagation}, every red block supplies a certified infected principal particle from its own source by an additional time at most $T$. Distinct red sources yield distinct raw labels by \cref{thm:source-decomp}. Since $T$ is fixed, all these labels have been infected by time $t$ for sufficiently large $t$, and therefore
\[
 N(t)\ge c_3t^d.
\]
The upper bound $N(t)\le c_4t^d$ is \cref{lem:poly-count}. On the extended space the almost-sure envelope and $E(S^*)$ together imply all the growth bounds for the physical history. Since that history has the original law, the event $\mathcal G_\alpha$ that it satisfies those bounds has probability at least $\Pp(E(S^*))\ge1-\delta$. Scaling back to general $r$ completes the proof.
\end{proof}

\section{Clearance of a sparse Brownian population}\label{sec:sparse-clearance}\label{sec:clearance}

Suppose an infectious particle visits the inner ball late in a short
observation window. Follow its ancestry backward to the start of the
window or until it crosses the boundary of a larger ball. In the first
case a local chain has carried infection for at least half the window.
In the second, a chain has traveled inward across the gap between the
balls within that window. Either chain may involve several particles.
We bound the first possibility by the time infection survives and the
second by the distance it travels, even with removal suppressed.

The result, \cref{thm:lc-local-clearance}, is the common last step of both proofs of herd immunity. Its hypotheses are of three kinds. The particles $P$ that may carry infection near the ball have deterministic initial positions, independent Brownian paths and independent rate-$\alpha$ clocks. Their initial positions satisfy the radial cap \eqref{eq:lc-radial-cap}: for each $j\ge1$, at most $\delta(jM)^d$ of them lie within distance $jM$ of the center, with $\delta\le c_0\alpha^{d/2}$. The scale $\alpha^{d/2}$ reflects the volume $\alpha^{-d/2}$ explored by a Brownian particle during one infectious lifetime, but the cap is required at every radius; a small average density would not suffice. Finally, all other trajectories $Q$ avoid $B(0,2M)$ during $[0,4M^2]$. The conclusion is that, outside an event of probability $O(M^{d+1}e^{-c_1\alpha M})$, no infectious particle is in $B(0,M)$ during $[M^2/4,4M^2]$.

The applications need three robustness properties, stated in parts (a)--(c) of the theorem with the terminology of \cref{subsec:lc-routes}. The event is the same for all initial states and all trajectories $Q$, so it can be used for histories that are not yet constructed and for populations selected at a restart. It survives the permanent truncation of a private driver, which is what happens below the threshold when a label is sewn to a new ignition stream. And it applies to every history whose infections are witnessed by admissible routes; genuine transmission genealogies have this property, and \cref{lem:route-extraction} extracts such routes from the transmission chains of a contact-complete history. \Cref{rem:lc-scope} explains what the theorem does not give: it does not make a depleted population selected from the future into a fresh Poisson population.

\subsection{Time and distance bounds for infection chains}
\label{subsec:lc-clearance}

Throughout this section the Brownian generator is $\frac12\Delta$ and
the contact distance is $r>0$.  We restrict to $0<\alpha\le1$; constants
below may depend on $d,r$, but not on $\alpha$.  Put
\[
 v_d=|B(0,1)|,\qquad
 \vartheta_d=\frac1{4\sqrt d},\qquad
 \beta_\alpha=\frac\alpha2,\qquad
 \theta_\alpha=\vartheta_d\sqrt\alpha.
\]
Let $W,W'$ be independent standard Brownian motions starting at zero.  For
$x\in\R^d$, write $Y_x(s)=x+W'(s)$ and
\[
 \zeta_x=\inf\{s\ge0:|Y_x(s)-W(s)|\le r\}.
\]
For $\beta>0$ and $\theta\ge0$, define the contact kernel integral
\begin{equation}\label{eq:lc-kernel}
 J(\beta,\theta)=\int_{\R^d}
 \Ee\left[e^{-\beta\zeta_x+\theta|Y_x(\zeta_x)|};
                  \zeta_x<\infty\right]\,dx,
 \qquad J_\alpha=J(\beta_\alpha,\theta_\alpha).
\end{equation}
The time kernel at $\theta=0$ has an atom of mass $v_dr^d$ at zero.
Thus this kernel includes instantaneous transmissions.

For the unweighted hitting transform see~\cite[(2.2)]{Hamana2010}. The relative motion has generator $\Delta$, so killing at rate $q$ uses the standard Brownian formula with parameter $q/2$. Here the new carrier's position also enters the weight.

\begin{lemma}[Contact kernel and final-carrier bound]
\label{lem:lc-kernel}
There is $C_0=C_0(d,r)<\infty$ such that
\begin{equation}\label{eq:lc-kernel-bound}
 J_\alpha\le C_0\alpha^{-d/2},\qquad 0<\alpha\le1.
\end{equation}
Moreover, for every $u\ge0$,
\begin{equation}\label{eq:lc-final-carrier}
 \Ee\exp\left(\theta_\alpha\sup_{s\le u}|W(s)|\right)
 \le4d\exp\left(\frac{d\theta_\alpha^2u}{2}\right)
 \le4d e^{\beta_\alpha u}.
\end{equation}
\end{lemma}

\begin{proof}
Set $U=(W+W')/2$ and $V=W'-W$.  These processes are independent; $U$ has
covariance $sI/2$ at time $s$, whereas $V$ has generator $\Delta$.
The time $\zeta_x$ depends only on $x+V$, and
\[
 Y_x(\zeta_x)=\frac x2+U(\zeta_x)+\frac{x+V(\zeta_x)}2.
\]
At a finite contact time the last term has norm at most $r/2$.  The
inequality $e^{\theta|u|}\le\sum_{\sigma\in\{-1,1\}^d}
e^{\theta\sigma\cdot u}$ gives, conditionally on $V$,
\[
 \Ee[e^{\theta|U(\zeta_x)|}\mid V]
 \le2^d e^{d\theta^2\zeta_x/4}.
\]
Write $\gamma=\beta-d\theta^2/4>0$.  If $|x|>r$, hitting $B(0,r)$
requires the projection of $V$ toward the origin to travel distance at
least $|x|-r$.  The Laplace transform of that one-dimensional hitting
time is $e^{-\sqrt\gamma(|x|-r)}$.  Consequently
\begin{equation}\label{eq:lc-projection-bound}
 J(\beta,\theta)
 \le2^d e^{\theta r/2}\int_{\R^d}
 \exp\left\{\frac{\theta|x|}{2}
       -\sqrt\gamma(|x|-r)_+\right\}\,dx.
\end{equation}
For the stated parameters, $\gamma=31\alpha/64$ and
$\sqrt\gamma-\theta_\alpha/2\ge c_d\sqrt\alpha$.
Split the integral at radius $r$, then integrate the exterior radial
exponential.  Since $\alpha\le1$, all factors depending on $r\sqrt\alpha$
are bounded by constants depending only on $d,r$.  This proves
\eqref{eq:lc-kernel-bound}.  For \eqref{eq:lc-final-carrier}, use
$\sup_{s\le u}|W(s)|\le\sqrt d\max_j\sup_{s\le u}|W_j(s)|$, sum over
the $2d$ coordinate directions, and apply the reflection principle:
$\Ee e^{a\sup_{s\le u}W_1(s)}\le2e^{a^2u/2}$.  Finally,
$d\theta_\alpha^2/2=\alpha/32\le\beta_\alpha$.
\end{proof}

In a Poisson population of density $\rho$, integrating over the possible
next particle costs at most a factor $\rho J_\alpha$ in the weighted
chain count. When this factor is below one, summing over all finite
chain lengths gives a geometric series, even with simultaneous contacts.
By \eqref{eq:lc-kernel-bound}, it suffices that $\rho$ be at most a
sufficiently small multiple of $\alpha^{d/2}$.

A \emph{canonical chain} consists of a root and a finite ordered list of
distinct target labels.  Its arrival times are obtained recursively by
taking the first contact with each target at or after the preceding arrival
time.  A canonical chain \emph{survives to time $u$} if its final arrival
is at most $u$ and there is no removal mark on any successive carrier
interval, including the final interval ending at $u$.

\begin{lemma}[Genealogical estimates for a sparse Poisson population]
\label{lem:lc-genealogies}
Let the ambient population be a Poisson process of density $\rho$, with
independent Brownian trajectories and rate-$\alpha$ mark processes.
Suppose $k_\alpha:=\rho J_\alpha<1$.  For an independent root at $x$,
the expected number of canonical chains surviving to time $u$ is at most
\begin{equation}\label{eq:lc-temporal-one-root}
 \frac{e^{-\alpha u/2}}{1-k_\alpha}.
\end{equation}
If $H_x^{\rm SI}(u)$ is its cumulative trace with no removal, then
\begin{equation}\label{eq:lc-spatial-one-root}
 \Pp\left(\sup_{y\in H_x^{\rm SI}(u)}|y-x|\ge R\right)
 \le\frac{4d}{1-k_\alpha}
       e^{\beta_\alpha u-\theta_\alpha R}.
\end{equation}
If every Poisson particle initially in a bounded set $K$ is allowed as a
separate potential root, the expected chain count in
\eqref{eq:lc-temporal-one-root}, and the probability of the union of the
events in \eqref{eq:lc-spatial-one-root}, are bounded by the respective
right-hand sides multiplied by $\rho|K|$.
\end{lemma}

\begin{proof}
Apply the factorial Mecke formula to an ordered list of $n$ distinct
targets.  At each contact, the new carrier has fresh Brownian future by
the strong Markov property.  An unused target is independent of this
stopping time, and its Lebesgue-initialized Brownian path intensity is
stationary.  Iterating these facts factors the discounted contact
integrals.  At $\theta=0$ the expected arrival-time measure is the $n$th
convolution of
\[
 \mu_\rho(ds)=\rho\int_{\R^d}\Pp(\zeta_x\in ds)\,dx.
\]
Its Laplace transform at $\beta_\alpha$ is
$\rho J(\beta_\alpha,0)\le k_\alpha$.  Conditional on a canonical
chain's geometry, its distinct carriers use independent mark processes
on intervals whose lengths sum to $u$.  The probability of no mark is
exactly $e^{-\alpha u}$.  Summing over $n\ge0$ gives
\[
 e^{-\alpha u}\sum_{n\ge0}\mu_\rho^{*n}([0,u])
 \le e^{-\alpha u/2}\sum_{n\ge0}k_\alpha^n,
\]
proving \eqref{eq:lc-temporal-one-root}.  The zero-time atom is retained
in every convolution, so simultaneous cascades are included.

For the spatial bound, weight each transmission by the exponential of
$\theta_\alpha$ times the distance between the new carrier's contact
position and the preceding carrier's position at its own arrival.
The product of these weights dominates the exponential of the final
arrival's distance from $x$.  Discounting time at rate $\beta_\alpha$
gives $k_\alpha^n$ after the same Mecke and strong Markov integrations.
Continue the final carrier from its arrival time $s$ through time $u$,
and multiply by $\exp(\theta_\alpha\sup_{v\le u-s}|W(v)|)$.
By \eqref{eq:lc-final-carrier}, the expected total weight over all chains
is at most $4d e^{\beta_\alpha u}\sum_{n\ge0}k_\alpha^n$.
Every position in the cumulative SI trace has a finite canonical
ancestry; reaching distance $R$ forces one of these weights to be at
least $e^{\theta_\alpha R}$.  Markov's inequality proves
\eqref{eq:lc-spatial-one-root}.  In particular this bound concerns the
whole trace through time $u$, including motion after the final birth.
One additional Mecke application to the root proves the all-root
versions.  All terms are nonnegative, so finite-population truncation
and monotone convergence justify the integrations and sums.
\end{proof}

\begin{remark}\label{rem:lc-witness-domination}
These estimates count path-and-clock witnesses, not an SIR process
obtained by infecting all potential roots at once.  Such witnesses are
preserved when particles are added.  A genuine SIR genealogy is canonical:
before a child's birth it was susceptible, while its parent remained
infectious, so their first contact after the parent's birth is the
child's actual birth.  The same argument applies when an actual
genealogy is truncated at a deterministic time at which its first
carrier is already infectious.  The all-root estimates also remain
valid for any initial point process whose $m$th factorial moment measure
is bounded by $\rho^m\,dx_1\cdots dx_m$, provided future Brownian motions
and marks are independent conditional on its positions.  This follows
directly from the nonnegative factorial integrals; it does not require
a monotone comparison of SIR histories.
\end{remark}

\subsection{From prescribed positions to local clearance}
At a physical restart the particles have known positions, possibly
unevenly spaced. The available sparsity estimate bounds their number
in each ball of radius $jM$ about the center. To apply the Poisson
chain estimates, we first let these particles move for a deterministic
time of order $M^2$. The next lemma embeds the particles then in
$B(0,2M)$, together with their future paths and marks, in a Poisson
population whose intensity is controlled by the radial count bound.

The lattice antecedent of this upper domination is~\cite[Lemma~2.6]{DauvergneSlySIR}, used in the private clearance estimate of their Proposition~2.5.
\begin{lemma}[Poisson domination after Brownian smoothing]
\label{lem:lc-smoothing}
Let deterministic positions $(x_i)_i$ satisfy
\begin{equation}\label{eq:lc-radial-cap}
 \#\{i:|x_i|\le jM\}\le\delta(jM)^d,
 \qquad j=1,2,\ldots.
\end{equation}
Let the particles move independently as standard Brownian motions.
There is $C_s=C_s(d)<\infty$ such that, for
$M^2/8\le t\le4M^2$, the configuration
$\{X_i(t):X_i(t)\in B(0,2M)\}$ is stochastically dominated by a
homogeneous Poisson process of intensity $C_s\delta$ restricted to
$B(0,2M)$.  The coupling can include independent future Brownian
increments and independent future rate-$\alpha$ mark processes.
\end{lemma}

\begin{proof}
Write $K=B(0,2M)$, $f_i(y)=p_t(y-x_i)$, and
$q_i=\int_K f_i(y)\,dy$.  A one-coordinate Gaussian interval bound,
using $t\ge M^2/8$, gives $q_i\le q_*<1$ uniformly in $i,t,M$.
The restriction of particle $i$ to $K$ is a Bernoulli point: it is
present with probability $q_i$ and then has density $f_i/q_i$.
Set $a_i=-\log(1-q_i)$.  Generate a Poisson number $N_i$ of mean $a_i$
of independent points with density $f_i/q_i$, and use the first point
as the original particle whenever $N_i>0$.  Since
$\Pp(N_i>0)=q_i$, this is an exact embedding of the Bernoulli point into
a Poisson process of intensity $(a_i/q_i)f_i(y)\,dy$ on $K$.
The case $q_i=0$ contributes no points.  The constructions are
independent over $i$, and $a_i/q_i\le(1-q_*)^{-1}$.

For $y\in K$ and the specified times, the Gaussian kernel satisfies
\[
 f_i(y)\le C_dM^{-d}
 \exp\{-c_d(|x_i|/M-2)_+^2\}.
\]
Partitioning the initial positions into shells of width $M$ and using
\eqref{eq:lc-radial-cap} yields
\[
 \sum_i f_i(y)
 \le C_d\delta\sum_{j\ge0}(j+1)^d
                 e^{-c_d(j-2)_+^2}
 \le C'_d\delta.
\]
Thus the superposed Poisson intensity is at most $C_s\delta$ on $K$;
add an independent Poisson remainder to make it constant.
The finite total intensity also justifies the countable
superposition.  Finally, choose the first-point selection independently
of future marks, and attach independent Brownian and Poisson future
packets to all Poisson points.  The selected packets have exactly the
original independent future law.  This last assertion uses a
deterministic smoothing time; no conditioning on infection outcomes or
future-dependent selection has been performed.
\end{proof}

\subsection{Private drivers, routes and exterior avoidance}\label{subsec:lc-routes}
The clearance theorem is applied to particles selected at a restart while the physical epidemic continues around them. We fix the terminology for this situation.

\emph{Private population and exterior trajectories.} A \emph{private population} $P$ is a finite or countable collection of particles with deterministic initial positions, independent standard Brownian paths and independent rate-$\alpha$ clocks. The path and clock of $p\in P$ form its \emph{private driver}. All other trajectories form a collection $Q$, about which nothing is assumed except \emph{exterior avoidance}:
\[
 \mathcal D_Q=\{Q(s)\cap B(0,2M)=\varnothing
                       \text{ for all }0\le s\le4M^2\}.
\]

\emph{Truncated drivers.} A physical particle may stop following its private driver at some time and never return to it; below the threshold this happens when a label is sewn to a new ignition stream. The driver is then \emph{permanently truncated}, and its part before that time is its \emph{retained portion}. Whatever the particle follows afterwards is regarded as a trajectory of $Q$.

\emph{Routes.} The proof below uses deterministic test windows $[t,t+h]$ of length $h$ of order $M$. A \emph{route} to an infectious visit to $B(0,M)$ at a time $s$ in the latter half of a test window is a finite infectious route to that visit: a finite sequence of particles with nondecreasing entry times, ending with the visiting particle, in which each carrier is infectious throughout its portion and is within the contact distance of the next particle at that particle's entry. Follow it backward to the start of the test window or to its first backward exit from $B(0,3M/2)$, including the exterior parent of an edge crossing that sphere; this is its \emph{local suffix}. The route is \emph{admissible} if its local suffix reaches the start of the test window or its first backward exit from $B(0,3M/2)$, in the latter case retaining the exterior parent of the crossing edge, and
\begin{enumerate}[label=\textup{(R\arabic*)},leftmargin=2.6em,itemsep=0.1em]
\item the local suffix has distinct carriers, or can be reduced to a suffix with distinct carriers that preserves the required first contacts, the infectious intervals, the retained driver portions and the native clocks;
\item it uses only retained portions of private drivers, with the same clocks, and introduces no new inner driver;
\item its successive edges are first contacts from the preceding entry.
\end{enumerate}
Condition~(R1) is needed because the canonical-chain estimate integrates over ordered lists of distinct labels by the factorial Mecke formula. Genuine transmission genealogies give admissible routes when the drivers are not truncated (see the proof); their carriers are distinct, since each label is infected once. \Cref{lem:route-extraction} extracts routes of distinct labels in first-contact form from the transmission chains of a contact-complete history. The two applications satisfy these conditions: in \cref{lem:chronological-private-loss} the routes are genuine finite ancestry suffixes on retained private paths, and in \cref{A:prop:escape} they are genuine finite-core genealogies or routes extracted by \cref{lem:route-extraction}.

\begin{theorem}[Sparse clearance for fixed and truncated drivers]
\label{thm:lc-local-clearance}
There are $c_0,c_1,C>0$ and $M_0<\infty$, depending only on $d,r$, with
the following property.  Let $0<\alpha\le1$, $M\ge M_0$, and
$0\le\delta\le c_0\alpha^{d/2}$. Let $P$ be a finite or countable private population whose
initial positions satisfy \eqref{eq:lc-radial-cap}, and let $Q$ be any
additional collection of trajectories. There is an event $\mathcal B_P$, measurable with respect to the paths
and clocks of $P$ through time $4M^2$, for which
\begin{equation}\label{eq:lc-clearance-prob}
 \Pp(\mathcal B_P^c)
 \le C M^{d+1}e^{-c_1\alpha M},
\end{equation}
such that on $\mathcal B_P\cap\mathcal D_Q$ no infectious particle is in $B(0,M)$ at any time in $[M^2/4,4M^2]$, in each of the following settings.
\begin{enumerate}[label=\textup{(\alph*)},leftmargin=2.2em,itemsep=0.2em]
\item Every chronological SIR history on
$P\cup Q$ with finite causal witnesses on the windows considered, and
with arbitrary initial SIR states. The conclusion is simultaneous
over the initial states and over the additional trajectories $Q$.
\item The same certificate applies when a private driver in $P$ is permanently truncated during the experiment.
\item Every history in which each alleged visit has an admissible route. Genuine transmission genealogies have this property. For a compatible history specified by arbitrary finite infectious words, it suffices to extract such a route, as in \cref{lem:route-extraction}. Other trajectories, including replacements for discarded drivers, may be arbitrary while they avoid $B(0,2M)$ through $4M^2$.
\end{enumerate}
All these implications use the same event. Translation gives the assertion about any center $y$.
\end{theorem}

\begin{proof}
If $\delta=0$ the radial cap forces $P$ to be empty. For countably many drivers the cap and the Gaussian shell estimate below give finitely many visitors to the observation ball almost surely. Finite words of indices form a countable family, so the first-contact and final-carrier tests defining the certificate are measurable.

We seek clearance in $B(0,M)$ and cut the backward ancestry at radius
$3M/2$. The gap to radius $2M$ leaves room for a transmission jump and
for the motion of each carrier during the short window. If the outside
trajectories avoid $B(0,2M)$ and these displacements are small, every
carrier in the part of the chain we use was in $B(0,2M)$ when the
window began. We can then apply the two chain estimates to those
particles.

Let $a_d=\vartheta_d/10$ and $h=a_dM$.  First construct a Brownian
regularity event $\mathcal M$ on which every $P$-particle that visits
$B(0,2M)$ by time $4M^2$ moves by at most $M/20$ between any two times
in $[0,4M^2]$ at distance at most $h$.  We claim
\begin{equation}\label{eq:lc-modulus}
 \Pp(\mathcal M^c)\le Ce^{-cM}.
\end{equation}
Indeed, there are at most $C\delta M^{2d}$ particles initially in
$B(0,M^2)$.  A grid of intervals of length $2h$ covers every pair of
times at distance at most $h$ with $O(M)$ intervals.  For a fixed
particle and interval, the Brownian maximal bound gives failure
probability at most $Ce^{-cM^2/h}$.  The resulting polynomial factor is
absorbed by decreasing the exponential constant.  For particles
initially outside $B(0,M^2)$, sum the bound
$Ce^{-c(|x_i|-2M)^2/M^2}$ for visiting $B(0,2M)$ by time $4M^2$ over
the radial shells in \eqref{eq:lc-radial-cap}; this contribution is at
most $Ce^{-cM^2}$.  This proves \eqref{eq:lc-modulus}.

Fix a deterministic window $[t,t+h]\subset[M^2/8,4M^2]$ and set
\[
 P_t=\{p\in P:X_p(t)\in B(0,2M)\}.
\]
The marked future trajectories of $P_t$ embed, by
\cref{lem:lc-smoothing}, into those of a homogeneous Poisson population
of intensity $\rho=C_s\delta$, with an independent Poisson population
added outside $B(0,2M)$.  Choose
$c_0\le(4C_sC_0)^{-1}$, where $C_0$ is from
\cref{lem:lc-kernel}.  Then $\rho J_\alpha\le1/4$.

Suppose an actual infected particle lies in $B(0,M)$ at some
$s\in[t+h/2,t+h]$.  Trace its finite infectious ancestry backward until
time $t$ or its first backward exit from $B(0,3M/2)$.  A transmission
jump has length at most $r$.  At a jump across this boundary choose
the parent on the exterior side as the suffix root; it lies within
distance $r$ of the boundary.  On $\mathcal D_Q$, all labels in this
suffix belong to $P$, since $M\ge M_0$ makes $3M/2+r<2M$.
On $\mathcal M$, all their positions at time $t$ lie in $B(0,2M)$, so
all suffix labels belong to $P_t$.

For a genuine genealogy, the parent stays infectious until its transmission and its child is susceptible up to that birth. An earlier contact after the parent's entry would already have infected the child. This proves the first-contact property successively, including ties. For a route already in first-contact form, cutting the carrying interval at $t$ preserves its next first contact. Truncating a driver after its last use changes neither these contacts nor their clock tests. Thus if the backward trace reaches time $t$ without an exit, its restriction
through the fixed midpoint $t+h/2$ is a mark-free canonical chain
rooted in $P_t$.  Let $U_t$ be the event that such a potential chain
exists, without imposing the actual epidemic's state conditions.
Its definition involves only the marked future paths of $P_t$ and is
preserved by adding marked trajectories.  The all-root estimate in
\cref{lem:lc-genealogies} therefore gives
\begin{equation}\label{eq:lc-interior-case}
 \Pp(U_t)\le
 \frac{\rho v_d(2M)^d}{1-\rho J_\alpha}
                    e^{-\alpha h/4}.
\end{equation}

If the backward trace exits at a time $\sigma\ge t$, its suffix root
has position of norm at least $3M/2$ at that exit, and hence at least
$1.4M$ at time $t$ on $\mathcal M$.  Ignore removal and infect this
root at time $t$.  The actual suffix is still an available
time-ordered contact path.  The no-removal infection consequently
reaches the final particle's trajectory and $B(0,M)$ by time $t+h$.
This is a comparison only with SI, for which earlier infection and
addition of particles preserve reachability.  Thus a single-root SI
cumulative trace, using labels of $P_t$, travels distance at least
$0.4M$ by time $h$.  Let $V_t$ denote the union of these potential
events over the roots of $P_t$.  The all-root spatial estimate gives
\begin{align}\label{eq:lc-boundary-case}
 \Pp(V_t)
 &\le\frac{4d\rho v_d(2M)^d}{1-\rho J_\alpha}
             e^{\beta_\alpha h-0.4\theta_\alpha M}\nonumber\\
 &\le C M^d e^{-c\alpha M}.
\end{align}
For the last inequality, use
$\beta_\alpha h\le\theta_\alpha M/20$ and
$\theta_\alpha\ge\vartheta_d\alpha$ for $\alpha\le1$.
The final-carrier maximum in \eqref{eq:lc-spatial-one-root} is what
allows the endpoint $s$ to range over the entire latter half-window.

Take $O(M^2/h)=O(M)$ deterministic windows whose latter halves cover
$[M^2/4,4M^2]$, with every full window contained in
$[M^2/8,4M^2]$.  Starts spaced by $h/2$, with a final window ending
exactly at $4M^2$, have these properties for $M\ge M_0$.
Define
\[
 \mathcal B_P=\mathcal M\cap\bigcap_t(U_t^c\cap V_t^c),
\]
where the intersection is over these finitely many starts.
The genealogy dichotomy is pathwise and uniform over all the stated
initial states and exterior trajectories.  It proves the absence of
infection throughout the required real-time interval. In each window
the all-root estimates contribute a factor of order at most $M^d$,
from the volume of the ball of possible starting positions. Summing
\eqref{eq:lc-interior-case} and \eqref{eq:lc-boundary-case} over the
$O(M)$ windows and adding \eqref{eq:lc-modulus} gives the bound
$CM^{d+1}e^{-c_1\alpha M}$ in \eqref{eq:lc-clearance-prob}.
\end{proof}

Exterior avoidance enters the pathwise implication on $\mathcal B_P\cap\mathcal D_Q$. The probability in \eqref{eq:lc-clearance-prob} concerns the private drivers of $P$.

\begin{remark}[Scope of the clearance input]\label{rem:lc-scope}
The theorem concerns a sparse population with prescribed initial positions.
Section~\ref{sec:ext-integration} will establish the required sparsity for
the original epidemic at a physical stopping time.  It can be used conditionally at a
physical stopping time if the population $P$ is selected from the
physical past, its current positions satisfy \eqref{eq:lc-radial-cap},
and its future drivers have the required independent Brownian and
Poisson laws.  It does not justify declaring a future-selected depleted
population to be Poisson or to have fresh independent trajectories.
An application based on such a selection instead needs an estimate
jointly controlling the depletion event and the witness events above.
The probability bound retains its polynomial prefactor; in particular
no onset threshold depending on $\alpha$ has been hidden in the
constants or in $M_0$.
\end{remark}

\subsection{Routes from transmission chains}
In a history that is only known to be contact-complete, an infection may be witnessed by a transmission chain in the sense of \cref{subsec:solutions}, which can repeat labels and pass through particles infected earlier. Part~(c) of \cref{thm:lc-local-clearance} needs a route in first-contact form. The following deterministic reduction supplies it.

\begin{lemma}[Routes from transmission chains]\label{lem:route-extraction}
Let $h$ be a complete contact-complete history on given paths and clocks, with infection times $b_i$ and removal times $d_i=D_i(b_i)$. Suppose there is a transmission chain to $(j,v)$ in $h$. Then there are distinct labels $0=i_0,i_1,\ldots,i_n=j$ and times $0=e_0\le e_1\le\cdots\le e_n\le v$ such that, for $1\le m\le n$,
\begin{enumerate}[label=\textup{(\roman*)},leftmargin=2.2em,itemsep=0.15em]
\item $b_{i_m}\le e_m<d_{i_m}$ and $D_{i_m}(e_m)=d_{i_m}$;
\item $e_m$ is the first time at or after $e_{m-1}$ at which $i_{m-1}$ and $i_m$ are within the contact distance, and $i_{m-1}$ is infectious throughout $[e_{m-1},e_m]$;
\end{enumerate}
and $j$ is infectious throughout $[e_n,v]$. If $v=b_j$, then $e_n=v$. If moreover $j\ne0$, equivalently $n\ge1$, then $i_{n-1}$ is a label other than $j$ that is infectious at $v$ and within the contact distance of $j$ at $v$. For $j=0$ the route consists of the root alone, has length zero and no penultimate carrier.
\end{lemma}

\begin{proof}
Induct through the chain, keeping a list of distinct labels with nondecreasing entry times. At the current endpoint $i$ of the chain at time $t$, the retained list ends in $i$ with entry $e\le t$. Every retained entry lies in its label's native interval $[b_i,d_i)$, and each retained edge is the first contact at or after the preceding entry, while its parent is infectious. Start with the root at time zero. A waiting step leaves the list unchanged. At a contact at time $t$ with a previously listed label $j'$, erase the suffix after its earlier occurrence. Its old entry still precedes $t$ and the chain certifies that $j'$ is live at $t$. It has a single infectious interval, so it can carry through the erased portion.

For a new label $j'$, take the first contact $u$ of $i,j'$ in $[e,t]$. It exists by continuity and the closed contact rule. Since $b_i\le e\le u\le t<d_i$, contact completeness gives $b_{j'}\le u$. The chain has $j'$ live at $t$, so $u<d_{j'}$. Append $j'$ at $u$. In particular $D_{j'}(u)=D_{j'}(b_{j'})$: there is no clock mark in $(b_{j'},u]$ when $u>b_{j'}$, and equality is immediate if $u=b_{j'}$. Thus moving the entry earlier preserves the native removal time. Neither induction step needs the recipient to be susceptible at the contact.

At the end of the chain the list ends in $j$ with entry $e_n\le v$, and $j$ is infectious on $[e_n,v]$ because $b_j\le e_n$ and $v<d_j$. If $v=b_j$, the last entry of $j$ is at most $v$ and at least its birth $v$, hence equals $v$. If $j\ne0$, the list has length $n\ge1$ because it starts at the root and contains $j$ only once; its penultimate carrier $i_{n-1}$ entered at $e_{n-1}\le v$, is infectious throughout $[e_{n-1},v]$ by~(ii), and is within range of $j$ at $e_n=v$. If $j=0$, the list is the root alone.
\end{proof}

\section{Depletion behind the front below the threshold}\label{sec:subcritical-herd}

This section carries out below the threshold the three steps described in \cref{sec:strategy}. \Cref{sec:clearance-setup} states the last-active-visit estimate on a strengthened favorable event $\cE_\alpha$. \Cref{subsec:amplified-cohort} proves the two depletion inputs. An ignited block satisfying the strengthened certificate supplies an amplified infected cohort (\cref{lem:amplified-cohort}). A target source passing a local density test $J_z$ for the fast color and a covering test $E_z$ has all its driver segments terminated by age $K=L^{d+5}$, because the witnesses of several nearby red sources infect every raw driver that has not already ended (\cref{lem:ext-finite-depletion}). For sources failing these tests depletion is not guaranteed; \cref{sec:ext-integration} shows that they are sparse and carry few particles, and at the physical stopping time $\sigma_s=\tau_z+s/2$ verifies the radial cap and the avoidance of distant drivers, so that \cref{thm:lc-local-clearance} gives the last-visit tail. \Cref{sec:ext-annulus-conclusion} deduces the annulus, prepares refuges, whose central singleton deliberately fails the cohort test, and counts clearance failures at the integer-valued physical stopping times $T_{z,s}=\lceil\tau_z+s/2\rceil$; this gives a positive density of particles that are never infected. These restarts use only the elapsed physical information, as in \cref{subsec:conditioning}. \Cref{sec:trace-geometry} compares the physical trace with the colored region. \Cref{tab:scales} collects the scales and times.

\begin{table}[htbp]
\centering\small
\begin{tabular}{@{}>{\raggedright\arraybackslash}p{0.2\textwidth}>{\raggedright\arraybackslash}p{0.38\textwidth}>{\raggedright\arraybackslash}p{0.34\textwidth}@{}}
\toprule
Scale or time & Role & Relations used \\
\midrule
$L$, $\alpha$ & block side; removal rate & $L^{-(d+4)}\le\alpha\le2^{d+4}L^{-(d+4)}$, so $\alpha L^3\le 2^{d+4}L^{-(d+1)}$ and $\alpha K\ge L$ \\
$\xi=\varepsilon L^2$ & forcing delay & $|\tau_z-\tau_w|\le\xi|z-w|_1$ \\
$T=\xi/\log\log L$ & relay window & $T<\xi$ \\
$R_{\rm box}=L^{1-1/d}$, $s_L$ & mesoscopic half-side (the boxes $Q_j$ have side $2R_{\rm box}$); duration of a local outbreak & $s_L=O(R_{\rm box})$, $T+s_L<L^2$ \\
$L^2$, $L^3$ & cohort selection deadline; mark-free interval of cohorts and owner packets & $d\xi<L^2$ \\
$S_{\rm c}=L^{2+\omega}$ & covering deadline $\tau_z+S_{\rm c}$, with $0<\omega<1/(100d)$ & $S_{\rm c}<K/2$ \\
$K=L^{d+5}$ & age by which a depleted source's drivers end & a mark in $[K/2,K]$ is likely \\
$R_L=L^{\omega/15}$ & radius of the local density balls in $J_z$ & \\
\midrule
$s$ & delay after coloring; window $[\tau_z+s,\tau_z+2s]$ & $s\ge s_0(L)$ \\
$\sigma_s=\tau_z+s/2$ & physical restart for the last-visit estimate; $M=\sqrt{2s}$ & $\tau_w+K<\sigma_s$ for $|w-z|_\infty\le s^{3/4}$ \\
$s^{3/4}$ & index radius of near origins $I_s(z)$ & $|\tau_w-\tau_z|\le d\xi s^{3/4}$ \\
$a_s=s^{49/100}$ & side of the counting cubes & $s^{45/100}+O(L)=o(a_s)$, $a_s=o(\sqrt s)$ \\
$b_s=s^{4/5}$ & prefix time for conditional independence & $K<b_s=o(s)$ \\
$r_s=s^{1/100}$ & dependence radius of the approximate bad field & \\
\midrule
$R$ & refuge radius, chosen after $L,\alpha$ & \\
$S_R=R^{4/3}$, $U=S_R/2$ & tag released at age $U$; relocation during $[U/2,U]$ & $L^3+1+O_L(R)<U$ \\
$m=\lceil R^{1/10}\rceil$ & half-width of the boundary strip & $m>b_L+2$ \\
$s=4S_R2^j$, $T_{z,s}$ & clearance scales; $T_{z,s}=\lceil\tau_z+s/2\rceil$ & $[\tau_z+s,\tau_z+2s]\subset[T_{z,s}+s/4,T_{z,s}+4s]$ \\
\bottomrule
\end{tabular}
\caption{Scales and times in Section~\ref{sec:subcritical-herd}, in source-relative or physical time at unit range. The relations in the last column are those used in the proofs.}
\label{tab:scales}
\end{table}

\subsection{The last-active-visit estimate}\label{sec:clearance-setup}
Since $\mathcal A(t)\subset H(t)$, the cumulative outer bound in
Section~\ref{sec:dynamical-consequences} already gives an outer speed for
active infection. The corresponding inner bound describes a region enclosed
by the past infectious trace. An infectious particle could still linger
near the origin or return there much later. How long after a block is
colored can an infectious particle visit it?

Write $\Upsilon_z$ for the last active visit to $B_z$ and $\Lambda_z$ for
the last infection acquired there. With $Y_i=X_i(b_i)$ for each infected
label, these times are
\[
 \Upsilon_z=\sup\{t:\mathcal A(t)\cap B_z\ne\varnothing\},\qquad
 \Lambda_z=\sup\{b_i:b_i<\infty,\ Y_i\in B_z\},
\]
with $\sup\varnothing=-\infty$. A particle infected elsewhere can enter
$B_z$ without causing a new infection there, so clearance requires control
of $\Upsilon_z$. We measure the delay from the first coloring time $\tau_z$.
Forcing can color a block before its first infectious visit, but it also
gives a deterministic bound on how late the block can be colored:
\begin{equation}\label{eq:ext-lipschitz}
 \tau_0=0,\qquad |\tau_z-\tau_w|\le\xi|z-w|_1,
 \qquad\xi=\varepsilon L^2.
\end{equation}

We work at unit range with $d\ge2$ and $0<\lambda<\lc(d,1)$,
where Section~\ref{sec:dynamical-consequences} gives a complete physical
history. On the same block sources we strengthen the good-block test,
following the depletion strategy of Dauvergne and Sly~\cite[Sections~5--6]{DauvergneSlySIR}.
Here $\cE_\alpha$ denotes the favorable event for this strengthened test.
Each source uses time relative to $\tau_z$ and supplies principal particles
in the core $A_z$ with intensity $\lambda q$, $q\ge3/4$.

An early infected cohort encounters other particles from its source.
To track how long those particles can transmit along their assigned paths,
we call the interval during which a label follows one raw source path or
one primary ignition stream a \emph{driver segment}. Removal ends the
particle's ability to transmit. Sewing at a primary ignition ends the
current segment while the same label continues on a new stream.

\Cref{sec:sparse-clearance} bounds late infectious visits for a sparse
population with independent Brownian futures when outside trajectories
avoid a surrounding ball. Section~\ref{sec:ext-finite-depletion} controls
the surviving source trajectories. Section~\ref{sec:ext-integration} uses
these estimates to bound the probability of sparsity and of incursions
from distant sources. At the restart, the actual particles are selected
using only the physical history up to that time.

\begin{theorem}[Last active visit and active annulus]\label{thm:ext-main}
For every fixed $d\ge2$ and $0<\lambda<\lc(d,1)$, choose the preceding $\varepsilon>0$ small enough and then $L$ large. For
\begin{equation}\label{eq:ext-alpha-scale}
 L^{-(d+4)}\le\alpha\le2^{d+4}L^{-(d+4)},
\end{equation}
the strengthened construction below has a favorable event $\cE_\alpha$ with $\Pp(\cE_\alpha)\to1$ as $L\to\infty$, uniformly over the rate window \eqref{eq:ext-alpha-scale}. For every $p>0$ there is $C_p<\infty$, depending on the fixed parameters, such that, uniformly in $z\in\Z^d$ and $u\ge1$,
\begin{equation}\label{eq:ext-LB}
 \Pp\bigl(\cE_\alpha\cap\{\Upsilon_z>\tau_z+u\}\bigr)
 \le C_p(1+u)^{-p}.
\end{equation}
The same bound holds with $\Lambda_z$ in place of $\Upsilon_z$, since every infection birth is an active visit. On $\cE_\alpha$, almost surely, for every fixed $0<c<L/(\xi\sqrt d)$ there is a deterministic $C<\infty$ such that
\begin{equation}\label{eq:ext-annulus}
 \varnothing\ne\mathcal A(t)
 \subset B(0,Ct)\setminus B(0,ct)
 \qquad\hbox{for all sufficiently large real }t.
\end{equation}
Every sufficiently small $\alpha$ is covered by taking $L=\lceil\alpha^{-1/(d+4)}\rceil$.
\end{theorem}

For $c<L/(\xi\sqrt d)$, \eqref{eq:ext-lipschitz} ensures that every block
meeting $B(0,ct)$ is colored by $\theta t$ for some $\theta<1$ and
all large $t$. An active visit there at time $t$ would therefore occur
at least $(1-\theta)t$ after coloring. Section~\ref{sec:ext-annulus-conclusion}
uses the last-visit bound \eqref{eq:ext-LB} to exclude such visits.

\subsection{Amplification and depletion of source populations}\label{subsec:amplified-cohort}

Section~\ref{sec:sparse-clearance} gives clearance once the particles that
can still carry infection satisfy a sparse radial count bound. Here an
early outbreak helps produce that sparsity. Successful blocks supply
infectious particles that encounter the remaining trajectories assigned
to a nearby source. Once a target is infected, a later removal mark ends
its ability to transmit along that path. If the label switches drivers
at an ignition, its old segment ends there and the label continues on
the new stream. We bound the duration of these segments source by source;
Section~\ref{sec:ext-integration} uses the bound at a physical restart.

The corresponding lattice cohort and source-termination estimates appear in~\cite[Lemmas~6.1--6.4 and Proposition~6.5]{DauvergneSlySIR}.
\subsubsection{Amplifying an early infected cohort}\label{subsec:amplification}
Propagation in Section~\ref{sec:propagation} needed one relay for each
outward face. Here we need enough infectious witnesses to meet every
possible target of a source even after some witnesses switch drivers.
In dimensions \(d\ge4\), the lower bound on the conditional mean relay count in Lemma~\ref{lem:relay-count} is too weak for the covering estimate below.

We split the principal particles into two independent groups. Relay
particles carry infection into the core; trial particles supply a local
population in which that infection can spread. These are color~1 and
color~2, respectively, in the proof. We pack the core with order $L$
disjoint boxes of side $2R_{\rm box}$, where $R_{\rm box}=L^{1-1/d}$. A successful trial in
one box infects order $R_{\rm box}^d=L^{d-1}$ particles. Success in a fixed
fraction of the boxes therefore gives order $L^d$ distinct infections.

We work at range one with $d\ge2$ and
$0<\lambda<\lc(d,1)$. To estimate a single trial we use
\cref{thm:growth} at one fixed auxiliary removal rate and compare with
infection without removal. The construction then identifies the resulting
infections in the actual SIR population on the required mark-free interval.

Keep $\xi=\varepsilon L^2$ and
$T=\varepsilon L^2/\log\log L$ from the block construction.  A candidate
$\chi=(U,u,c)$ consists of an admissible ignition rectangle $U$ containing
$B_z$, an ignition-net point $u\in\mathcal Q_U$, and a possible primary
index $c\in\mathcal N_z$.  Its prescribed ignition trajectory is
$b_\chi(s)=u+W_c(s)$, $0\le s\le T$.  There are at most $CL^d$ candidates.
In this subsection we condition only on the ignition streams when estimating
the probability of the resulting source event.  Assume their relevant
motions are regular in the sense of Section~\ref{sec:propagation}.

\begin{lemma}[Amplified early cohort]\label{lem:amplified-cohort}
There are constants $c_*>0$, $c>0$, $L_0<\infty$, and deterministic
$s_L=O(L^{1-1/d})$, depending on $d,\lambda,\varepsilon$ but not on the
removal rate, with the following properties.  Each source can be supplied
with independent auxiliary marks, without changing its physical particles.
There is an event $A_z^{\rm amp}$, measurable from this marked source and
the neighboring ignition streams, such that, for $L\ge L_0$,
\[
 \mathbb P\bigl((A_z^{\rm amp})^c\mid(F_c)_c\bigr)
 \le \exp(-cL^{0.9})
\]
whenever the relevant ignition motions are regular.

On $A_z^{\rm amp}$, for every candidate $\chi$ there is a set
$Q_{z,\chi}^{\rm amp}$ of at least $\lfloor c_*L^d\rfloor$ principal
source particles.  The set is determined by backward paths, forward paths
through $T+s_L$, and the auxiliary marks.  In particular,
$T+s_L<L^2$ for large $L$.  Suppose $\chi$ corresponds to an actual ignition, the relevant ignition
motions are regular through $T$, and the actual ignition stream and all
principal particles used in the comparison have no removal mark through
relative time $L^3$. Then every
member of $Q_{z,\chi}^{\rm amp}$ is infected by
$\tau_z+T+s_L$.  None of these particles switches away from its raw driver
before that time.
\end{lemma}

\begin{proof}
The proof has seven steps. We split the principal particles into relays and trial particles, fix a family of disjoint mesoscopic boxes in the core, and show that inward relays seed each box (Steps~1 and~2). In each box the trial particles form a homogeneous population, in which a local outbreak succeeds with probability bounded below, independently across boxes (Steps~3--5). Finally the outbreaks are identified in the actual SIR epidemic, because no particle used switches its driver or is removed before the deadline (Steps~6 and~7).

Independently mark the principal source process with two equally likely
colors.  This produces independent color-1 and color-2 Poisson processes.
Further independent uniform marks used for thinning below are also regarded
as source marks.  They select physical source particles and do not introduce
additional physical particles.  The backward-cone probability is the
constant $q\ge3/4$ of \cref{lem:freshness}.  Consequently each color has
initial spatial intensity $(\lambda q/2)\mathbf1_{A_z}(x)\,dx$, with
independent forward Brownian motions.

\emph{Step 1: a deterministic family of mesoscopic boxes.}
Put $R_{\rm box}=L^{1-1/d}$.  Inside the concentric half-core
$A_z^{\rm in}=Lz+[-L/16,L/16]^d$, choose disjoint cubes
\[
 Q_j=y_j+[-R_{\rm box},R_{\rm box}]^d,\qquad 1\le j\le J,
\]
with mutually disjoint interiors and with
$c_{\rm pack}L\le J\le C_{\rm pack}L$.  Such a family is obtained from
a grid of spacing $4R_{\rm box}$, discarding boundary cubes.  Write
$Q_j^{\rm seed}=y_j+[-R_{\rm box}/8,R_{\rm box}/8]^d$.  All boxes and seed subcubes are fixed
before examining any source or ignition path.
Since $R_{\rm box}^d=L^{d-1}$ and $J\ge c_{\rm pack}L$, order $R_{\rm box}^d$ distinct infections in each of $J/2$ boxes suffice for the volume-order cohort. We first obtain this count in the finite SI trials, then identify their labels and paths in the physical epidemic.

\emph{Step 2: inward relays provide a seed in each box.}
For a candidate $\chi$, retain color-1 principal paths which contact
$b_\chi$ within distance $1/4$ during $[T/4,T/2]$, stay in the interior of
$U$ until this contact, then stay in the interior of $U$ through time $T$,
and finish in $Q_j^{\rm seed}$ at time $T$.  Denote this finite Poisson
collection by $P_{\chi,j}$.  Its membership is determined by backward paths
and forward paths through $T$ only.

The occupation-to-distinct-contact calculation of \cref{lem:relay-count},
applied to the color-1 intensity, gives at least
\[
 \frac{c\lambda L^dT^{1-d/2}e^{-C L^2/T}}{\log(T+2)}
\]
as the mean number of paths making the prescribed contact before killing at
the boundary of $U$.  At the first contact the position has distance at
least $aL$ from $U^c$, for a fixed $a>0$, and the remaining time to $T$ lies
between $T/2$ and $3T/4$.  Every point of $Q_j^{\rm seed}$ is also a fixed
positive multiple of $L$ away from $U^c$.  Convexity of $U$, the Gaussian
density, and the Brownian bridge tube bound therefore give, uniformly over
the contact time and position,
\[
 \mathbb P\bigl(w(T)\in Q_j^{\rm seed},\,
          w\text{ stays in }U^\circ\text{ until }T
          \mid\text{contact record}\bigr)
 \ge cR_{\rm box}^dT^{-d/2}e^{-CL^2/T}.
\]
Multiplication yields
\begin{equation}\label{eq:amp-seed-mean}
 \mathbb E\bigl[|P_{\chi,j}|\mid(F_c)_c\bigr]
 \ge \frac{c\lambda L^dR_{\rm box}^dT^{1-d}e^{-CL^2/T}}{\log(T+2)}
 \ge \frac{cL}{(\log L)^C}.
\end{equation}
Here $R_{\rm box}^d=L^{d-1}$ and $T=L^{2+o(1)}$; the factors
$e^{-CL^2/T}$ and the remaining powers of $\log\log L$ are absorbed into
$(\log L)^C$.

Conditional on the streams, these are deterministic path restrictions of a
Poisson process.  In particular each count has its asserted Poisson law.
For a fixed candidate the collections for different $j$ are disjoint,
because their terminal positions belong to disjoint seed subcubes.  A union
bound over $j$ and the at most $CL^d$ candidates gives
\begin{equation}\label{eq:amp-seed-failure}
 \mathbb P\bigl(P_{\chi,j}=\varnothing
        \text{ for some }\chi,j\mid(F_c)_c\bigr)
 \le CL^{d+1}\exp\{-cL/(\log L)^C\}
 \le \exp(-c'L^{0.9})
\end{equation}
for sufficiently large $L$.
When $P_{\chi,j}$ is nonempty, choose one seed by a deterministic measurable
order on its prefixes, for example the lexicographic order of initial
positions.  The finite collections have almost surely distinct initial
positions.  This selection uses no path after time $T$.  For each fixed
candidate its chosen seeds are distinct, and their post-$T$ increments are
independent Brownian motions conditional on all color-1 prefixes through
$T$ and the ignition streams.

\emph{Step 3: a homogeneous population at the amplification time.}
From color 2 retain principal paths which stay in $B_z^\circ$ throughout
$[0,T]$ and whose positions at time $T$ lie in $A_z^{\rm in}$.  Their
terminal positions form a Poisson process with deterministic density
\[
 \nu_L(y)=\frac{\lambda q}{2}\mathbf1_{A_z^{\rm in}}(y)
                \int_{A_z}p_{B_z}(T,x,y)\,dx,
\]
where $p_{B_z}$ is the Dirichlet Brownian heat kernel.  Its symmetry gives
\[
 \int_{A_z}p_{B_z}(T,x,y)\,dx
 =\mathbb P_y\bigl(W_T\in A_z,\,
                 W_s\in B_z^\circ\text{ for }0\le s\le T\bigr).
\]
For $y\in A_z^{\rm in}$, the event
$\sup_{s\le T}|W_s-y|_\infty<L/16$ is contained in the event on the right.
Its probability is at least
$1-4d\exp\{-L^2/(512T)\}$, hence at least $1/2$ for large $L$.
Thus $\nu_L(y)\ge\lambda q/4$ on $A_z^{\rm in}$.

Set $\rho_*:=\lambda q/8$.  Thin using the independent uniform marks with
retention probability $\rho_*/\nu_L(y)$ at terminal location $y$.  The
result, denoted $\Pi_z^*$, is a homogeneous Poisson process of terminal
positions of intensity $\rho_*$ on $A_z^{\rm in}$.  Conditional on these
positions its future increments after $T$ are independent standard Brownian
motions.  This follows from the marking theorem and the Brownian Markov
property: the retained path restriction and the thinning depend on prefixes
through $T$, not on later increments.  The process is independent of color 1
and of the ignition streams.  In particular, its restrictions to the
disjoint $Q_j$ give independent finite populations with independent future
paths.

\emph{Step 4: a finite-box SI trial succeeds with uniformly positive probability.}
We establish the following fact, uniformly in a seed location
$x\in Q_j^{\rm seed}$.  Start an auxiliary SI process at time zero with a
single infected Brownian seed at $x$ and an independent intensity-$\rho_*$
Poisson population restricted to $Q_j$, using only these particles.  There
are fixed $\kappa_*>0$ and $b_*>0$ such that, with
$s_L=\kappa_*R_{\rm box}$, this process infects at least $b_*R_{\rm box}^d$ particles of its
Poisson population by time $s_L$, with probability at least $0.9$, for all
sufficiently large $L$.

To prove the fact, first consider a full-space intensity-$\rho_*$ population
with the same seed.  Since $\rho_*<\lc(d,1)$, the preceding
cumulative theorem, applied at tolerance $1/100$ and one fixed auxiliary
removal rate $\widehat\alpha>0$, supplies a constant $b_0>0$ and an event
of probability at least $0.99$ on which at least $b_0s^d$ distinct labels are
infected for all sufficiently large $s$.  Every finite ancestral chain of
this auxiliary SIR process is available in the no-removal SI process with
the same paths.  Hence this lower count applies to SI as well.  The
previously proved SI outer envelope gives a deterministic $V_*<\infty$
such that its cumulative trace lies in $B(x,V_*s)$ eventually almost
surely.  Combining these two events, for all sufficiently large deterministic
$s$ the probability of both displayed conclusions is at least $0.98$.
Translation invariance makes this bound independent of $x$.

Choose $\kappa_*>0$ with $V_*\kappa_*<1/8$.  Couple the restricted
population to this full-space process by adjoining an independent Poisson
population on $Q_j^c$.  Put $W_j=y_j+[-R_{\rm box}/2,R_{\rm box}/2]^d$.  A Gaussian maximum
bound and Campbell's formula give
\begin{align*}
 &\mathbb P\bigl(\text{an adjoined particle enters }W_j
                      \text{ during }[0,\kappa_*R_{\rm box}]\bigr)\\
 &\qquad\le \rho_*\int_{Q_j^c}
       \mathbb P_y\bigl(\exists s\le\kappa_*R_{\rm box}:\ W_s\in W_j\bigr)\,dy
       \le CR_{\rm box}^d e^{-cR_{\rm box}}.
\end{align*}
For the last inequality, if $|y-y_j|_\infty=u\ge R_{\rm box}$, entry requires a
Brownian maximum of at least $u/2$.  Integrate
$4d\exp\{-u^2/(8\kappa_*R_{\rm box})\}$ against the radial volume bound
$C_du^{d-1}\,du$.

On the full-space outer-envelope event at time $s_L$, its trace lies in
$B(x,R_{\rm box}/8)\subset y_j+[-R_{\rm box}/4,R_{\rm box}/4]^d$.  For large $R_{\rm box}$, its range-one contact
neighborhood lies inside $W_j$.  If no adjoined particle enters $W_j$, none
can meet any full-space infectious particle before $s_L$.  First-disagreement
comparison then makes the full-space and restricted SI epidemics identical
up to that time.  The restricted process consequently infects at least
$b_0\kappa_*^dR_{\rm box}^d-1$ Poisson particles with probability at least
$0.98-CR_{\rm box}^de^{-cR_{\rm box}}$.  Take
$b_*:=b_0\kappa_*^d/2$ and increase $L_0$.  This proves the asserted
$0.9$ bound.  No tail estimate for the random onset in the cumulative
theorem is used; convergence as $s_L\to\infty$ is enough for this fixed
success-probability bound.

\emph{Step 5: independent amplification trials.}
For each candidate $\chi$ and mesoscopic box $j$, start this finite SI trial
at relative time $T$ from its chosen color-1 seed, using only the color-2
particles of $\Pi_z^*$ whose terminal positions lie in $Q_j$.  Use their
actual raw future paths.  Conditional on the ignition streams and all
color-1 prefixes through $T$, the trials for a fixed candidate are
independent across $j$: the seeds are distinct with fresh independent
increments, and the color-2 marked Poisson restrictions to the boxes are
independent.  We do not condition on the color-2 prefixes or on future
confinement events when applying this independence assertion.

Each trial succeeds with probability at least $0.9$, uniformly over the
chosen seed locations.  Chernoff's inequality gives
\[
 \mathbb P\bigl(\text{fewer than }J/2\text{ trials succeed for }\chi
       \mid(F_c)_c,\ \text{color-1 prefixes}\bigr)
 \le e^{-cJ}
\]
whenever all seeds for that candidate exist.  Since $J\ge c_{\rm pack}L$,
a union bound over the at most $CL^d$ candidates gives total failure at most
$e^{-c'L}$.  Independence between different candidates is unnecessary.
In particular, reusing the color-2 process for all candidates is harmless.

At least $J/2$ successful trials, each infecting at least $b_*R_{\rm box}^d$ distinct color-2 labels in its own box, yield
\[
 (J/2)b_*R_{\rm box}^d\ge(c_{\rm pack}b_*/2)L^d .
\]
It remains to identify those infections on the original drivers.

\emph{Step 6: confinement prevents every relevant sewing.}
Include one further event: every retained color-2 trajectory, and every
color-1 seed selected for any candidate, stays in $B_z^\circ$ throughout
$[T,T+s_L]$.  All their terminal locations lie in $A_z^{\rm in}$, a
distance at least $cL$ from $B_z^c$.  For retained color 2, Campbell's
formula bounds the failure probability by
\[
 CL^d\exp(-cL^2/s_L).
\]
Conditional on the color-1 prefixes there are at most $CL^{d+1}$ selected
seeds across all candidates.  Each has a fresh Brownian future, giving the
additional bound
\[
 CL^{d+1}\exp(-cL^2/s_L).
\]
Because $s_L=\kappa_*L^{1-1/d}$, their sum is at most
$\exp(-cL^{0.9})$ for large $L$.  These estimates are combined with the
trial estimates by a union bound, not by conditioning the trials on
confinement.

This confinement is needed for all retained trial particles, not merely for
the infection trace of the artificial trials.  A particle infected earlier
by the actual epidemic could otherwise leave the colored block, switch its
driver, and invalidate a later artificial contact.

Let $A_z^{\rm amp}$ be the intersection of the seed-existence, amplification,
and confinement events above.  Equations \eqref{eq:amp-seed-failure} and the
subsequent bounds give its asserted conditional failure probability.

\emph{Step 7: transfer to the physical SIR epidemic.}
Consider the candidate corresponding to an actual ignition at position $x$.
The chosen net point satisfies $|x-u|\le1/8$.  The actual ignition particle
follows $x+W_c$ through $T$, since regular motion keeps it inside the already
colored rectangle $U$, and its required mark-free interval keeps it
infectious.  Each chosen color-1 seed makes its certified contact with
$u+W_c$ within distance $1/4$, hence an actual contact within distance
$3/8<1$.  Its complete prefix remains in $U^\circ$ through $T$, so it cannot
trigger a primary ignition or switch its raw driver before $T$.

The retained color-2 particles are principal and therefore are actual fresh
source-owned labels.  Their prefixes remain in the already colored
$B_z^\circ$ through $T$.  The additional confinement event keeps all these
particles, and the selected seeds, in the already colored $B_z^\circ$
through $T+s_L$.  Thus none switches its raw driver during the entire
comparison interval.  Formally, at a first putative switch its physical
position still equals its prescribed raw position, which lies in a block
already colored at $\tau_z$; it therefore cannot be the triggering particle
for a new primary ignition.  This rules out the switch without assuming in
advance that the raw and physical paths agree after it.  Transmitting to
another particle outside the colored
region can resample that recipient, but does not resample the transmitting
particle.

By the assumed absence of marks through relative time $L^3$, none of the
selected particles is removed during this interval.  At time $T$, every
chosen seed is infectious, and each retained color-2 particle is either
susceptible or already infectious.  On this finite collection the actual
epidemic therefore contains the infections of every artificial SI trial:
the paths coincide, there are no removals, and additional initial or
external infections can only enlarge an SI infected set.  This last
comparison is SI monotonicity on the mark-free interval; it is not a
monotonicity assertion for two positive-removal SIR processes.

The trials use disjoint labels in different boxes. Their volume-order count therefore holds for actual infected labels by relative time $T+s_L$. Take, for example,
$c_*=c_{\rm pack}b_*/4$, and select the first
$\lfloor c_*L^d\rfloor$ such labels using a deterministic prefix-measurable
order.  This defines $Q_{z,\chi}^{\rm amp}$ and proves all assertions.
\end{proof}

\subsubsection{Finite-source depletion}
\label{sec:ext-finite-depletion}
Fix
\[
 0<\omega<\frac1{100d},\qquad
 \varepsilon\le\frac1{128d},\qquad
 S_{\rm c}=L^{2+\omega},\qquad K=L^{d+5}.
\]
Decrease $\varepsilon$ further if required by the freshness construction.
Put
\[
 m_L=\lfloor c_*L^d\rfloor .
\]
On a successful ignition, \cref{lem:amplified-cohort} supplies at least
$m_L$ infected witnesses before relative time $L^2$. Since $c_*L^d\to\infty$, we have $m_L-1\ge c_*L^d/2$ for all sufficiently large $L$. For each
of the $O(L^d)$ candidate ignitions, the selection uses only raw paths
through $L^2$ and the relevant ignition-stream prefixes; $c_*>0$ is
fixed as $L$ grows. The strengthened test below keeps each unsewn witness
infectious through relative time $L^3$ in its own source.

For a target source $z$, the contact deadline is $\tau_z+S_{\rm c}$. By then,
on the local events specified below, every target raw segment has either
ended or carried infection. The later deadline $\tau_z+K$ allows time
for a removal mark to end any infected segment still on its driver.

\subsubsection*{The finite packet of possible raw owners}
Define
\begin{equation}\label{eq:ext-Hplus}
 \mathcal O_z=\{a\in\mathcal P_z:\ a(u)\in D_z\text{ for some }0\le u\le d\xi\}.
\end{equation}
All actual raw labels owned by $z$ belong to $\mathcal O_z$. Indeed, by $\tau_z+d\xi$ every star-neighbor of $z$ is colored. Their collars cover an open neighborhood of $\partial D_z$. A previously unexposed continuous path entering $D_z$ later would have entered an already active neighboring collar first. A path already in $D_z$ would have been exposed earlier. Star-neighbors, rather than only nearest neighbors, are needed at corners of $D_z$.

The restriction in \eqref{eq:ext-Hplus} is deterministic on the source path space; hence $|\mathcal O_z|$ is Poisson and, by Campbell's formula and Brownian maximal moments,
\begin{equation}\label{eq:ext-packet-mean}
 \Ee|\mathcal O_z|
 \le\lambda\Ee\bigl[C_d(L+\sup_{u\le d\xi}|W(u)|)^d\bigr]
 \le C_{d,\lambda}L^d.
\end{equation}
Membership is decided before relative time $d\xi<L^2$ and does not use marks.

\subsubsection*{The strengthened good-block event}
Add to the original good-block event the amplified-cohort certificate, no mark on any atom of $\mathcal O_z$ through relative time $L^3$, and no mark on any relevant neighboring ignition stream through $L^3$. Conditional on regular neighboring motions, the additional source failure has probability at most
\begin{equation}\label{eq:ext-strengthened-failure}
 e^{-cL^{0.9}}+\alpha L^3\Ee|\mathcal O_z|
 \le e^{-cL^{0.9}}+CL^{-1}.
\end{equation}
The ignition-stream failure is at most $C\alpha L^3\le CL^{-(d+1)}$. The original relay failure still tends to zero. The preceding star-cover coupling therefore supplies an independent Bernoulli field of parameter $p_L\to0$ that dominates the new bad-seed set.

The coupling can be made from these finite prefixes and auxiliary independent uniforms: the source residual probability conditional on the streams depends only on the stream prefixes actually used by the certificate. Its Bernoulli enlargement and the star bits therefore need not reveal any later Brownian increments. This observation is essential for the long-time concentration step.

Use the dominating independent Bernoulli field itself as the seed set in the deterministic SSP embedding, declaring its additional sites bad as well. This is legitimate because every remaining good site still satisfies the propagation certificate; the physical coloring times are unchanged. Let $\cE_\alpha$ be the favorable encapsulation event for this seed field, intersected with the preceding almost-sure physical upper bounds. Its probability tends to one. Outside the enclosing set $\mathcal D$, all sites are eventually red. Every red site is genuinely ignited and satisfies the strengthened certificate. Thus, unless a cohort label is sewn, it remains on its raw path and infectious through relative time $L^3$.

Write $I(z,h)=\{w\in\Z^d:|w-z|_\infty\le h\}$ for the cube of sites of index radius $h$ about $z$, and set $R_L=L^{\omega/15}$.
Let $J_z$ be the event that every ball $D_1(x,R_L)$ with $x\in I(z,2L^\omega)$ has at most one third of its sites in $\mathcal D$. By \cref{prop:ssp-estimates},
\begin{equation}\label{eq:ext-J-prob}
 \Pp(J_z^c)\le C L^{d\omega}
 \exp\{-L^{c\omega/\log\log L}\}.
\end{equation}
On $J_z\cap\cE_\alpha$ these balls contain at least a fixed positive fraction of red sites.

\begin{lemma}[Termination of source drivers]
\label{lem:ext-finite-depletion}
There is an event $E_z$, determined by source and ignition packets at index distance $O(L^\omega)$ from $z$, using their Brownian prefixes through $L^3$ and marks through $K$, for which
\begin{equation}\label{eq:ext-E-prob}
 \Pp(E_z^c)\le C\exp\{-cL^{\omega/6}\}.
\end{equation}
On $\cE_\alpha\cap J_z\cap E_z$, every raw source-$z$ driver segment and every primary-$z$ ignition driver segment ends by $\tau_z+K$.
\end{lemma}

\begin{proof}
\emph{Step 1: movement.} There is an event $\mathsf M_z$ such that, simultaneously for $w\in I(z,4L^\omega)$, $a\in \mathcal O_w$, and $0\le u\le L^3$,
\begin{equation}\label{eq:ext-local-motion}
 |a(u)-Lw|_\infty
 \le C L^{1+\omega/10}(1+u/L^2)^{1/2+\omega/5},
\end{equation}
and $\Pp(\mathsf M_z^c)\le C e^{-cL^{\omega/6}}$. To verify the source-selection point, write $a(u)=x+W(u)$. If $a\in \mathcal O_w$, its possible initial positions lie in a set of volume at most $C(L+\sup_{u\le d\xi}|W(u)|)^d$. Campbell and Cauchy--Schwarz therefore bound the expected number violating the Brownian maximum requirement at a dyadic time $U\ge L^2$ by
\[
 CL^d\exp\{-cL^{\omega/5}(1+U/L^2)^{2\omega/5}\}.
\]
The same bound handles an excessively distant initial position and the first interval $[0,L^2]$. Sum over $O(\log L)$ times and $O(L^{d\omega})$ sources. The constant in \eqref{eq:ext-local-motion} absorbs interpolation. In particular, targets from $\mathcal O_z$ remain within $CL^{1+0.7\omega}$ of $Lz$ through time $S_{\rm c}$, and cohort prefix positions at $L^2$ are within $CL^{1+\omega/10}$ of their source centers.

\emph{Step 2: a robust cover estimate.} Condition on all ignition streams, all relevant source backward paths and prefixes through $L^2$, their needed marks, and the complete path through $S_{\rm c}$ of one target $a\in \mathcal O_z$. Remove that target from all witness cohorts. Every other witness has an independent Brownian future after its prefix time $L^2$.

For a witness $w$ and integer shift $k$, set
\[
 R_w=\int_{S_{\rm c}/2}^{S_{\rm c}-1}{\bf1}_{\{|w(t+k)-a(t)|\le1/8\}}\,dt.
\]
The first hit of this moving ball is a stopping time for the witness, with the target path fixed. Following that hit, the expected remaining occupation is at most
$\int_0^{2S_{\rm c}}\min(1,C_du^{-d/2})\,du\le C_d\log S_{\rm c}$.
At the first hit, the probability that the witness stays within $1/8$ of its hit position for the next unit of time is a constant $p_d>0$. Consequently
\begin{equation}\label{eq:ext-cover-prob}
 \Pp\left(\exists t\in[S_{\rm c}/2,S_{\rm c}-1]:
  \sup_{0\le v\le1}|w(t+k+v)-a(t)|\le\tfrac12
  \,\middle|\,\mathcal I\right)
 \ge \frac{c_d\Ee(R_w\mid\mathcal I)}{\log S_{\rm c}}.
\end{equation}
Here $\mathcal I$ denotes the conditioning just specified. Only the ordinary first hit is used as a stopping time; the future-looking robust cover is not.

\emph{Step 3: uniform patterns and clock offsets.} For each $w\in I(z,4L^\omega)$, specify a red indicator, one of its $O(L^d)$ cohort choices, and an integer $k_w$ satisfying $|k_w|\le4d\varepsilon S_{\rm c}+1$. There are at most
\begin{equation}\label{eq:ext-pattern-count}
 \exp\{CL^{d\omega}\log L\}
\end{equation}
such patterns. Restrict to red patterns with the density required by $J_z$. If a selected cohort has fewer than $m_L=\lfloor c_*L^d\rfloor$ labels, impose no requirement for that pattern; actual red patterns have the required size, since the cohorts of \cref{lem:amplified-cohort} contain at least $\lfloor c_*L^d\rfloor$ labels. Also impose the covering requirement only when all relevant prefix positions and the target path satisfy the bounds visible under $\mathcal I$. They do so on $\mathsf M_z$.

For each target time $t$, there are at least $cR_L^d$ selected red sources within $R_L$ index steps of its current block, and each supplies at least $m_L-1\ge c_*L^d/2$ witnesses. Their elapsed Brownian times from the prefix to $t+k_w$ lie in $[S_{\rm c}/4,2S_{\rm c}]$. Their starting positions are within $CL^{1+\omega/10}$ of $a(t)$; the square of this distance is $o(S_{\rm c})$. The Gaussian lower bound gives contact-ball probability at least $cS_{\rm c}^{-d/2}$. Thus, with a constant $c$ that now includes the factor $c_*/2$,
\[
 \sum_w\Ee(R_w\mid\mathcal I)
 \ge c L^d R_L^d S_{\rm c}^{1-d/2}
 =cL^{2+\omega(1-13d/30)}.
\]
By our choice of $\omega$, after division by $\log S_{\rm c}$ this exceeds $L^{1.9}$ for large $L$. The robust-cover indicators are independent conditional on $\mathcal I$, being functions of different witness futures. Chernoff's inequality bounds the probability of at most $L$ covers by $e^{-cL^{1.9}}$.

Let $\mathsf W_z$ require more than $L$ robust covers for every allowed pattern and target, with the exceptions just specified. The target count is already known at the prefix. Applying the estimate to each target after conditioning on its own future, then averaging, gives a factor $\Ee|\mathcal O_z|\le CL^d$. Together with \eqref{eq:ext-pattern-count},
\[
 \Pp(\mathsf W_z^c\cap\mathsf M_z)\le e^{-c'L^{1.9}}.
\]
This definition is universal over the patterns: no conditioning on the actual coloring times or colors has occurred.

\emph{Step 4: sewing and the physical contact.} The actual offset satisfies
$\tau_z-\tau_w=k_w+\rho_w$, with $k_w\in\Z$ and $0\le\rho_w<1$, and its integer part belongs to the above range by \eqref{eq:ext-lipschitz}. Under $\mathsf M_z$, every witness raw path, before its first sewing and through physical time $\tau_z+S_{\rm c}$, stays in blocks within index distance $6L^\omega$ of $z$. Each first sewing uses a different primary block, and a block can be primary only once. At most $CL^{d\omega}<L$ witness labels can therefore lose their raw drivers in the window.

For the actual red pattern, one of the more than $L$ robust covers is supplied by an unsewn witness. It was infected before relative time $L^2$, and its red-source certificate has no marks through $L^3$. At the physical contact time $\tau_z+t$, its position is $w(t+k_w+\rho_w)$, within $1/2$ of $a(t)$. Hence a target still susceptible on its raw driver is infected then. If it was already infected or its driver ended earlier, the assertion is already satisfied. Every target raw segment is therefore infected or terminated by $\tau_z+S_{\rm c}$.

\emph{Step 5: a late mark.} Let $\mathsf K_z$ require a mark in $[K/2,K]$ for every $a\in \mathcal O_z$ and for $F_z$. Marks are independent of the path restriction defining $\mathcal O_z$, so
\[
 \Pp(\mathsf K_z^c)\le(CL^d+1)e^{-\alpha K/2}\le Ce^{-cL}.
\]
Since $S_{\rm c}<K/2$, every infected raw segment not already sewn is removed by that mark. A primary ignition segment is infected at its start and satisfies the same conclusion. Set $E_z=\mathsf M_z\cap\mathsf W_z\cap\mathsf K_z$; the stated failure bound and driver termination follow.
\end{proof}

On $\cE_\alpha$, a source $z$ passing both local tests $J_z$ and $E_z$
has no driver segment continuing beyond $\tau_z+K$. For the remaining
sources we must count how many trajectories they can contribute near a
restart. A source's packet size can be correlated with failure of its
local tests, so this count requires joint control of both quantities.

\subsection{From finite-source depletion to the last-active-visit tail}
\label{sec:ext-integration}

To bound the probability of an active visit to $B_z$ during
$[\tau_z+s,\tau_z+2s]$, we inspect the epidemic at the earlier time
\begin{equation}\label{eq:ext-restart-time}
 \sigma_s=\tau_z+s/2,
\end{equation}
a physical stopping time, since the coloring time $\tau_z$ is determined by the elapsed physical history. Let $\mathsf L_{z,s}$ be the indicated window visit and $A_{z,s}$ the actual radial condition \eqref{eq:lc-radial-cap} with $M=\sqrt{2s}$ for the near-origin population $P$ selected at $\sigma_s$. Write $\mathcal Z_s$ for distant-driver avoidance and $\mathcal B_P$ for the private clearance certificate of \cref{thm:lc-local-clearance} at this restart. The pathwise implication in the proof of \cref{prop:ext-late-window} gives
\[
 \Pp(\cE_\alpha\cap \mathsf L_{z,s})\le
 \Pp(\cE_\alpha\cap A_{z,s}^c)+\Pp(\mathcal Z_s^c)
 +\Ee\!\left[\mathbf1_{A_{z,s}}\Pp(\mathcal B_P^c\mid\cF_{\sigma_s}^{\mathrm{phys}})\right].
\]
Depletion and packet motion bound the first term, travel from distant sources the second. Only the actual radial condition enters the conditional clearance estimate. Dyadic summation gives \eqref{eq:ext-LB}.

The three terms are estimated with the following events, all at the fixed scale $s$.
\begin{itemize}[leftmargin=1.5em,itemsep=0.15em]
\item \emph{Depletion failures are sparse} ($\mathcal R_s$, \cref{subsec:sparse-counts}): the sources failing their local tests $J_w$ or $E_w$ of \cref{lem:ext-finite-depletion} occupy at most a small fraction $q_L$ of every relevant index cube.
\item \emph{Failed sources carry few particles} ($\mathcal Y_s$, \cref{subsec:sparse-counts}): the total packet count of these sources in every relevant index cube is at most a small fraction $\kappa_L$ of its cardinality.
\item \emph{Motion of packets} ($\mathcal M_s$ and $\mathcal V_s$, \cref{subsec:later-positions}): packets move little during their prefixes and over the range of possible coloring offsets, so that counts at a common source age transfer to the physical restart.
\item \emph{Common-age position concentration} (\cref{subsec:later-positions}): for every cube $Q$ of the covering family, with threefold enlargement $Q^*$, the packets of failed sources in $I_s(z)$ that lie in $Q^*$ at the common source age $s/2$ number at most $\rho_\alpha a_s^d$; this is the complement of the event in \eqref{eq:ext-position-concentration}. Prefix-motion and offset control alone do not give the radial bound; this test is also needed.
\item \emph{Radial cap at the restart} ($A_{z,s}$, \cref{subsec:restart-population}): on $\cE_\alpha$ the preceding events, including the successful concentration test, with a bound on the total near population, imply the radial cap for the population $P$ selected at $\sigma_s$; this event depends only on the physical history up to $\sigma_s$.
\item \emph{Distant-driver avoidance} ($\mathcal Z_s$, \cref{subsec:distant-origins}): no packet of a distant origin visits a neighborhood of the target during the comparison window.
\item \emph{Clearance} ($\mathcal B_P$, \cref{prop:ext-late-window}): the certificate of \cref{thm:lc-local-clearance} for the private continuations of the drivers of $P$.
\end{itemize}
Thus the first term in the decomposition is controlled by depletion and sparsity, the second by distant-driver avoidance, and the third by clearance. Sources passing their local tests contribute nothing near the target at the restart, by \cref{lem:ext-finite-depletion}; the sparsity estimates are needed only for the others, and they must allow the failure of a source's tests to be correlated with its packet count.

All constants in this section may depend on the fixed $L,\alpha,d,\lambda$, but are uniform in the block $z$. Write $K=L^{d+5}$ as in \cref{sec:ext-finite-depletion}. All estimates below are for $s\ge s_0(L)$; increasing the final constant handles smaller delays.

\subsubsection{The bad-source field and its finite-prefix measurability}

Use the events $E_w,J_w$ of \cref{lem:ext-finite-depletion}, and define
\[
 \mathsf b_w=\mathbf1_{E_w^c\cup J_w^c},\qquad
 \mathsf n_w=|\mathcal O_w|+1,\qquad
 \mu_L=\Ee|\mathcal O_w|\le C_{d,\lambda}L^d.
\]
The additional packet in $\mathsf n_w$ is the possible primary-$w$ ignition segment. The variables $\mathsf n_w-1$ are independent Poisson variables with mean $\mu_L$. We do not assert their independence from the indicators $\mathsf b_w$.

By \cref{lem:ext-finite-depletion}, on $\cE_\alpha$,
\begin{equation}\label{eq:ext-good-source-ended}
 \mathsf b_w=0
 \quad\Longrightarrow\quad
 \text{every source-$w$ driver segment ends by }\tau_w+K.
\end{equation}
Equations \eqref{eq:ext-J-prob} and \eqref{eq:ext-E-prob}, with constants decreased if necessary, give
\begin{equation}\label{eq:ext-bad-mean}
 \sup_w\Pp(\mathsf b_w=1)
 \le C\exp\{-L^{c\omega/\log\log L}\}.
\end{equation}
For $m$ large compared with the fixed radius $L^\omega$, apply \cref{prop:ssp-estimates} to the finitely many enclosing-set membership questions defining $J_w$. This produces $\mathsf b_w^{[m]}$, determined by independent packet indices at distance at most $Cm$ from $w$, with
\begin{equation}\label{eq:ext-bad-approx}
 \Pp(\mathsf b_w^{[m]}\ne\mathsf b_w)
 \le C_L\exp\{-m^{c/\log\log(m+e^e)}\}.
\end{equation}
The local event $E_w$ requires no spatial approximation.

Both the exact indicators and these approximants use Brownian source prefixes through $L^3$, marks through $K$, source backward paths, and the auxiliary coupling uniforms. In particular they do not inspect Brownian increments after $K$. Although the full enclosing set uses infinitely many spatial indices, it is a function of the finite-prefix Bernoulli field described in \cref{sec:ext-finite-depletion}. This distinction will permit conditioning on all bad-source indicators while retaining independent later Brownian increments.

Let $c_0$ be the constant in \cref{thm:lc-local-clearance}, and put
\[
 \Delta_\alpha=\tfrac12c_0\alpha^{d/2},\qquad
 M_*=100d(d+4),\qquad
 \kappa_L=L^{-M_*},\qquad q_L=L^{-10M_*}.
\]
For all sufficiently large $L$, \eqref{eq:ext-alpha-scale} and \eqref{eq:ext-bad-mean} imply
\begin{equation}\label{eq:ext-sparse-constants}
 \sup_w\Pp(\mathsf b_w=1)<q_L/16,\qquad
 \mu_Lq_L\ll\kappa_L,\qquad
 C_{d,\lambda}\kappa_LL^{-d}\ll\Delta_\alpha.
\end{equation}
Here the last two inequalities mean that the ratios can be made smaller than any fixed constants needed below. The first follows because the right side of \eqref{eq:ext-bad-mean} decays faster than every power of $L$.

\subsubsection{Sparse source counts and packet-mass bounds}\label{subsec:sparse-counts}

Fix $z$ and set
\[
 I_s(z)=\{w:|w-z|_\infty\le s^{3/4}\},\qquad
 a_s=s^{49/100}.
\]
Tile space by cubes $Q$ of side $a_s$, using a deterministic grid translated by $Lz$, and retain all cubes meeting $B(Lz,2s)$. The side $a_s$ is smaller than the diffusion length $\sqrt s$ but larger
than the displacement error $s^{45/100}$ incurred when passing from
source ages to physical time. There are only polynomially many such cubes. For each center $y$, take index cubes
\[
 \Gamma_j(y)=\{w:|Lw-y|_\infty\le2^{j+2}\sqrt s\},
 \qquad 0\le j\le j_{\max}=O(\log s),
\]
where the largest cube contains $I_s(z)$. Their cardinalities $n_j(y)$ satisfy
\begin{equation}\label{eq:ext-source-annuli-size}
 c_Ls^{d/2}\le n_j(y)\le C_Ls^d,\qquad
 n_j(y)\le C_dL^{-d}2^{jd}s^{d/2}.
\end{equation}

Approximate the bad field at index radius $r_s=s^{1/100}$. By \eqref{eq:ext-bad-approx} and a union bound over the polynomial-size region containing all the relevant index cubes, the exact and approximate fields agree there except with probability
\[
 C_L\exp\{-s^{c_1/\log\log(s+e^e)}\}.
\]
For large $s$, $\Ee\mathsf b_w^{[r_s]}<q_L/8$. Partition the lattice into $O(r_s^d)$ congruence classes whose spacing exceeds the dependence radius. In each class the approximating indicators are independent. Since every $\Gamma_j$ has side much larger than $r_s$, its classes have at most twice their average cardinality. Hoeffding's inequality, followed by the union over classes, gives
\[
 \Pp\left(\sum_{w\in\Gamma_j(y)}\mathsf b_w^{[r_s]}
                         >q_L n_j(y)\right)
 \le Cr_s^d\exp\{-cq_L^2n_j(y)/r_s^d\}.
\]
The exponent is at least $c_Ls^{d(1/2-1/100)}$. Union over the cube centers and radii therefore gives an event $\mathcal R_s$ on which
\begin{equation}\label{eq:ext-sparse-bad-sites}
 \sum_{w\in\Gamma_j(y)}\mathsf b_w\le q_Ln_j(y)
 \quad\text{for every retained }y,j,
\end{equation}
and
\[
 \Pp(\mathcal R_s^c)
 \le C_L\exp\{-s^{c_2/\log\log(s+e^e)}\}.
\]

We next bound the number of particles carried by these bad sources. Conditioning on the bad field and then declaring the corresponding counts Poisson would be incorrect. Instead, fix a deterministic set $\Gamma$ of $n$ indices and union over all its subsets $A$ of cardinality at most $q_Ln$. For each fixed subset,
\[
 \sum_{w\in A}\mathsf n_w
 =|A|+\operatorname{Poisson}(\mu_L|A|).
\]
Pad the subset to cardinality $\lceil q_Ln\rceil\le2q_Ln$. The binomial entropy bound and the Poisson Chernoff bound imply, for large $n$,
\begin{align}
 &\Pp\left(\exists A\subset\Gamma,\ |A|\le q_Ln:
                    \sum_{w\in A}\mathsf n_w>\kappa_Ln\right)
 \nonumber\\
 &\quad\le
 \exp\left\{2q_Ln\log(e/q_L)
 -\frac{\kappa_Ln}{2}
       \log\frac{\kappa_L}{4e\mu_Lq_L}\right\}
 \le e^{-c_Ln}.
 \label{eq:ext-mass-subset}
\end{align}
The final inequality follows from \eqref{eq:ext-sparse-constants}. It requires no independence between flags and packet counts.

Combine \eqref{eq:ext-mass-subset} with \eqref{eq:ext-sparse-bad-sites}, and take the same polynomial union. We obtain an event $\mathcal Y_s$ such that
\begin{equation}\label{eq:ext-packet-mass-cap}
 \sum_{w\in\Gamma_j(y)}\mathsf b_w\mathsf n_w
 \le\kappa_Ln_j(y)
 \quad\text{for all retained }y,j,
\end{equation}
with
\begin{equation}\label{eq:ext-Y-tail}
 \Pp(\mathcal Y_s^c)
 \le C_L\exp\{-s^{c_3/\log\log(s+e^e)}\}.
\end{equation}

\subsubsection{Independent later positions and actual sparse density}\label{subsec:later-positions}

At the physical restart $\sigma_s$, a trajectory from source $w$ has
age $s/2+\tau_z-\tau_w$. The offset depends on the epidemic. We first
count packet positions at the common age $s/2$, using independent
Brownian increments after a fixed prefix. We then bound the displacement
over all allowed offsets to transfer this count to the physical restart.

Set $b_s=s^{4/5}$. For large $s$, $K<b_s=o(s)$. Let $\mathcal J_s$ contain all source backward paths, all source and ignition paths through relative time $b_s$, all marks and auxiliary uniforms used to determine the bad field, and the packet membership/count information. The event $\mathcal Y_s$ and the exact bad field are $\mathcal J_s$-measurable. Every packet has independent Brownian increments after $b_s$, conditionally on $\mathcal J_s$.

For a possible ignition packet use the template $Lw+W_w(u)$. Its actual ignition location differs from $Lw$ by $O(L)$, independently of whether that location is known under this conditioning. We will absorb this bounded offset by enlarging target cubes.

The Campbell/reflection argument in \cref{lem:ext-finite-depletion} gives a prefix-measurable event $\mathcal M_s$ on which every packet from $I_s(z)$ is within $s^{45/100}$ of its source center at relative time $b_s$, and
\begin{equation}\label{eq:ext-prefix-motion}
 \Pp(\mathcal M_s^c)
 \le C_Ls^{3d/4}e^{-c_Ls^{1/10}}.
\end{equation}
For raw packets, the deterministic restriction defining $\mathcal O_w$ is handled by Campbell and Cauchy--Schwarz exactly as in the finite-source motion estimate. The exponent is $s^{9/10}/b_s=s^{1/10}$. Ignition templates use the ordinary Brownian bound.

Evaluate every packet at the deterministic relative time $s/2$. Conditional on $\mathcal J_s$, these positions are independent Gaussians with variance $s/2-b_s$. On $\mathcal M_s$, a packet from the $j$th source annulus about a cube $Q$ satisfies
\begin{equation}\label{eq:ext-position-kernel}
 \Pp(a(s/2)\in Q^*\mid\mathcal J_s)
 \le C_da_s^ds^{-d/2}e^{-c_d4^j},
\end{equation}
where $Q^*$ is three times $Q$ and the innermost annulus has a constant instead of the last factor. The prefix error $s^{.45}$ and cube radius $s^{.49}$ are both $o(\sqrt s)$.

On $\mathcal Y_s\cap\mathcal M_s$, \eqref{eq:ext-packet-mass-cap} and \eqref{eq:ext-source-annuli-size} show that the conditional mean number of bad-source packet positions in $Q^*$ is at most
\[
 C\kappa_LL^{-d}a_s^d
          \sum_{j\ge0}2^{jd}e^{-c4^j}
 \le C'\kappa_LL^{-d}a_s^d.
\]
Choose $\rho_\alpha>0$ smaller than $\Delta_\alpha/(100C_d)$, and use \eqref{eq:ext-sparse-constants} so that the last expression is at most $\rho_\alpha a_s^d/8$. Conditional Chernoff gives
\begin{equation}\label{eq:ext-position-concentration}
 \Pp\left(
 \sum_{w\in I_s(z)}\mathsf b_w
 \sum_{a\in\operatorname{packet}(w)}
       \mathbf1_{\{a(s/2)\in Q^*\}}
       >\rho_\alpha a_s^d
       \,\middle|\,\mathcal J_s\right)
 \le e^{-c\rho_\alpha a_s^d}
\end{equation}
on $\mathcal Y_s\cap\mathcal M_s$. Taking the union over target cubes costs only a polynomial factor.

For $w\in I_s(z)$, the coloring Lipschitz bound gives
$|\tau_w-\tau_z|\le d\xi s^{3/4}$. Thus its position at $\sigma_s$ uses a source-relative time within $C_Ls^{3/4}$ of $s/2$. A separate Brownian modulus estimate gives an event $\mathcal V_s$ on which every packet from $I_s(z)$ moves at most $s^{45/100}$ between relative time $s/2$ and any time in this window, with
\begin{equation}\label{eq:ext-offset-modulus}
 \Pp(\mathcal V_s^c)
 \le C_Ls^{3d/4}\exp\{-c_Ls^{9/10-3/4}\}
 =C_Ls^{3d/4}e^{-c_Ls^{3/20}}.
\end{equation}
Here the membership test for $\mathcal O_w$ occurs before the entire window, so Campbell and independent Brownian future increments justify the bound. We do not condition \eqref{eq:ext-position-concentration} on $\mathcal V_s$; the two probability estimates are combined only afterward.

Since $s^{.45}+O(L)=o(a_s)$, any actual packet position in $Q$ at $\sigma_s$ forces its deterministic-time template position into $Q^*$. Also, for large $s$,
\[
 \tau_w+K\le\tau_z+d\xi s^{3/4}+K<\sigma_s
 \qquad(w\in I_s(z)).
\]
On $\cE_\alpha$, every still-live packet with origin in $I_s(z)$ is consequently from a bad source, by \eqref{eq:ext-good-source-ended}. We have proved that, except on an event of probability
\begin{equation}\label{eq:ext-density-error}
 C_L\exp\{-s^{c_4/\log\log(s+e^e)}\},
\end{equation}
the following holds on $\cE_\alpha$, simultaneously for the retained cubes:
\begin{equation}\label{eq:ext-actual-density}
 \#\left\{\begin{array}{l}
 \text{unremoved labels in }Q\text{ at }\sigma_s
 \text{ whose current}\\
 \text{driver origin lies in }I_s(z)
 \end{array}\right\}
 \le\rho_\alpha a_s^d.
\end{equation}

\subsubsection{The physical population used at the restart}\label{subsec:restart-population}

Let $P$ be the set of unremoved, already exposed physical labels at $\sigma_s$ whose \emph{current actual} driver origin lies in $I_s(z)$. At a primary ignition a label can continue on a new driver after its old segment ends, so we use the driver it follows at the restart. A raw owner is recorded at its first encounter with an active collar, and a primary origin is recorded at its actual ignition. These decisions use only the physical past and the causal coloring records. No filler atom, counterfactual source assignment, or eventual owner of an unexposed label enters this selection. Its cardinality is at most $\sum_{w\in I_s(z)}\mathsf n_w$. A Poisson Chernoff bound gives
\begin{equation}\label{eq:ext-total-restart-pop}
 |P|\le C_Ls^{3d/4}
\end{equation}
except with probability $e^{-c_Ls^{3d/4}}$.

Put $M=\sqrt{2s}$. For every integer $j\ge1$ with $jM\le s$, cover the closed ball $\overline B(Lz,jM)$ by retained mesoboxes meeting it. Because $M/a_s\to\infty$, their number is at most $C_d(jM/a_s)^d$. Equation \eqref{eq:ext-actual-density} yields
\[
 \#\{i\in P:|X_i(\sigma_s)-Lz|\le jM\}
 \le C_d\rho_\alpha(jM)^d
 \le\Delta_\alpha(jM)^d.
\]
For $jM>s$, \eqref{eq:ext-total-restart-pop} gives the same inequality for all sufficiently large $s$, because $s^{3d/4}=o(s^d)$. Thus, on $\cE_\alpha$, the radial population condition \eqref{eq:lc-radial-cap} holds at the restart except with probability bounded by \eqref{eq:ext-density-error} and the total-count error.

This event $A_{z,s}$ belongs to $\cF_{\sigma_s}^{\mathrm{phys}}$. The auxiliary source events have only been used to estimate its probability.

\subsubsection{Distant origins and the external population}\label{subsec:distant-origins}

Let $Q$ be the remaining labels that can still affect infection at or after $\sigma_s$. Every $w\in I_s(z)$ satisfies
\[
 \tau_w+d\xi<\sigma_s
\]
for large $s$. Its ownership window has ended, and its primary ignition, if any, has already happened. No new near-origin raw segment or primary segment can therefore begin after $\sigma_s$. Any near-origin segment alive at $\sigma_s$ belongs to a label in $P$. Consequently a label of $Q$ cannot later acquire a near-origin driver.

It therefore suffices to control travel from distant sources. Define $\mathcal Z_s$ to be the event that no raw packet with index distance
$r=|w-z|_\infty>s^{3/4}$ visits $B(Lz,2M)$, and no corresponding ignition template $Lw+W_w$ visits $B(Lz,2M+2L\sqrt d)$, during any source-relative time
\begin{equation}\label{eq:ext-far-window}
 0\le u\le9s+C_Lr.
\end{equation}
For a raw packet, membership in $\mathcal O_w$ means that its path visits $D_w$ by time $d\xi$. A visit to the target ball as well forces a Brownian oscillation of order $Lr$ by the time in \eqref{eq:ext-far-window}. Campbell and Cauchy--Schwarz bound the expected number of such atoms by
\[
 C_LL^d\exp\{-c_Lr^2/(s+r)\}.
\]
To see why no large initial-position factor is missing, possible initial locations of an atom in $\mathcal O_w$ have volume at most
$C(L+\sup_{u\le d\xi}|W(u)|)^d$. Its second moment is $O(L^{2d})$. Apply Cauchy--Schwarz to this volume and the forced-oscillation event. The enlargement for ignition templates covers every possible ignition point in $B_w$; it is negligible compared with $Lr$. These templates have the same exponential bound without the Poisson factor. Summing over origins gives
\begin{align}
 \Pp(\mathcal Z_s^c)
 &\le C_L\sum_{r>s^{3/4}}r^{d-1}
                 e^{-c_Lr^2/(s+r)}
 \le C_Le^{-c_Ls^{1/2}}.
 \label{eq:ext-far-tail}
\end{align}
For $s^{3/4}<r\le s$, use $r^2/(s+r)\ge cr^2/s$; for $r>s$, use $r^2/(s+r)\ge cr$. Polynomial factors are absorbed by the exponent.

Every epidemiologically live segment of $Q$ after the restart has a distant origin. The Lipschitz coloring bound converts absolute times up to
$\sigma_s+8s=\tau_z+8.5s$ into relative ages covered by \eqref{eq:ext-far-window}. On $\mathcal Z_s$, all these external segments avoid $B(Lz,2M)$ throughout that interval.

This also treats labels still unexposed at the restart. Every block meeting $B(Lz,2M)$ has already been colored before $\sigma_s$, by the Lipschitz bound and $M=O(\sqrt s)$. A label entering the protected ball therefore encounters an active collar before or at entry, and receives an owner by that time. Its owner cannot be a near-origin block, since every such ownership window has ended. Its path is consequently covered by a distant raw packet until its first sewing, and only distant ignition packets can follow. Labels already removed are irrelevant. For the exterior comparison alone, hold the trajectory fixed at its removal position afterwards. This preserves every infectious segment and makes avoidance literal throughout the comparison. The labeled physical input continues according to \cref{sec:sewing}.

\subsubsection{A physical-filtration restart and dyadic summation}

\begin{proposition}[Late-activity window bound]\label{prop:ext-late-window}
For sufficiently large $s$, uniformly in $z$,
\begin{align}
 &\Pp\bigl(\cE_\alpha\cap
 \{\exists t\in[\tau_z+s,\tau_z+2s]:
                  \mathcal A(t)\cap B_z\ne\varnothing\}\bigr)
 \nonumber\\
 &\qquad\le
 C_L\exp\{-s^{c/\log\log(s+e^e)}\}
 +C_Ls^{(d+1)/2}e^{-c\alpha\sqrt s}.
 \label{eq:ext-late-window}
\end{align}
\end{proposition}
\begin{proof}
Work on the probability-one completion event supplied by the subcritical SI envelope and construction in Section~\ref{sec:dynamical-consequences}. The time $\sigma_s$ in \eqref{eq:ext-restart-time} is then a finite physical stopping time. Use the private continuations of the actual driver indices selected in $P$. The elapsed filtration reveals the original paths, clocks and assigned ignition streams only through $\sigma_s$, together with independent auxiliary randomness. Conditional on this past, the selected distinct drivers have independent Brownian and rate-$\alpha$ clock increments. Continue each of them privately even if its physical label subsequently switches. On $A_{z,s}$ apply the deletion clause of \cref{thm:lc-local-clearance}, centered at $Lz$ with $M^2=2s$. The conditional probability of a failed certificate is at most $CM^{d+1}e^{-c_1\alpha M}$. Intersect its success with $\mathcal Z_s$ only after taking this bound.

Indeed $|\tau_w-\tau_z|\le d\xi s^{3/4}$ for every near origin. Thus $\tau_w+d\xi<\sigma_s$ for large $s$: both first-owner assignment and any primary ignition there have already occurred. Every live near segment is represented at restart. A subsequent sewing ends that segment permanently and uses a driver of distant origin. A previously unexposed entrant must meet a colored collar by entry, and likewise receives a distant origin. For a visit in a test window trace its finite genealogy backward, retaining the exterior parent at a boundary crossing. Each segment used there comes within $3M/2+r<2M$ of $Lz$. Its use of a replacement or any other distant driver would contradict $\mathcal Z_s$ in the time range of \eqref{eq:ext-far-window}. The entire suffix therefore uses retained portions of the selected private paths and the same clocks. This verifies the deletion clause without a comparison of SIR infection times under removal of drivers.

The full epidemic then has no active particle in $B(Lz,M)$ during
\[
 [\sigma_s+M^2/4,\ \sigma_s+4M^2]
 =[\tau_z+s,\ \tau_z+8.5s].
\]
For large $s$ this ball contains $B_z$. Combining the sparse-population error, \eqref{eq:ext-far-tail}, and the conditional clearance error proves \eqref{eq:ext-late-window}. The preceding locally finite physical history supplies the finite causal witnesses required by the clearance theorem.
\end{proof}

Finally, cover $[\tau_z+u,\infty)$ by the dyadic intervals
$[\tau_z+2^ku,\tau_z+2^{k+1}u]$, $k\ge0$, and apply
\cref{prop:ext-late-window}. Its right side is smaller than
$C_{\alpha,p}s^{-(p+2)}$ for each fixed $p>0$. Summing the geometric series, and increasing the constant for bounded $u$, proves \eqref{eq:ext-LB} for the last active visit $\Upsilon_z$. Every newly infected label has a strictly positive infectious lifetime almost surely, so $\Lambda_z\le\Upsilon_z$ and the required last-birth estimate follows as well.

\subsection{The active annulus and herd immunity}\label{sec:ext-annulus-conclusion}

A block well inside the proposed inner sphere at time $t$ was colored by
time $\theta t+O(1)$ for some $\theta<1$. If an infectious particle is
there at time $t$, the delay since coloring is therefore of order $t$.
There are only $O(t^d)$ blocks to check, and \eqref{eq:ext-LB} bounds
the joint probability of such a delay and the favorable event by an arbitrarily
high inverse power of $t$. We first make this argument simultaneous over
blocks and times. The outer bound then follows from the cumulative trace.

\begin{lemma}[Sublinear late-activity delays]\label{lem:ext-uniform-lag}
On $\cE_\alpha$, almost surely, for every fixed $R<\infty$,
\begin{equation}\label{eq:ext-uniform-lag}
 \max_{|z|_\infty\le Rt}(\Upsilon_z-\tau_z)_+=o(t).
\end{equation}
\end{lemma}
\begin{proof}
Fix $\epsilon>0$ and choose $p>d$ in \eqref{eq:ext-LB}. For $n=2^k$, a union bound gives
\[
 \Pp\left(\cE_\alpha\cap
 \left\{\max_{|z|_\infty\le Rn}(\Upsilon_z-\tau_z)_+>\epsilon n\right\}\right)
 \le C_{R,p,\epsilon}n^{d-p}.
\]
This is summable over $k$. Interpolate between consecutive dyadic times, then intersect over positive rational $\epsilon$ and integer $R$. This proves \eqref{eq:ext-uniform-lag}.
\end{proof}

\begin{proof}[Proof of \cref{thm:active-annulus}, confinement]
Fix $c<L/(\xi\sqrt d)$ and suppose an active label at a large time $t$ has $|X_i(t)|\le ct$. Choose a block $B_z$ containing $X_i(t)$. Then
\[
 |z|_1\le\frac{\sqrt d}{L}|X_i(t)|+\frac d2,
 \qquad \tau_z\le\xi|z|_1.
\]
The uniform late-activity lemma implies, simultaneously over all such blocks,
\[
 t\le\Upsilon_z\le\tau_z+o(t)
 \le\frac{\xi\sqrt d}{L}ct+o(t).
\]
The coefficient of $t$ on the last line is strictly less than one, a contradiction for all sufficiently large $t$. This proves the inner exclusion simultaneously for all active labels and real times. The outer inclusion follows from the previously proved $H(t)\subset B(0,Ct)$ and $\mathcal A(t)\subset H(t)$. On $\cE_\alpha$ there are infinitely many actual infections, since infinitely many red sources supply distinct infected labels. If the active set were empty at any finite time, no further infection could occur. Hence it is nonempty for every time on this event.

\end{proof}

\begin{lemma}[Deterministic restart and countable selections]\label{B:lem:restart}
At a deterministic physical time $t$, let a finite or countable subset of original labels be $\F_t$-measurable, and let its restart positions be the actual positions at $t$. Conditional on $\F_t$, the future increments and future clocks of the selected labels are independent standard Brownian motions and independent rate-$\alpha$ Poisson processes. The same holds at a finite stopping time for a finite selected tuple; for countably many, the conditional statement is the consistent product law on its finite subtuples. No fresh Poisson law for the selected positions is asserted.
\end{lemma}
\begin{proof}
For deterministic indices and deterministic time this is the independent-increment property, including independence from all other packets' elapsed data. For a random finite tuple, partition by its countably many possible index values. For a stopping time, approximate from above by grid-valued stopping times, first on bounded time intervals. The joint independent increments for a finite vector of Brownian motions and independent Poisson clocks pass to the limit by right continuity; the independent future increment process can equivalently be checked on rational elapsed-time cylinder events, then by a monotone class. The same argument remains valid in the filtration enlarged by the elapsed prefixes of countably many other independent packets and independent initial information. Finite-dimensional product laws determine the conditional law for countably many selected labels. The lemma says nothing about conditioning on later events, such as a successful activation index, a later protection event or survival, and it is not applied with such conditioning.
\end{proof}

\subsubsection{Subcritical permanent susceptibility}\label{subsec:permanent-centre}
Work at unit range in the strictly subcritical regime. Fix $L$ large and $\alpha$ in
\eqref{eq:ext-alpha-scale} before choosing the refuge radius $R$. The argument uses the following results, all proved above for these parameters:
\begin{enumerate}[label=\textup{(P\arabic*)},leftmargin=2.4em,itemsep=0.1em]
\item the first-owner source decomposition and freshness (\cref{thm:source-decomp,lem:freshness});
\item one-block propagation and cohort amplification (\cref{prop:block-propagation,lem:amplified-cohort});
\item the bad-block domination, the SSP embedding and the enclosure estimates (\cref{lem:star-cover,lem:ssp-embedding,prop:ssp-estimates});
\item finite-source depletion and the sparsity of failed sources (\cref{lem:ext-finite-depletion} and \cref{sec:ext-integration});
\item the collar-visitor bound (\cref{lem:local-finite});
\item the subcritical outer envelope and finite-horizon stabilization (\cref{prop:HL-envelope,prop:subcritical-stability}).
\end{enumerate}
The counting argument has two parts. Source packets identify many candidate refuges. At each candidate we must still exclude infection by the particles present at a physical restart.

\subsubsection*{The prepared refuge}
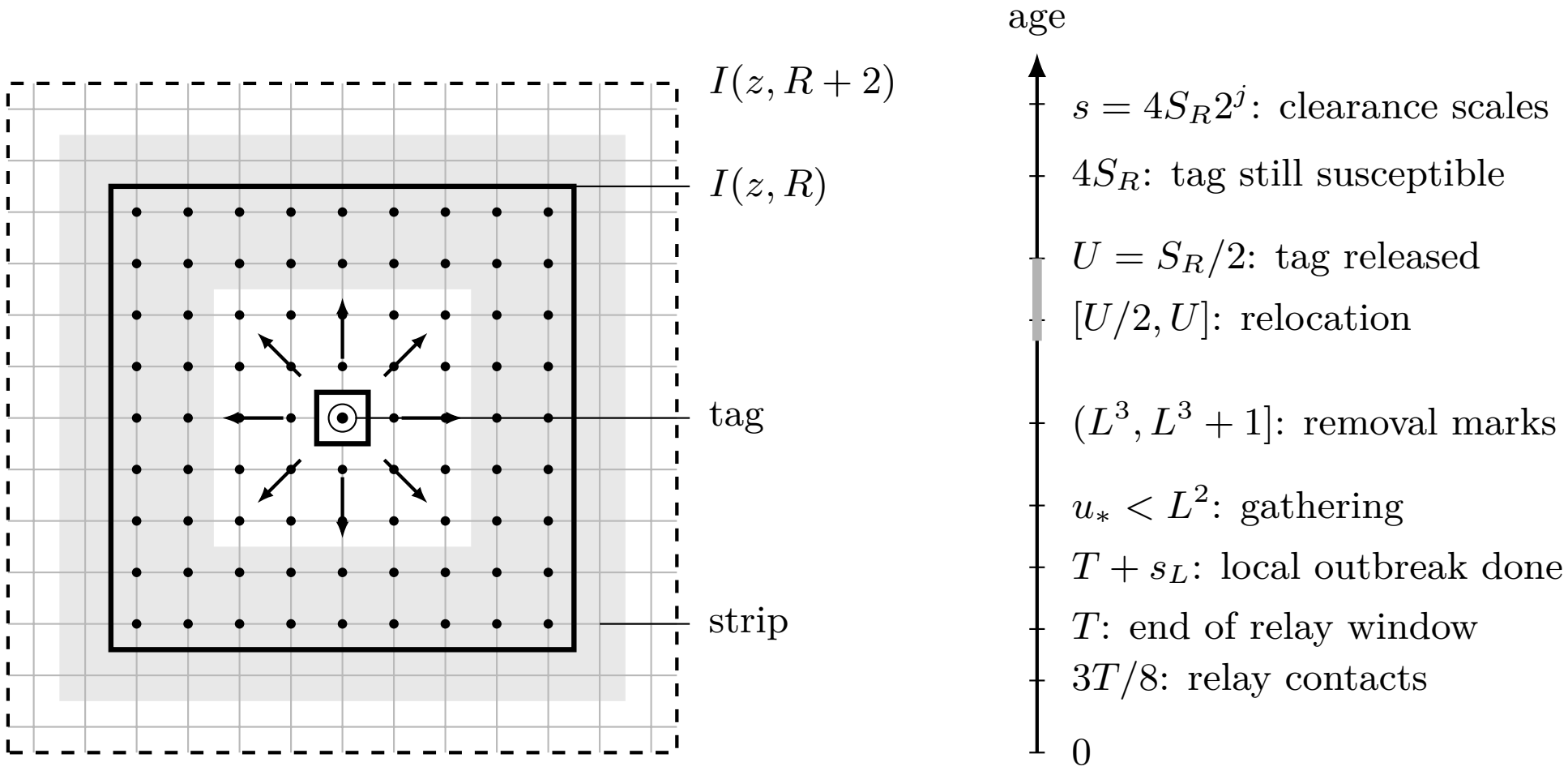
\begin{figure}[htbp]
\centering
\begin{tikzpicture}[x=0.42cm,y=0.42cm,font=\footnotesize]
  \fill[gray!18,even odd rule] (-5.5,-5.5) rectangle (5.5,5.5) (-2.5,-2.5) rectangle (2.5,2.5);
  \draw[gray!55,thin] (-6.5,-6.5) grid[step=1] (6.5,6.5);
  \draw[thick,dashed] (-6.5,-6.5) rectangle (6.5,6.5);
  \draw[very thick] (-4.5,-4.5) rectangle (4.5,4.5);
  \foreach \x in {-4,...,4}{\foreach \y in {-4,...,4}{
     \ifnum\x=0 \ifnum\y=0 \else \fill (\x,\y) circle (1.1pt); \fi \else \fill (\x,\y) circle (1.1pt); \fi}}
  \fill[white] (-0.5,-0.5) rectangle (0.5,0.5);
  \draw[very thick] (-0.5,-0.5) rectangle (0.5,0.5);
  \draw (0,0) circle (3.2pt);
  \fill (0,0) circle (1.3pt);
  \foreach \a in {0,45,...,315}{\draw[-{Latex[length=1.4mm]},thick] (\a:1.15) -- (\a:2.35);}
  \node[anchor=west] at (6.8,4.5) {$I(z,R)$};
  \draw[thin] (6.75,4.5) -- (4.5,4.5);
  \node[anchor=west] at (6.8,6.5) {$I(z,R+2)$};
  \node[anchor=west] at (6.8,-4.0) {strip};
  \draw[thin] (6.75,-4.0) -- (5.0,-4.0);
  \node[anchor=west] at (6.8,0) {tag};
  \draw[thin] (6.75,0) -- (0.25,0);
  \begin{scope}[shift={(13.5,-6.5)}]
    \draw[-{Latex[length=2mm]},thick] (0,0) -- (0,13.6) node[above] {age};
    \foreach \y/\lab in {0/{$0$},1.4/{$3T/8$: relay contacts},2.4/{$T$: end of relay window},3.6/{$T+s_L$: local outbreak done},4.8/{$u_*<L^2$: gathering},6.4/{$(L^3,L^3+1]$: removal marks},8.4/{$[U/2,U]$: relocation},9.6/{$U=S_R/2$: tag released},11.2/{$4S_R$: tag still susceptible},12.6/{$s=4S_R2^j$: clearance scales}}
      {\draw (-0.15,\y) -- (0.15,\y); \node[anchor=west] at (0.35,\y) {\lab};}
    \draw[line width=2.2pt,gray!60] (0,8.0) -- (0,9.6);
  \end{scope}
\end{tikzpicture}
\caption{A refuge, schematically and not to scale. Left: the prepared cube $I(z,R)$ of blocks (here $R=4$), the buffer $I(z,R+2)$ of constrained ignition streams (dashed), and the strip $\{w:R-m\le|w-z|_\infty\le R+m\}$ about its boundary (shaded, here $m=1$), where sites are charged in full. The restricted owner packet of the central block is the tag alone, which stays within $1/32$ of $Lz$ until age $U$; other physical visitors are not excluded, and the central block deliberately fails amplification but may still ignite. Each noncentral site gathers its prescribed particles in a small ball about its block center at age $u_*$; at an actually ignited site the raw labels still present are infected there. Not every prepared site need ignite. Arrows indicate the relocation of noncentral particles away from the tag during $[U/2,U]$. Right: the ages used at a noncentral site and at the center.}
\label{fig:refuge}
\end{figure}

A refuge around a site $z\ne0$ is a finite configuration of the sources in the cube $I(z,R)$ and of the ignition streams in $I(z,R+2)$, described in source-relative time (age); \cref{fig:refuge} shows it schematically.
\begin{enumerate}[label=\textup{(\roman*)},leftmargin=2.2em,itemsep=0.15em]
\item \emph{The center.} The restricted owner packet $\mathcal O_z$ consists of a single principal particle, the tag, which starts within $1/32$ of $Lz$ and moves by at most $1/32$ up to age $U=S_R/2$. This does not exclude other physical visitors to the block $B_z$. A single particle cannot pass the amplified-cohort test, so $z$ deliberately fails amplification and is a seed of the competing growth; the block $B_z$ may nevertheless undergo a physical ignition.
\item \emph{Relays and targets.} Each noncentral site $w\in I(z,R)$ has a bounded prescribed collection of principal particles: for every admissible ignition of $B_w$, outward relays that carry the front across its faces, and inward relays together with targets placed in the seed balls of the mesoscopic boxes of \cref{lem:amplified-cohort}. Whichever ignition occurs, $w$ passes all its tests.
\item \emph{Gathering.} At a fixed age $u_*<L^2$ all prescribed particles of $w$, including the returning outward relays, are brought into the ball of radius $1/16$ about $Lw$. If $w$ is actually ignited, the raw prescribed labels still present there are infected, since this ball has diameter less than one.
\item \emph{Marks.} Noncentral particles have no clock ring through age $L^3$ and exactly one in $(L^3,L^3+1]$, so the driver of each of them that has been infected ends by age $L^3+1$, by switching to an ignition stream or at its prescribed removal mark. The ignition streams of the buffer $I(z,R+2)$ obey a small displacement bound and the same mark pattern.
\item \emph{Relocation.} Through age $U$ the noncentral particles avoid the cube of radius four about $Lz$. During $[U/2,U]$ they are at distance at least $LR/3-1$ from $Lz$; those from sites at index distance at least $R/3$ stay near their own block centers.
\end{enumerate}
The front crosses the refuge through its noncentral sites, although not every prepared site necessarily ignites. An actually ignited noncentral site infects the gathered raw labels still present, whose drivers end, by switching or at their prescribed marks, well before age $U$, while the tag, a seed, stays in its small ball away from all noncentral paths. When the tag is released at age $U$, the particles that could reach it have been removed, have moved far away, or come from outside the cube. Two kinds of exception need separate accounting: a noncentral prepared site may lie in the enclosure of the competing growth or be colored only by forcing, so that its particles need not be infected at gathering; and the sites of a boundary strip of half-width $m$ about the boundary of $I(z,R)$ may interact with the unconstrained exterior. Clearance at the restarts $T_{z,s}$ then protects the tag (\cref{lem:chronological-private-loss,B:thm:subcritical}).

\subsubsection*{Preparing a refuge}
Recall $I(z,h)=\{w:|w-z|_\infty\le h\}$, and write $Q_n=I(0,n)$,
$S_R=R^{4/3}$, $U=S_R/2$ and $m=\lceil R^{1/10}\rceil$. At scales
$s=4S_R\,2^j$, $j\ge0$, put $T_{z,s}=\lceil\tau_z+s/2\rceil$.
The near origins are those within index distance $s^{3/4}$ of $z$ in
maximum norm. We may test all packets in $I(z,\lceil s^{3/4}\rceil)$.
Let $P_{z,s}$ consist of the exposed, unremoved labels with near current
driver origin at $T_{z,s}$. To cover $B(Lz,2s^{3/5})$, take one point in
each intersecting mesh cell of side $\sqrt s/(\sqrt d+1)$, chosen inside
the ball. Two points in one cell are at distance strictly less than $\sqrt s$, so the open balls of this radius cover the target.
Put $\kappa_L=L^{-100d(d+4)}$ as in \eqref{eq:ext-sparse-constants} and
$\Delta=(3\cdot7^d+2)\kappa_L$. For large $L$ this is at most
$c_0\alpha^{d/2}$ in the stated rate window.

\begin{lemma}[Prepared refuges]\label{lem:prepared-refuge-source-loss}
For sufficiently large $R$ there are finite preparations $Y_z$ of common
probability $p_R>0$ and source events $V_z\subseteq Y_z$ such that
$\Pp(Y_z\setminus V_z)\le p_R/32$. Almost surely the frequency of $Y_z$
in $Q_n$ tends to $p_R$ and, eventually,
\[
  \#\{z\in Q_n:Y_z\setminus V_z\}< (p_R/8)|Q_n|.
\]
On $\cE_\alpha$, at each $z\ne0$ passing $V_z$, the distinguished principal
label is susceptible through $\tau_z+4S_R$. Its raw position at age $u\ge4S_R$
is within $u^{11/20}$ of $Lz$. At every scale distant drivers avoid
$B(Lz,4s^{3/5})$ over the physical comparison window, and at each cover center $y$
\begin{equation}\label{B:eq:radial}
 \#\{i\in P_{z,s}: |X_i(T_{z,s})-y|\le k\sqrt s\}
       \le \Delta (k\sqrt s)^d \qquad(k=1,2,\ldots).
\end{equation}
\end{lemma}

\begin{proof}
The proof has six steps, one for each obligation. Step~1 constructs the preparation $Y_z$ and shows that it has a positive probability $p_R$, the same at every site, and a limiting frequency. Step~2 shows that at an ignited noncentral prepared site every raw driver ends by a switch or at its prescribed mark. Step~3 locates, by a comparison with the seed field whose center is forced to be a seed, the prepared sites where this can fail. Step~4 proves the radial bound \eqref{B:eq:radial} at one scale by charging every possible live particle to one of four classes. Step~5 excludes visits from distant drivers and controls the motion of the tag. Step~6 defines $V_z$ and proves the bound on the frequency of $Y_z\setminus V_z$; the permanent protection of the tag is deduced from these properties in \cref{B:thm:subcritical}.

\emph{Step 1: preparation and its probability.} \emph{The tag and the relay contacts.} At $z$ require the restricted packet $\mathcal O_z$ to consist of one principal
atom starting within $1/32$ of $Lz$ and moving at most $1/32$ through $U$.
At each noncentral site $w\in I(z,R)$ prescribe a distinct small initial ball for each relay and target. Use the $1/8$-net separately for each ignition rectangle $U_x$ containing $B_w$. For each net point $v$ prescribe one outward color-1 relay for each required face and one inward color-1 relay for each amplification box $Q_j$. At age $3T/8$ each matched relay passes within $1/32$ of $v$ inside $U_x^\circ$. Require each relevant stream to have Euclidean displacement at most $1/16$ through $L^3+1$. Thus for any represented ignition $x$ the contact distance is at most $1/8+1/16+1/32=7/32<1/4$. The outward relay crosses its prescribed face away from the edges in the required exit interval and ends outside its ignition rectangle at $T$.

An inward relay stays in the \emph{whole} rectangle $U_x^\circ$ on $[0,T]$. It may have to leave $B_w$ to make contact. Recall the mesoscopic scale $R_{\rm box}=L^{1-1/d}$ of \cref{lem:amplified-cohort}. At time $T$ place all inward relays for box $j$ in the open Euclidean ball about $y_j$ of radius $\min(R_{\rm box}/8,1/4)$, inside $Q_j^{\rm seed}$. Place at least $\lceil b_*R_{\rm box}^d\rceil$ color-2 targets in that same ball, prescribing paths in $B_w^\circ$ up to $T$ and uniforms that pass the prefix thinning. The seed-to-target distances at $T$ are strictly below $1/2$. Every eligible color-1 prefix ending in $Q_j^{\rm seed}$ has this landing: the outward relays end outside $B_w$, the other boxes are disjoint, and the preparation excludes additional atoms. Whichever prefix the order selects therefore infects the required cohort at the start of the trial.

\emph{Gathering and marks.} From $T$ through a fixed gathering age $u_*\in(T+s_L,L^2)$ confine each inward relay and target to $B_w^\circ$, with displacement from its time-$T$ position less than $L/8$ throughout the trial. At $u_*$ bring all prescribed paths at $w$, including the returning outward relays, into the ball of radius $1/16$ about $Lw$. For the inward relay matched to the actual ignition, $B_w\subset U_x$. The two successive confinements keep it inside the already colored rectangle from contact through gathering, so it cannot trigger a sewing there. At noncentral sites require no raw mark through $L^3$ and exactly one in $(L^3,L^3+1]$.

\emph{Relocation through $U$.} The noncentral tubes avoid the closed cube of radius four about $Lz$ through $U$.
During $[U/2,U]$ they are at distance at least $LR/3-1$ from its center.
Those starting at index distance at least $R/3$ return within one unit
in maximum norm of their own block center for this final interval. These
requirements are compatible: the face crossings occur away from edges,
the route back can bypass the central refuge in $d\ge2$, and there is time
after the gathering to relocate. In the two-site buffer $I(z,R+2)$
impose the same displacement bound $1/16$ and mark pattern on every ignition stream. Brownian support in the finitely many path tubes,
the independent backward principal condition, and the Poisson probabilities
of the specified multiplicities and no other $\mathcal O_w$ atoms give positive
probability. The number of prescribed atoms per site is bounded by $N_L$
independently of $R$.

Complete $Y_z$ by setting the outgoing enlargement bits of the constrained
regular streams and the residual bits of successful noncentral sites to zero,
as permitted by \cref{lem:star-cover}. These choices have positive conditional
probability. The central singleton fails the cohort test. Thus the only seed
in the prepared cube is its center. Translation of the recipe gives the same
$p_R$ everywhere. Its finite coordinate dependence in the independent source
field gives the asserted preparation frequency, for instance by bounding
the variance of the cube average by $O_R(|Q_n|^{-1})$.

\emph{Step 2: gathering and depletion at noncentral prepared sites.} This step concerns an actually ignited \emph{noncentral} prepared site $w$; the central singleton fails the cohort test and is not ignited in this way. Freshness identifies the principal
labels, and the ignition infects its matching inward relay. This relay can
neither switch nor be removed before gathering. All the raw labels still
present there are then infected, since the gathering ball has diameter less
than one. Each such driver ends by switching or at its prescribed mark.
A used primary stream starts infected. A forcing-only coloring, however,
can leave susceptible raw drivers alive past their marks.

\emph{Step 3: the forced-center enclosure comparison.} To locate all such exceptions, couple the seed enclosure conditional on $Y_z$
to that of the product seed field with the central bit forced to one.
In the star construction the residual enlargement has a fixed Bernoulli law
given the stream background. At unprepared sites the packet and residual
sampling variables retain that conditional law. Restore the fixed zero
outgoing coordinates and residual bits with fresh reference draws, leaving
unconstrained coordinates coupled and forcing the center. Let $\nu$ be the unconditioned Bernoulli-$p_L$ product law and $H=\{z\text{ is a seed}\}$. The restored field has law $\nu(\,\cdot\mid H)$ and contains the prepared seed field. By the surviving-seed estimate in \cref{prop:ssp-estimates}, the probability under $\nu$ that a fixed seed remains unassigned after every step is zero. Intersecting over the lattice gives exhaustion almost surely. Since $\nu(H)=p_L>0$, exhaustion also holds $\nu(\,\cdot\mid H)$-almost surely. The exhausted larger field now gives the inclusion of the two full filled enclosures by \cref{prop:ssp-estimates}.

For each increasing error $F$ of the full enclosure first bound its probability by $q$ under $\nu$, using the component, density or local-approximation estimates there. The coupling bounds the prepared conditional error by $\nu(F\mid H)\le q/p_L$. Only $F$ is transferred: a discrepancy between two scale cutoffs need not be increasing. In particular, the product-law component tail summed over $I(z,R)$, followed by the fixed factor $1/p_L$, tends to zero for the cutoff $m=\lceil R^{1/10}\rceil$. Let $b_L$ be an integer at least two plus the largest index radius of the finite depletion, packet and star tests at the fixed $L$. Choose $R$ large enough that $m>b_L+2$. The geometric boundary strip is
$\{w:R-m\le |w-z|_\infty\le R+m\}$, of half-width $m$ in block units. Its outer half contains the entire fixed dependency buffer: for $|w-z|_\infty>R+m$ the finite packet, depletion and star tests at $w$ use no coordinate of the prepared cube or its two-site stream buffer. The local density test on the full enclosure can still depend on the prepared seeds; it uses the forced-center comparison. We charge this strip in full below. On the complementary component event a prepared site in the enclosure
lies within $m$ of $z$ or the boundary, since each component contains a seed.
On $\cE_\alpha$ every prepared site outside the enclosure is genuinely ignited.

\emph{Step 4: radial accounting at one scale.} We give the radial count explicitly. Work at the common source age $s/2$,
put $a=k\sqrt s\le s$, and test the coordinate cube of radius $2a$ about $y$.
Retain all raw packets at the center and at prepared sites in the enclosure.
For other prepared sites use the gathering conclusion. Outside the preparation,
retain every raw packet failing the depletion or local enclosure-density test.
By \cref{lem:ext-finite-depletion} all other exterior raw segments have ended
by age $L^{d+5}$ on $\cE_\alpha$. Also test every near primary stream for a
mark in $(L^3+1,L^3+1+s/8]$. These increments lie beyond the preparation
clock restrictions. The failure cost is $O(s^{3d/4}e^{-\alpha s/8})$ and a
used near primary has switched or ended by that mark. The coloring-time
skew is $O_L(s^{3/4})$, so both deadlines precede $T_{z,s}$.

There are four charges for raw occurrences, counted with multiplicity.
Let $\Gamma=\{w:|Lw-y|_\infty\le La\}$, so $|\Gamma|\le7^d a^d$.
\begin{enumerate}
\item The prepared contribution is at most $\kappa_L a^d$. Charge all
$O_L((m+1)^d)$ central occurrences wherever they move. For the boundary
sites, test that each path moves by at most $\sqrt s\,s^e$ after $U$
through age $s/2$, with $e=1/(32(d+1))$. The Brownian maximum bound costs
$O_L(R^d e^{-c_ds^{2e}})$ conditional on the prescribed prefixes. A boundary
path reaching the test cube must start at a site with
$|Lw-y|_\infty\le4as^e$. Intersecting this cube with the $2d$ face slabs
of width $2m+1$ gives $O_L((m+1)(as^e)^{d-1})$ occurrences. Dividing
both charges by $a^d$ gives $o(1)$ uniformly for $s\ge4S_R$, since
$m=O(s^{1/10})$ and $a\ge\sqrt s$.
\item In $\Gamma$ beyond the outer edge of the strip, charge the flagged
exterior packets at most $\kappa_L|\Gamma|$. The finite depletion test
there uses unconstrained coordinates. Split its indicators into separated
classes. For the enclosure-density flags apply
\eqref{eq:ext-bad-approx} and the separated-class bound under the product
law, then transfer the event of too many flags by full-enclosure domination.
With the slack in \eqref{eq:ext-sparse-constants} their union occupies at
most $q_L|\Gamma|$ sites except for a stretched-exponential error. Apply the
Poisson estimate \eqref{eq:ext-mass-subset} simultaneously to every subset
of that size, before selecting the flagged sites.
\item Charge the strip in $\Gamma$ by $2\kappa_L|\Gamma|$, allowing all its
packets and one extra occurrence per site. Its fraction is $O_L((m+1)/a)$.
The prescribed counts are bounded by $N_L$, and the unrestricted counts
satisfy the same small-subset Poisson bound. This overcount also retains
every unprepared driver whose source test touches constrained coordinates.
\item Charge unprepared arrivals from outside $\Gamma$ by $\kappa_L a^d$,
regardless of their flags. A visitor from a center at distance $g>La$
must travel at least $g/8$ from its collar to reach the test cube.
The collar-visitor Gaussian bound and summation over shells give mean at
most $C_{d,\lambda}a^d e^{-L^2/(512d)}$, using $s\le a^2$.
For large $L$ this is less than $\kappa_La^d/4$. These unrestricted
exterior packet counts are Poisson on the prepared law. Exponential
Markov bounds their excess by $e^{-c\kappa_La^d}$.
\end{enumerate}
For $a=k\sqrt s\le s$ these four charges sum to at most
\[
 \kappa_La^d+\kappa_L|\Gamma|+2\kappa_L|\Gamma|+\kappa_La^d
 \le (2+3\cdot7^d)\kappa_La^d=\Delta a^d .
\]
For $a>s$ the total near packet count,
including one primary per site, suffices: its unrestricted part has Poisson
mean $O_L(s^{3d/4})$ and its prescribed part is $O_L(s^{3d/4})$.
It is at most $\Delta s^d$ except for an exponentially small error.
Finally test the Brownian modulus on the entire offset interval
$|u-s/2|\le C_L s^{3/4}+1$. The maximum inequality at displacement
$s^{9/20}$ costs a polynomial times $e^{-c_Ls^{3/20}}$ and applies after
all constrained motion prefixes. Together with the bounded ignition offset
this displacement is strictly less than $\sqrt s$ for large $s$.
Consequently every actual position in the \emph{closed} ball of radius $a$
at the rounded time contributes to the $2a$ test cube. The estimates above
run over polynomially many centers and radii. With a fixed $\gamma>0$
small enough the joint mass of $Y_z$ and a one-scale radial test failure
is at most $8p_R\exp\{-s^{\gamma/\log\log s}\}$ for large $R$.

\emph{Step 5: distant-driver avoidance and the motion of the tag.} It remains to charge visits from outside the comparison and motion of the
tag. Up to age $U$ the tag stays in the refuge. At its release, the
$O_L(R)$ skew puts every prepared neighbor beyond its relocation age $U/2$.
After each such path's own time $U$, a displacement of $LR/30$ in the next
$5S_R$ time units costs in total
$O_L(R^d e^{-c_L R^2/S_R})$, including the tag. Prepared primary drivers
remain near their ignition points until they end. Suppose $z\ne0$. If the central block is primary, the live trigger either enters it at its boundary or is infected there within unit contact distance of an already colored block. Indeed, before coloring there was no live label there, and the equal-time queue processes an infectious predecessor before its new recipient can ignite. The trigger is thus at maximum-norm distance at least $L/2-1$ from $Lz$. If the central block is colored secondarily, the primary trigger belongs to another block, outside $B_z^\circ$, at distance at least $L/2$ from $Lz$. This step assigns no new stream in the central block. In both cases the displacement bound $1/16$ keeps the used stream outside the central refuge through its switch or late mark. The initial root stream, when in the prepared buffer, starts at $0$ and obeys the same bound.
For raw packets outside $I(z,R)$ the conditional exterior packet law is unchanged. Sum $C_L h^{d-1}\exp\{-c_Lh^2/(S_R+h)\}$ over $h=|w-z|_\infty>R$ for visits to $B(Lz,LR/4)$ by \eqref{eq:ext-far-window}. For primary streams use this exterior estimate only beyond $I(z,R+2)$. In the two buffer layers the streams have been constrained: a used primary starts infectious, stays near its starting block, and ends by its specified mark or earlier sewing. Their infectious segments end before the central tag leaves its refuge, since $L^3+1+O_L(R)<U$. At scale $s$, the same sum with $s$ in place
of $S_R$ over $h>s^{3/4}$ bounds the probability of a distant visit to
$B(Lz,4s^{3/5})$ by $C_L e^{-c_L\sqrt s}$, allowing every admissible
relative age through the end of the private comparison. The tag's later
motion bound follows from the Brownian maximum inequality on $[s,2s]$,
with errors $C_de^{-c_ds^{1/10}}$. In particular, for large $R$ the early
failure costs at most $p_R(e^{-c_LR^{2/3}}+e^{-c'_L\sqrt{S_R}})$ in joint
mass, and the late tag-motion cost is at most $2p_R/(4S_R)$ after summing
over the dyadic scales. These are tests of source
paths. Their implications for physical visits use ownership and freshness
only after intersecting with $\cE_\alpha$.

\emph{Step 6: the source event $V_z$ and the frequency of failures.} Define $V_z$ by passing the preparation, component, early, motion and all
dyadic radial and distant tests. The conditional component and early costs
tend to zero, as do the dyadic sums just obtained. Choose $R$ so that their
sum is at most $1/32$. To pass from the one-site bound to frequency, truncate
the screen at scale $h$, using scales $s\le h$, sources within $\lceil12h\rceil$, and the
local SSP approximation. A missed failure requires an enclosure discrepancy,
a visit from beyond the truncation, or a failed radial or distant
test beyond scale $h$. The shell and dyadic bounds above and
\cref{prop:ssp-estimates} give $O_b(h^{-b})$ for any fixed $b$ at fixed $R$.
Use the inner spatial approximation of the enclosure and the restricted origin and scale lists. Passing the full tests implies passing these relaxed tests, so the local failure flags have mean at most $p_R/32$. With $h=n^{1/8}$ they are independent beyond $O(h)$ lattice spacings. Their average
has variance $O_R(h^d/|Q_n|)$, summable in $n$ for $d\ge2$.
Chebyshev's inequality at $p_R/8$, a union bound over $Q_n$ for missed
flags with $b>8(d+2)$, and Borel--Cantelli give the claimed eventual bound.
\end{proof}

\subsubsection*{Counting failures at physical restarts}
At $T_{z,s}$ declare a site eligible if $Y_z$ holds and the actual population
satisfies \eqref{B:eq:radial}. Continue the current drivers of $P_{z,s}$
privately from their actual positions. A failure means that the clearance
test of \cref{thm:lc-local-clearance} fails at one or more cover centers. Denote by
$F_{n,j}$ the number of eligible failures in $Q_n$ at $s_j=4S_R\,2^j$, and by
$N_n$ the number of preparations there.

\begin{lemma}[Clearance failures at physical restarts]\label{lem:chronological-private-loss}
Let $C,c$ be the unit-range constants in the failure probability of
\cref{thm:lc-local-clearance} and put
\[
 \epsilon_s=(4(\sqrt d+1)+5)^d C s^{d+2} e^{-c\alpha\sqrt s}.
\]
Almost surely, for all sufficiently large $n$, only finitely many $F_{n,j}$
are nonzero, and
\[
  \sum_{j\ge0} F_{n,j}
     \le (e-1)N_n\sum_{j\ge0}\epsilon_{s_j}+2n\sqrt n .
\]
\end{lemma}

\begin{proof}
Use elapsed physical time. Adjoin the independent filler and randomization
variables to the initial information. Reveal each original raw path and clock,
and each independent absolute-time primary path and clock, only up to the
current time (with the raw backward data available initially). Assign the
increments of an unused primary from its coloring time, including forced
colorings. This gives the prescribed relative-stream law: in a finite coloring
queue the next index and assignment time are determined without its unused
stream. Conditioning on the raw input and the previously assigned streams
identifies the law at each assignment. Finite sublevels and subcritical
completion identify the entire sewn law. For a restart use the elapsed
filtration of this realization.

Coloring is adapted, so $T_{z,s}$ is an integer stopping time. The
first-owner query decides the whole restricted packet, including absence of
other visitors and which filler atoms to use, by $\tau_w+d\xi$: every
candidate has visited its collar by that deadline. The remaining preparation
tests inspect bounded prefixes. Their deadlines over the buffer are at most
$\tau_z+O_L(R+2)+\max(U,d\xi,L^3+1)$, earlier than $T_{z,s}$.
Thus eligibility and the finite tuple of distinct driver indices are known
at restart. The future source tests in $V_z$ and the favorable event play
no role in this decision. Slicing by integer time and the selected tuple
in \cref{B:lem:restart} gives independent Brownian increments and independent
rate-$\alpha$ clocks conditional on the elapsed information. Private paths
remain observable through the deadline even if a physical driver switches.
The mesh uses at most $(4(\sqrt d+1)+5)^d s^{d/10}$ centers. Apply
\cref{thm:lc-local-clearance} with $M=\sqrt s$ and sum its failure probabilities to
obtain $\epsilon_s$.

Partition space by coordinate residues modulo $3\lceil s^{3/4}\rceil+3$
and restart times by residues modulo $\lceil4s\rceil+2$. At one time in
one class the origin sets are disjoint. Conditional on the past the selected
tuples therefore use disjoint independent futures. If $K$ trials are
eligible and $F$ fail, their conditional exponential moment satisfies
\[
 \Ee[e^F\mid\mathcal F_t]\le (1+(e-1)\epsilon_s)^K
       \le \exp((e-1)\epsilon_s K).
\]
All private tests resolve by $t+4s$, before the next batch in this class.
Iterate this bound over the deterministic range of times in $Q_n$, using
$\tau_z\le d\xi n$. In a class, exceeding $(e-1)\epsilon_s$ times its
total eligibility by $n$ costs at most $e^{-n}$.

For fixed $R$ the number of classes at $s_j$ is at most $D^{j+1}$ for
some $D\ge2$. The scales with $D^{j+1}\le n^{1/4}$ have at most
$2\sqrt n$ classes altogether. The probability that any of them exceeds
its allowance is summable in $n$. At the remaining scales the probability
of any eligible failure is at most $|Q_n|\sum_{D^{j+1}> n^{1/4}}\epsilon_{s_j}$.
This too is summable: for each such $j$, $n<D^{4(j+1)}$, while
$\epsilon_{s_j}$ decays exponentially in $2^{j/2}$ up to an exponential
factor in $j$. Apply Borel--Cantelli and sum the class estimates. Each
prepared site contributes at most one eligibility per scale.
\end{proof}

\subsubsection*{Permanent protection and spatial density}
\begin{theorem}[Permanent susceptibility below the threshold]\label{B:thm:subcritical}
Under the source, collar-visitor and bad-block estimates \textup{(P1)--(P5)} listed at the start of Section~\ref{subsec:permanent-centre}, let $\cE_\alpha$ be the favorable SSP event, whose probability tends to one as $L\to\infty$. Then for sufficiently large $L$ in its stipulated rate window and suitably large fixed $R$, the preparation and clearance estimates give, almost surely on $\cE_\alpha$, deterministic $c_\alpha,b_\alpha>0$ such that
\[
 \liminf_{t\to\infty}t^{-d}\#\{j\ne0:b_j=\infty,\ X_j(t)\in B(0,c_\alpha t)\}\ge b_\alpha.
\]
Moreover the same labels satisfy the intrinsic all-core protection event $\Rob_j$ under the subcritical outer-envelope and finite-solver agreement input \textup{(P6)}. The conclusion holds on an original-input event of probability at least $\Pp(\cE_\alpha)$, jointly with the survival and annulus conclusions whenever those conclusions hold on $\cE_\alpha$.
\end{theorem}

The inputs (P1)--(P6) are results proved in the preceding sections for the parameters fixed here. The hypotheses are recorded in the statement to show which of them the proof uses; their verification is not deferred.
\begin{proof}
Choose $R$ large enough for \cref{lem:prepared-refuge-source-loss} and
$(e-1)\sum_j\epsilon_{s_j}\le1/8$. Discard the origin, prepared sites
failing a source test, and all sites with an eligible failure. Eventually
at least
\[
  N_n-(p_R/8)|Q_n|-N_n/8-2n\sqrt n-1
       \ \ge\ (p_R/2)|Q_n|
\]
sites remain in $Q_n$, since $N_n/|Q_n|\to p_R$ and $d\ge2$.

On $\cE_\alpha$ each remaining site is eligible at every scale. Fix one
scale and a cover center. All near sites have colored and passed the
first-owner deadline before $T_{z,s}$. Consequently a near segment present
later in the window already belongs to a selected driver, until its next
switch. A later assignment has distant origin. Any previously unexposed
particle entering the comparison ball meets a colored collar by entry
and also cannot acquire a near origin. The distant test excludes these
segments from the larger ball, which contains every $B(y,2\sqrt s)$.
Thus the genuine finite ancestry suffix of a putative infectious visit
uses retained portions of the private paths with their own clocks.
At switches the old segments are permanently truncated.
The deletion-compatible conclusion of \cref{thm:lc-local-clearance} excludes the
visit, including an equal-time birth. The whole closed interval
$[\tau_z+s,\tau_z+2s]$ lies in
$[T_{z,s}+s/4,T_{z,s}+4s]$.

The tag is susceptible through age $4S_R$. A later first infection would
occur on its raw path at age $u\in[s,2s]$, within
$(2s)^{11/20}<2s^{3/5}$ of $Lz$. The clearance just proved covers both
endpoints of every such interval, hence the tag remains susceptible
forever. Distinct retained sites have distinct original labels by first
ownership.

Let $a_0>0$ be the inner annulus speed and take
$\beta=\min\{a_0/(4L\sqrt d),1/(4d\xi)\}$. For
$z\in Q_{\lfloor\beta t\rfloor}$, $|Lz|\le a_0t/4$ and
$\tau_z\le t/4$. At all sufficiently large real $t$ the tag is therefore
in the \emph{open} ball $B(0,a_0t)$, since its displacement is at most
$t^{11/20}$. As $|Q_{\lfloor\beta t\rfloor}|/t^d\to(2\beta)^d$,
one may take $b_\alpha=p_R(2\beta)^d/4$ at unit range. At each integer
horizon the range-enlarged no-removal trace has finitely many visitors.
Include them, the root and the tag in the finite support of
\cref{prop:subcritical-stability}. Every containing solver agrees on the
tag up to that horizon. Taking all integer horizons gives $\Rob_j$ for
the same protected labels.

Finally the measurable original-input event of survival, annulus and robust
density has a pullback containing $\cE_\alpha$ up to the null counting and
construction exceptions. Measurability uses the complete subcritical
history, continuous paths and countably many finite cores and integer
horizons. Equality of the joint labeled laws under sewing
(\cref{prop:sewing} and the completion argument in the proof of
\cref{thm:growth}) gives original probability at least $\Pp(\cE_\alpha)$.
\end{proof}

\begin{proof}[Conclusion of \cref{thm:active-annulus}]
The inputs of \cref{B:thm:subcritical} are: (P1) \cref{thm:source-decomp} and \cref{lem:freshness}; (P2) \cref{prop:block-propagation} and \cref{lem:amplified-cohort}; (P3) \cref{lem:star-cover}, \cref{lem:ssp-embedding} and \cref{prop:ssp-estimates}; (P4) \cref{lem:ext-finite-depletion} and \cref{sec:ext-integration}; (P5) \cref{lem:local-finite}; (P6) \cref{prop:HL-envelope} and \cref{prop:subcritical-stability}. All are established for the present parameters, so \cref{B:thm:subcritical} applies on $\cE_\alpha$. The favorable event and confinement argument of \cref{thm:ext-main,lem:ext-uniform-lag} yield the active annulus at unit range. The subcritical protection argument gives permanent susceptibility on the same favorable event. Choose its density-ball coefficient no larger than the inner exclusion speed and reduce it if necessary in the moving-ball count. Brownian scaling \eqref{eq:scaling} gives speeds divided by $r$ and a density lower bound multiplied by $r^{-2d}$. For sufficiently small $\alpha r^2$, choose $L=\lceil(\alpha r^2)^{-1/(d+4)}\rceil$ in \eqref{eq:ext-alpha-scale}. The favorable event probability tends to one uniformly in that rate window. Projection from the source extension is by the original labeled law of the sewing construction. This gives a single original-input event for all three claims.
\end{proof}

\subsection{Geometry of the cumulative physical trace}\label{sec:trace-geometry}
\label{sec:ext-shape}
Behind the active front, particles that escape infection forever can
occupy places visited earlier by infectious particles. How close has
infection come to each point of the interior by time $t$?
\Cref{thm:growth} puts a linearly growing ball inside the filled block
trace, but filling can include finite holes whose blocks infection never
visited. To bound the distance to an actual visit, recall that $H(t)$
is the closure of the positions visited by infectious particles through
time $t$. Write
\[
 C(t)=\{z:\tau_z\le t\},\qquad
 \mathcal C(t)=\bigcup_{z\in C(t)}B_z
\]
for the colored sites and their blocks, including those colored by
forcing. We bound the distance from every point of $\mathcal C(t)$ to
an infectious visit by time $t$.

\begin{proposition}[Physical trace and colored region]\label{prop:ext-trace-color}
On $\cE_\alpha$, almost surely,
\begin{equation}\label{eq:ext-trace-color}
 d_{\rm H}(H(t),\mathcal C(t))
 \le\exp\{C\log\log t\,\log\log\log t\}=t^{o(1)}
\end{equation}
for all sufficiently large $t$. Consequently, for every fixed $0<c<L/(\xi\sqrt d)$,
\begin{equation}\label{eq:ext-unfilled-density}
 \sup_{|x|\le ct}\dist(x,H(t))\le t^{o(1)}
 \qquad\hbox{eventually}.
\end{equation}
This concerns the actual unfilled physical trace.
\end{proposition}
\begin{proof}
Every infectious visit through time $t$ lies in a block colored by $t$.
The colored blocks form a locally finite family of closed sets, so their
union also contains the closure $H(t)$.

To bound the distance in the other direction, first locate the blocks
for which we need a bound. From a forcing-only site, trace the forcing
steps back to an actual ignition. Each step costs $\xi$ units of time
and moves one block, so at most $t/\xi$ steps are possible. The ignition
point lies within $O(L)$ of its block center. The physical outer envelope
therefore gives, eventually,
\[
 \{Lz:z\in C(t)\}\subset B(0,A_0+Wt),
 \qquad W=V+L/\xi+1,
\]
with $A_0<\infty$ random and $V$ the physical outer speed.

Within this linear envelope we now find a nearby infectious visit for
each colored site. A red site has its own ignition witness. For a blue
site $z$, let $Q$ be its component of the exceptional set $\mathcal D$
and follow a causal predecessor path from the root to $z$. All sites on
the path were colored by $t$. If the path stays in $Q$, the root supplies
the visit. Otherwise consider the site just before the last entry into
$Q$. It is adjacent to $Q$ and lies outside $\mathcal D$, since an
adjacent site in $\mathcal D$ belongs to the same component. This site
is red, so its ignition supplies a visit by $t$ within
$L(1+\diam_1 Q)+O(L)$ of $Lz$. By \cref{prop:ssp-estimates}, every
exceptional component meeting the linear envelope has subpolynomial
diameter, with the bound in \eqref{eq:ext-SC}. Allowing $O(L)$ from
each center to the points of its block and enlarging $C$ gives
\eqref{eq:ext-trace-color}.

Finally, fix $c<L/(\xi\sqrt d)$. For $|x|\le ct$, choose a block
$B_z$ containing $x$. Then $\xi|z|_1\le (\xi\sqrt d/L)ct+\xi d/2<t$
for all sufficiently large $t$, uniformly in $x$. Forcing thus ensures
that $B_z$ is colored by $t$. Applying the comparison to $x\in\mathcal C(t)$
gives \eqref{eq:ext-unfilled-density}.
\end{proof}

\section{Depletion through a reservoir above the threshold}\label{sec:super-result}

We prove the supercritical branch of \cref{thm:noncritical-herd}. Unlike the subcritical argument, which produces depletion behind an advancing infection front, the proof here exploits the existence of an infinite geometric component. The strict inequality $\lambda>\lc(d,r)$ allows us to choose an intermediate intensity $\lambda_0$ satisfying
$$
\lc(d,r)<\lambda_0<\lambda.
$$
For sufficiently small removal rates, we can therefore retain a supercritical reservoir of particles having no removal marks over a suitable initial interval. Once the reservoir's infinite component is activated, finite contact paths provide certificates of infection and subsequent removal for individual particles. The objective is to establish sufficient sparsity of the remaining population to apply the clearance estimate of \cref{thm:lc-local-clearance}, without requiring either a traveling infection wave or a globally defined infinite-volume epidemic.

In the language of \cref{sec:strategy}, \emph{depletion} here comes from activation: the root meets the infinite cluster of a mark-free reservoir, the whole cluster is infected at once and stays infectious through time $A$, and particles that meet a nearby member of the cluster and have a later mark are certified to be removed by time $T$ (\cref{A:sec:geometry,A:sec:activate}). The uncertified population has small mass (\cref{A:sec:mass}). \emph{Shelter} is provided by a tag, prepared at a candidate activation time $k$ as the only particle in a large cube around a fixed center $x_z$, whose path stays within distance $r/10$ of $x_z$ throughout $[0,T+S_R]$; with high conditional probability no other path enters $B(x_z,2r)$ during that window (\cref{A:sec:preparation}). After an independent refill near the tag, the uncertified population satisfies the radial cap, and \emph{clearance} protects the tag from time $T$ on (\cref{A:sec:finish}).

Each removal certificate is a finite chain of contacts. Protection of the tag through a finite horizon $U$, however, uses more than one chain: it holds in every finite core containing a finite set $F_U$, the union of the removal witnesses of the finitely many certified particles that visit the comparison regions $B(x_z,4s^{3/5})$ during the windows $[T,T+4s]$, at the scales $s$ whose late windows cover $[T+S_R,U]$, together with the root and the tag, and it uses the clearance certificates of the private paths of the residual population (\cref{A:prop:escape}). These windows may extend beyond $U$, through $T+4s$. The set $F_U$ depends on $U$.

Two kinds of complete history on the original paths and clocks appear. A \emph{complete compatible history}, also called a \emph{complete contact-compatible chronological history}, is a complete history that is contact-complete: contact with a live parent at time $u$ forces the recipient's birth time to be at most $u$. This is all that the activation and removal statements \cref{A:lem:activate,A:lem:removed} use. A \emph{causal history} (\cref{subsec:solutions}) is a complete compatible history that also has exact finite ancestry: every finite birth is reached by a finite transmission chain from the root, consisting of waits in infectious intervals and contacts of infectious labels at nondecreasing times, ending at the newborn at its birth time. Intermediate labels in such a chain may have been infected earlier. Exact finite ancestry is needed for the protection of the designated tags in every causal history, in \cref{A:prop:escape} and in \cref{thm:noncritical-herd}.

\subsection{Supercritical reservoir geometry}\label{A:sec:geometry}
Fix an intermediate intensity \(\lambda_0\) as above. At a deterministic time the reservoir positions have the homogeneous Poisson law of intensity $\lambda_0$. We use the following input.

\emph{Penrose finite-box input.} Let $d\ge2$ and $v>\lc(d,1)$. For a Poisson process of intensity $v$ restricted to the cube $[-u/2,u/2]^d$, with edges between points at distance at most one, the probability that some component crosses the cube and every other component has Euclidean diameter at most $u/9$ tends to one as $u\to\infty$. Here a component crosses the cube if for each coordinate it has a vertex within $1/2$ of each of the two opposite faces, and the diameter is the greatest Euclidean distance between its vertices.

This is the specialization $\varphi_u=u/9$ of Penrose~\cite[Proposition~10.13]{Penrose}. It is the explicit premise of the formal verification of the supercritical branch (Appendix~\ref{app:correspondence}).

For physical side $s$ and connection radius $r$, mapping $x\mapsto x/r$ gives side $u=s/r$, intensity $v=\lambda_0r^d$ and unit connection radius. Scaling back gives face tolerance $r/2$ and diameter cutoff $s/9$. Translation permits any fixed cube center. We use this limit only to choose one sufficiently large block size.

\subsubsection{Finite-range good blocks and connected representatives}
For a fixed large coarse side $a$ define
\[
 C_z=az+[-a/2,a/2)^d,\quad Q_z=az+[-3a/2,3a/2]^d,\qquad z\in\Z^d.
\]
All deterministic grid boundaries can be ignored on a probability-one event. A site $z$ is good if the reservoir graph induced on $C_z$ has a component crossing $C_z$, and the graph induced on $Q_z$ has exactly one component of Euclidean diameter greater than $a/3$. A crossing has diameter at least $a-r$, which is greater than $a/3$ when $a$ is large. Choose the crossing component of $C_z$ deterministically by, for example, lexicographic order of its points if needed, and one representative $j(z)$ in that component by the same order. The choice uses only positions. The uniqueness condition in $Q_z$ is high-probability by the quoted theorem with $s=3a$ and $\varphi_s=a/3$, and the crossing condition in $C_z$ is high-probability by the same result. Thus, if $q(a)=\Pp(z\text{ bad})$, then $q(a)\to0$.

For nearest-neighbor good $z,w$, the two crossing components in $C_z,C_w$ are contained in $Q_z$ and each has diameter greater than $a/3$. They must be contained in the unique large component there. Thus $j(z)$ and $j(w)$ are joined by a finite reservoir chain inside $Q_z$. The good-field dependence range in index space is at most a fixed constant independent of $a$; disjoint $Q_z$'s use independent Poisson restrictions. For example the $4^d$ congruence classes modulo $4$ in all coordinates give independent tests in each class. If $A$ is a deterministic finite set of sites,
\begin{equation}\label{A:eq:badall}
 \Pp(A\text{ all bad})\le q(a)^{|A|/4^d}.
\end{equation}
Indeed one class contains at least $|A|/4^d$ of the sites and the event forces every one of those independent tests to fail. We now fix $a$ large so that $q=q(a)$ is sufficiently small for all the estimates below; $a$ depends on $d,r,\lambda_0$ but not on $\alpha$.

\subsubsection{A conservative safe set, and its localization}\label{A:subsec:safe}
Use star adjacency ($\ell^\infty$ distance one) for bad sites and nearest-neighbor adjacency for good sites. A rooted star-connected animal of size $j$ has at most $D_d^j$ possibilities: encode a spanning tree by a depth-first walk of length $2(j-1)$ on the bounded-degree star graph. For finite $A$ let $\operatorname{box}(A)$ be its coordinate bounding box in $\Z^d$. A star-connected $j$-site animal has diameter at most $j-1$ in $\ell^\infty$. Choose $a$ above so that $\chi=D_d q^{4^{-d}}$ is very small. By \eqref{A:eq:badall},
\begin{align}
 \Pp(z\text{ belongs to a bad star-component of size}\ge m)
 &\le C\chi^m,\label{A:eq:badcomp}\\
 \Pp(\exists\text{ bad animal }A:\ |A|>m,\ z\in\operatorname{box}(A))
 &\le\sum_{j>m}C(j+1)^d\chi^j\le Ce^{-cm}.\label{A:eq:bboxerror}
\end{align}
For the first bound an infinite component or a component of size at least $m$ contains a rooted connected subset of size exactly $m$. For the second, the anchor of a $j$-site animal whose box contains $z$ lies within index distance $j$ of $z$. All bad components are finite almost surely by \eqref{A:eq:badcomp} and countable union.

Define the (conservative) exceptional set and safe set by
\[
 \mathfrak X=\bigcup_{A\text{ finite, star-connected, all bad}}\operatorname{box}(A),\qquad
 \mathfrak S=\Z^d\setminus\mathfrak X.
\]
Every $z\in\mathfrak S$ is good, since a bad singleton is an allowed animal. Moreover it belongs to an infinite nearest-neighbor good component. Indeed a finite good component's external vacant boundary is star-connected, consists of bad sites, and encloses the component in its coordinate bounding box. For the external-boundary connectivity used here see Tim\'ar \cite{Timar}. Here the boundary means the neighbor sites in the infinite complementary component, not the union of all boundaries of internal holes. The bounding-box inclusion also follows by taking from each extreme coordinate site a ray directly outward. Thus a site of a finite good component is in $\mathfrak X$, contradiction. Each safe representative $j(z)$ therefore belongs to an infinite geometric component of the reservoir by the finite-chain connection property. By ordinary uniqueness of the infinite Gilbert component \cite{MeesterRoy}, these representatives are in the reservoir's unique infinite component, denoted $I$ (as a set of labels).

Let $\mathfrak X^{[m]}$ be the union restricted to animals of size at most $m$, and $\mathfrak S^{[m]}=(\mathfrak X^{[m]})^c$. These are determined at a site by reservoir points in a box of index radius $O(m+1)$. Also $\mathfrak S\subset\mathfrak S^{[m]}$, and the discrepancy bound \eqref{A:eq:bboxerror} holds. Each member of $\mathfrak S^{[m]}$ is still good for $m\ge1$, so its representative is defined. Finally choose $q(a)$ so small that
\begin{equation}\label{A:eq:meanbad}
 \Pp(z\in\mathfrak X)\le\sum_{j\ge1}C(j+1)^d\chi^j<1/16.
\end{equation}
All constants in this section remain fixed as later scales tend to infinity.

\begin{lemma}[Abundance of safe representatives]\label{A:lem:dense}
There exist $c,C,\gamma>0$ such that for all large $\ell$ and every deterministic $x\in\R^d$, with probability at least $1-Ce^{-c\ell^\gamma}$, every ball $B(y,C\sqrt\ell)$ with $|y-x|\le\ell$ contains at least $c\ell^{d/2}$ distinct safe representatives. The bound is uniform in $x$.
\end{lemma}
\begin{proof}
Set $m=\lceil\ell^{1/10}\rceil$. The truncated exceptional indicators have mean at most $1/16$ and dependence radius $O(m+1)$. On every deterministic index cube of side comparable with $\sqrt\ell/a$, split its sites into congruence classes spaced more than that radius apart. There are $O(m^d)$ classes, each of size at least $c_a\ell^{d/2}/m^d$ for sufficiently large $\ell$. If the total fraction of exceptional sites exceeds $1/2$, one class has exceptional fraction greater than $1/2$. Hoeffding and a union bound give probability at most
\[
 Cm^d\exp(-c_a\ell^{d/2}/m^d).
\]
Use a deterministic mesh of cubes of side comparable with $\sqrt\ell$ in an $O(\ell)$-enlargement of $x$; a ball with a sufficiently large constant $C$ contains a whole mesh cube, including its constituent coarse cells. There are polynomially many cubes and relevant sites. By \eqref{A:eq:bboxerror} the probability of any localization discrepancy there is at most $C_a(1+\ell)^d e^{-cm}$. Both error bounds, including polynomial factors, are bounded by $Ce^{-c\ell^{1/20}}$ for large $\ell$. Each safe coarse cell contributes its own distinct representative inside the cell. This proves the lemma with, for instance, $\gamma=1/20$ after adjusting constants.
\end{proof}

\subsubsection{Stability under deletion or insertion in a cube}\label{A:subsec:stability}
We prove a deterministic safe-site comparison with a quantitative exceptional probability. For a lattice cube $J$ let $J^{+m}$ denote its index $m$-neighborhood in $\ell^\infty$.
Poisson insertion and deletion tolerance give absolute continuity for randomized finite modifications~\cite[Theorems~1--2]{HolroydSoo2013}. For static stabilization with a fixed supercritical background compare~\cite{LastPenroseZuyev2017,LastPenroseZuyev2024,LPZv3}. Our comparison follows the designated representatives through the replacement.

\begin{lemma}[Stability of safe representatives]\label{A:lem:stability}
Suppose a modification of the reference reservoir can change the good tests only in a deterministic index cube $J$ of radius $R+C_0$, leaving every chosen representative outside $J$ unchanged when its good test is unchanged. Force all sites of $J$ to be bad for the comparison. With probability at least
\begin{equation}\label{A:eq:stabilityerr}
 1-C(R+C_0+2)^d e^{-cm},
\end{equation}
all originally safe sites outside $J^{+(m+1)}$ are still safe in this forced-bad field, hence still safe in the actual modified field. Their representatives belong to an infinite component of the modified reservoir. This conclusion holds simultaneously for all modifications affecting tests only in $J$. In particular, deleting all reference particles in $\bigcup_{|w-z|_\infty\le R}C_w$, and adding an arbitrary single particle there, have this property with $C_0=2$.
\end{lemma}
\begin{proof}
By \eqref{A:eq:badcomp} and union bound over the star-neighborhood $J^{+1}$, except with the displayed probability, each original bad component meeting $J$ or star-adjacent to it has size at most $m$. In the forced-bad configuration, the new merged bad component consists of $J$ and precisely the old bad components meeting or star-adjacent to $J$; distinct old components cannot be star-adjacent to each other. Its bounding box is inside $J^{+(m+1)}$, and all other bad components are unchanged. Every bad component is still finite. Since the exceptional set equals the union of bounding boxes of actual bad components (each animal lies in a component, and each finite component is itself an animal), the exceptional set can increase only in $J^{+(m+1)}$. The actual modified bad set is a subset of the forced-bad set, whether or not the local good tests are monotone under insertion/deletion of particles. The bounding-box union is monotone in bad sites, so the asserted safe sites persist. Outside $J$ their local representative rule is unchanged. Apply the deterministic connected-representative argument to the modified good field. For the stated particle modification, only tests using a $Q_w$ meeting the preparation cube can change, which are all inside the index radius $R+2$. This proves the claim. It does not assert that every vertex of the original infinite geometric component retains infinite membership.
\end{proof}

This conservative choice is what permits a proof at any strictly supercritical intensity. Taking $m=\lceil R^{1/10}\rceil$ makes \eqref{A:eq:stabilityerr} tend to zero and produces a strip of width $O(aR^{1/10})=o(R^{2/3})$ at fixed $a$. The proof also applies to Palm insertion of a single reservoir particle, with $J$ of bounded radius and any growing $m$. Both uses are important: the chosen safe representatives are not necessarily monotone under insertion, even though geometric infinite-component membership is.

\subsection{Activation and finite-core removal certificates}\label{A:sec:activate}
We now attach the original paths and clocks. Fix a small positive $\alpha<1$, set
\begin{equation}\label{A:eq:scales}
 k_{\max}=\lfloor\alpha^{-1/4}\rfloor,\quad \ell=\alpha^{-1/2},\quad A=k_{\max}+\ell,
 \qquad T=A+P\alpha^{-1}\log(1/\alpha),\quad P=100(d+1).
\end{equation}
Attach independent uniform $[0,1]$ marks $U_i$ to the ambient packets, independently of the original epidemic. Retain a label in the reservoir exactly when $Q_i((0,A])=0$ and
\[
 U_i\le \frac{\lambda_0}{\lambda}e^{\alpha A}.
\]
The displayed threshold is less than one for all sufficiently small $\alpha$, because $\alpha A\to0$ and $\lambda_0<\lambda$. Poisson thinning selects a population of intensity $\lambda_0$, independently of its Brownian paths. In particular the reservoir snapshot at each deterministic time is the supercritical Gilbert input of Section~\ref{A:sec:geometry}. The membership test depends on clock prefixes, but not on Brownian increments. Let $I_k$ denote the unique infinite geometric component of the reservoir at integer time $k$, $0\le k\le k_{\max}$. All such components exist and are unique on a probability-one event (a finite set of deterministic times for fixed $\alpha$). Any safe representative constructed at $k$ belongs to $I_k$.

We also use an encounter estimate for a mobile Poisson population.

\emph{Encounter input.} Let $d\ge2$, $r>0$ and $v>\lc(d,r)$. Let a Poisson process of intensity $v$ in $\R^d$ move by independent standard Brownian motions, let an additional particle start at the origin and move by an independent standard Brownian motion, and let $I_k$ be the infinite component of the Gilbert graph of radius $r$ on the positions at time $k$. Then the probability that at every integer time $k=0,1,\ldots,t$ the additional particle is at distance more than $r$ from every point of $I_k$ tends to zero as $t\to\infty$.

Peres, Sinclair, Sousi and Stauffer~\cite[Theorem~1.6]{PeresSinclairSousiStauffer} bound the tail of the continuous-time percolation time, the first time the additional particle is within distance $r$ of the infinite component. Their proof (Section~4 there, beginning on p.~290) bounds it by the probability of the intersection over integer times of the events that the particle is not within distance $r$ of the infinite component, and shows that this probability tends to zero; this is the encounter input, at the physical radius $r$ and with standard Brownian motions. In discrete time the same estimate is~\cite[Theorem~1.2 and \S4]{SinclairStaufferMobile}, for nodes observed at integer times, with connection radius normalized by $|B(0,r)|=1$ and one-step covariance a multiple of the identity.
\begin{lemma}[Activation]\label{A:lem:activate}
With probability tending to one as $\alpha\downarrow0$, the root has no mark in $(0,k_{\max}]$, and for some integer $k\in[0,k_{\max}]$ its position is within distance $r$ of a particle of $I_k$. On that event each donor of $I_k$ is infected by time $k$ and stays infectious through $A$ in every finite core containing a suitable finite witness chain (depending on the donor). The same holds in a complete contact-compatible chronological history. In particular, activation implies $N_\alpha=\infty$.
\end{lemma}
\begin{proof}
Let $F_k$ be the event that a reservoir particle in $I_k$ is within distance $r$ of the root at time $k$. Equivalently, the root added to the snapshot graph belongs to its infinite component: the root has finitely many neighbors, so an infinite component containing it must meet $I_k$. The thinning above leaves independent standard Brownian paths at intensity $\lambda_0$, independent of the moving root. The encounter parameters $d,r,\lambda_0$ are fixed independently of $\alpha$; the estimate may depend on the margin above criticality. Since $k_{\max}\to\infty$ as $\alpha\downarrow0$, the encounter input, applied to the reservoir and the root, gives
\[
 \Pp\Bigl(\bigcap_{k=0}^{k_{\max}}F_k^c\Bigr)=o(1)\qquad(\alpha\downarrow0).
\]
To use instead the normalization of Sinclair and Stauffer, multiply all positions by $c=r_{\rm unit}/r$, where $|B(0,r_{\rm unit})|=1$. The new intensity $\lambda_0 c^{-d}$ is strictly above the threshold for radius $r_{\rm unit}$, the root and reservoir particles all have one-step covariance $c^2 I_d$, and the integer observation times are preserved. The probability of a root mark in $(0,k_{\max}]$ is $1-e^{-\alpha k_{\max}}=o(1)$. A union bound gives the encounter while the root is infectious.

At such $k$, concatenate the root's contact edge with a finite graph path to any specified donor of $I_k$. In any finite core containing the chain, the root is still infectious at $k$. Each reservoir label is mark-free through $A$. Inducting along the finite chain at time $k$, each member is either already infected and still infectious, or infected at this time. It remains infectious through $A$. This argument is also valid in a complete contact-compatible history. To see that activation implies infection-count survival, suppose instead $N_\alpha<\infty$. \Cref{lem:stopped-records}(b) then supplies a finite physical realization complete against the entire original population. The same argument applied to each finite chain would infect every member of $I_k$ in that realization, a contradiction. No all-time construction is needed for this conclusion.
\end{proof}

Let $B_\alpha=4\ell$. Define $P_k$ to be the actual \emph{uncertified} ambient population at candidate time $k$; a label is excluded from $P_k$ when it passes both of these packet tests:
\begin{enumerate}[label=(\roman*)]
\item it belongs to $I_k$, or during $[k,k+\ell]$ it contacts a donor of $I_k$ whose position at $k$ is within $B_\alpha$ of the target's position at $k$;
\item it has a mark in $(A,T]$.
\end{enumerate}
The first alternative in (i) permits the label itself to be a donor. These are tests on raw packets, with no epidemic-history input. They are measurable from the entire population's paths and clocks through deterministic time $T$, including reservoir uniforms: geometric infinite-component membership is a countable connectivity test, and the finite search for contacts uses continuous paths on a compact interval.

\begin{lemma}[Finite witnesses for certified removals]\label{A:lem:removed}
On activation at $k$, every label not in $P_k$ has a finite set of original labels containing it and the root such that every finite core containing this set has removed that label by time $T$. In a complete compatible history each such label is likewise removed by $T$.
\end{lemma}
\begin{proof}
In the first alternative use the chain from Lemma~\ref{A:lem:activate}. In the second use a chain to one witnessing donor and the certified contact with the target. The donor remains infectious at that contact since $k+\ell\le A$. The target is susceptible then and becomes infected, or has already been infected; in either case its birth is at most $A$. Its mark in $(A,T]$ ensures removal by $T$. Only the chain and target are needed. Competing infections cannot invalidate these implications, including if they have already removed the target.
\end{proof}

\subsection{Homogeneous residual mass with local dependence}\label{A:sec:mass}
We use a conservative \emph{reference} certification, defined with the safe representatives of Section~\ref{A:sec:geometry}, rather than with all of $I_k$. Let $\overline P_k$ be the set failing either the late mark test (ii) or the following earlier test: it is a safe representative itself, or it contacts a safe representative within the same time interval and initial search radius $B_\alpha$. In a homogeneous configuration the actual residual satisfies $P_k\subset\overline P_k$. The distinction is necessary after the preparation: we will not need stability of every infinite-component vertex, and we can localize the more conservative reference test explicitly.

\begin{lemma}[Palm residual probability]\label{A:lem:palm}
Under the ambient Palm law at any deterministic location at time $k$, the probability that the inserted label belongs to $\overline P_k$ is at most
\begin{equation}\label{A:eq:palm}
 \varepsilon_\alpha=Ce^{-c\ell^{\gamma}}+\alpha^P=O(\alpha^P),
\end{equation}
where $\gamma>0$ and the constants may depend on $d,r,\lambda,\lambda_0,a$ but not on $\alpha,k$ or the inserted location. In particular the bound is uniform in the coarse-cell phase of that location.
\end{lemma}
\begin{proof}
An inserted label may itself qualify for the reservoir, and the good-block test is not monotone in adding particles. We therefore first remove the inserted label. The remaining reservoir is a homogeneous Poisson process of intensity $\lambda_0$. The good tests that insertion could modify are contained in an index cube $J$ of fixed radius, uniformly in the insertion point $x$. Put $m=\lceil\ell^{1/10}\rceil$. Apply Lemma~\ref{A:lem:stability} to this fixed-radius $J$: outside $J^{+(m+1)}$, all originally safe representatives are unchanged and remain safe after any insertion, with failure at most $Ce^{-cm}$. Also apply Lemma~\ref{A:lem:dense} to the reservoir without the inserted label. In every diffusive ball centered within $\ell$ of $x$ there are at least $c\ell^{d/2}$ distinct safe representatives, except with probability $Ce^{-c\ell^\gamma}$. Discarding the $O(m^d)$ cells of $J^{+(m+1)}$ leaves at least $c'\ell^{d/2}$ such representatives for all large $\ell$. The remaining selected representatives are also safe in the actual augmented configuration. These favorable geometric tests are functions of positions and reservoir membership at $k$, not of future Brownian increments.

Conditional on the background positions and reservoir marks, and on the inserted label's path $w$ over $[k,k+\ell]$, the other chosen representatives have mutually independent Brownian futures. Write time relative to $k$. Except with probability $Ce^{-c\ell}$, $w$ stays within distance $\ell$ of its initial position $x$. On the geometric events just described, at every $u\in[\ell/2,\ell]$ there are at least $c'\ell^{d/2}$ eligible donor initial positions within $C\sqrt\ell$ of $w(u)$; for large $\ell$ they all lie within $4\ell$ of $x$. Each has probability at least $c_r\ell^{-d/2}$, by the Gaussian lower bound, to be within $r$ of $w(u)$ at time $u$. Thus the expected sum of occupation times in that moving contact ball, over the finite set of selected donor initial positions within $4\ell$, is at least $c\ell$.

For each donor, let $p_j$ be its conditional probability of hitting the moving contact ball by time $\ell$. At its first hit, the strong Markov property for the donor and the Gaussian density upper bound for any later deterministic target location imply that its conditional expected remaining occupation time is at most
\[
 C\int_0^\ell\min\{1,u^{-d/2}\}\,du\le C\log(2+\ell).
\]
This bound holds for every fixed continuous tagged path, including paths of unbounded variation; no regularity other than continuity is required for the first-hit stopping time. Summing gives $\sum_jp_j\ge c\ell/\log(2+\ell)$. By conditional independence of the selected donor futures, the probability that none contacts the tag is at most $\exp(-c\ell/\log(2+\ell))$. The inserted label may itself be a safe representative, but we have not used this additional way of passing the test. The probability of no mark in $(A,T]$ is $e^{-\alpha(T-A)}=\alpha^P$, without needing independence from the contact test for the final union bound. Combining the geometric, motion and contact errors proves \eqref{A:eq:palm}. Since $\ell=\alpha^{-1/2}$, the stretched exponential is smaller than any fixed power of $\alpha$ eventually.
\end{proof}

Let $Z_z=\#\{i\in\overline P_k:X_i(k)\in C_z\}$ and $N^{\rm cell}_z=\#\{i:X_i(k)\in C_z\}$. Mecke and Lemma~\ref{A:lem:palm} yield
\begin{equation}\label{A:eq:cellmean}
 \Ee Z_z\le\lambda a^d\varepsilon_\alpha,
 \qquad 0\le Z_z\le N^{\rm cell}_z,\qquad
 N^{\rm cell}_z\text{ independent Poisson of mean }\mu_0=\lambda a^d.
\end{equation}
Put $\delta_\alpha=c_{\rm sp}\alpha^{d/2}$, with $c_{\rm sp}>0$ no larger than the constant in the sparse clearance result proved in Theorem~\ref{thm:lc-local-clearance}. Fix a sufficiently small deterministic multiple $\kappa_\alpha$ of $a^d\delta_\alpha$ (the geometric factor used in the ball-to-cube conversion below). Take $q_\alpha=\alpha^{P/2}$; for sufficiently small $\alpha$,
\begin{equation}\label{A:eq:masschoices}
 \lambda a^d\varepsilon_\alpha<q_\alpha/4,
 \quad \mu_0 q_\alpha\ll\kappa_\alpha,\quad
 q_\alpha\log(e/q_\alpha)\ll
 \kappa_\alpha\log(\kappa_\alpha/(4e\mu_0 q_\alpha)).
\end{equation}
These follow directly from the powers of $\alpha$, since $P/2>d/2$ and $a,\lambda$ are fixed. We choose $\alpha$ sufficiently small once for the rest of the construction.

\begin{lemma}[Concentration of residual mass]\label{A:lem:mass}
For every deterministic index cube $\Gamma$ of side length $u$ sufficiently large (depending on the fixed $\alpha$), uniformly in its center and $k\in\{0,\ldots,k_{\max}\}$,
\begin{equation}\label{A:eq:mass}
 \Pp\left(\sum_{z\in\Gamma}Z_z>\kappa_\alpha|\Gamma|\right)
 \le C_\alpha e^{-c_\alpha u^{\gamma_1}}
\end{equation}
for some $\gamma_1>0$.
\end{lemma}
\begin{proof}
Replace the exact safe set by $\mathfrak S^{[m]}$, $m=\lceil u^{1/10}\rceil$, in the reference certification. Its representatives are still defined, and the donor set only enlarges. The resulting uncertified counts $Z_z^{[m]}\le Z_z$. The indicator $\ind_{\{Z_z^{[m]}>0\}}$ depends only on the marked packets classified by their time-$k$ positions in index distance $O(m+1+B_\alpha/a)$ from $z$. Indeed the potential donors start within the fixed search radius, their representative rule is local, and their truncated safety tests are local. Their future contacts and clock conditions use only those packets, no matter how far those packets move in the meantime. These packet restrictions are independent across disjoint initial (time-$k$) regions. Their means are at most the bound in \eqref{A:eq:cellmean}.

For all large $u$ at fixed $\alpha$, split the index cube into $O_\alpha(m^d)$ congruence classes of spacing larger than the dependence range, with each nonempty class of size at least $c_\alpha u^d/m^d$. If the fraction of nonzero truncated counts exceeds $q_\alpha$, a class exceeds that same fraction; its indicators have means less than $q_\alpha/4$. Hoeffding gives exceptional probability at most $C_\alpha m^d e^{-c q_\alpha^2u^d/m^d}$. The exact and truncated safe status differ anywhere in the donor-search enlargement of $\Gamma$ with probability at most $C_\alpha(1+u)^d e^{-cm}$ by \eqref{A:eq:bboxerror}. On the complement all counts agree. Thus the number of indices with $Z_z>0$ is at most $q_\alpha|\Gamma|$ except with a stretched-exponential error.

It remains to bound the mass on this random subset without treating its selection as independent of $N^{\rm cell}_z$. Put $n=|\Gamma|$. For each deterministic subset of at most $q_\alpha n$ cells, enlarge it to a set of $\lceil q_\alpha n\rceil\le2q_\alpha n$ cells for large $n$. Its total count is Poisson with mean at most $2\mu_0q_\alpha n$. The entropy bound on the number of padded subsets, and the elementary Poisson Chernoff bound $\Pp(\operatorname{Poisson}(v)\ge b)\le (ev/b)^b$ for $b>v$, give
\[
 \Pp\left(\exists J\subset\Gamma,\ |J|\le q_\alpha n:\sum_{z\in J}N^{\rm cell}_z>\kappa_\alpha n\right)
 \le \exp\left\{2q_\alpha n\log(e/q_\alpha)-\frac{\kappa_\alpha n}{2}
 \log\frac{\kappa_\alpha}{4e\mu_0q_\alpha}\right\}\le e^{-c_\alpha n}.
\]
The slack in constants accommodates rounding; the last step is \eqref{A:eq:masschoices}. On the preceding favorable indicator event this applies to the actual subset of nonzero $Z_z$. Combining the errors proves \eqref{A:eq:mass}; one can use $\gamma_1=1/20$ by reducing constants and taking $u$ large. Every step is under the unconditional homogeneous reference law, and every parameter other than $u$ is already fixed.
\end{proof}

\subsection{Rare preparation and conditional radial sparsity}\label{A:sec:preparation}
All scales in \eqref{A:eq:scales}, the coarse side $a$ and the small constants in \eqref{A:eq:masschoices} are now fixed at a sufficiently small positive $\alpha$. Only now choose an integer $R\gg1$. Put
\[
 S_R=R^{4/3},\qquad m_R=\lceil R^{1/10}\rceil,
 \qquad V_R(z)=\bigcup_{|w-z|_\infty\le R}C_w,\quad x_z=az.
\]
The preparation event $Y_{z,k}$ is that exactly one ambient label occupies $V_R(z)$ at time $k$, that its position is in a small ball centered at $x_z$ lying inside $C_z\cap B(x_z,r/20)$, and that the selected tag's path stays in $B(x_z,r/10)$ throughout $[0,T+S_R]$. The tag is chosen by its time-$k$ position before the confinement requirement is imposed. At deterministic $k$, marked particles form a Poisson packet process classified by their positions at $k$: conditional on each such position their reversed Brownian path back to zero is standard Brownian for duration $k$, and their future increments are independent Brownian, independently of clocks and uniforms. This is the time-reversal disintegration of the stationary Lebesgue-initialized Brownian intensity. Hence
\begin{equation}\label{A:eq:Ypos}
 \Pp(Y_{z,k})=p_{R,k}>0.
\end{equation}
Indeed a Poisson void except for one point in the small central ball has positive probability, and each of the two finite Brownian confinement probabilities is strictly positive. The event constrains only packets with time-$k$ position inside $V_R(z)$. Conditional on it, all exterior packets retain their original independent Poisson law. This fact is important: the preparation does not sample the whole bath conditional on a future epidemic event.

\begin{lemma}[Isolation of the tag]\label{A:lem:early}
Conditional on $Y_{z,k}$, with failure probability at most $C_\alpha e^{-c_\alpha R^{2/3}}$ no other ambient path visits $B(x_z,2r)$ during $[0,T+S_R]$. On this event the tag avoids contact with every other ambient label through $T+S_R$ in every core.
\end{lemma}
\begin{proof}
An exterior particle at $y$ at time $k$ can visit this ball only by a forward or backward displacement at least $|y-x_z|-2r$, within a total time at most $T+S_R$. By Brownian reflection its visitor probability is at most $C\exp[-c(|y-x_z|-2r)^2/(T+S_R)]$. Integrate against the unchanged exterior Poisson intensity. Every exterior point is at distance at least a constant times $aR$ from $x_z$. Since $T$ is fixed and $R^2/(T+S_R)\asymp R^{2/3}$, the Gaussian integral, including its polynomial factors, is at most $C_\alpha e^{-c_\alpha R^{2/3}}$. Markov's inequality for the visitor count proves the assertion. The tag confinement and $r+r/10<2r$ exclude every ambient contact. The root is not part of this Poisson field and will be dealt with separately.
\end{proof}

Independently refill $V_R(z)$ with homogeneous marked ambient packets classified at time $k$, omitting the actual tag from this reference population. Under the conditional law given $Y_{z,k}$ the reference is an exactly homogeneous population of intensity $\lambda$, with the actual exterior packets as its exterior restriction, including their auxiliary uniforms and clocks. Its thinned reservoir has intensity $\lambda_0$. The refill does not modify the actual epidemic and will be eliminated from the final certificate.

Apply Lemma~\ref{A:lem:stability} to the reference coarse good field at time $k$ and the index cube of radius $R+2$ about $z$. Except with conditional probability $C(R+4)^d e^{-cm_R}$, all reference safe representatives outside the index cube of radius $R+3+m_R$ remain safe, and unchanged, in the actual reservoir. Indeed the actual configuration differs by deletion of the reference interior and possibly insertion of the tag; only good tests with $Q_w$ meeting that cube can be affected. This uses the monotone \emph{bounding-box} construction, not monotonicity of the underlying local uniqueness tests.

Enlarge the exceptional strip further by the fixed donor-search distance $B_\alpha$ in physical units and $O(a)$ to account for cell boundaries. More explicitly, define $W_R(z)$ to be the union of exterior cells with $R<|w-z|_\infty\le R+m_R+C+\lceil B_\alpha/a\rceil$, using a sufficiently large fixed $C$. The thickness is
\begin{equation}\label{A:eq:strip}
 O(a m_R+B_\alpha+a)=o(R^{2/3})\qquad(R\to\infty,\ \alpha\text{ fixed}).
\end{equation}
Every actual exterior label with position at $k$ outside this strip which passes the conservative reference removal test is also certified removed in the actual test: any witnessing safe representative within $B_\alpha$ has an unchanged packet and remains in an infinite component of the actual reservoir. The unique infinite component property holds almost surely for the original reservoir at $k$, also after conditioning on a positive-probability preparation. Thus the witness is in $I_k$. If the reference target is itself a safe representative, the same argument applies. Late marks agree for all exterior labels.

It follows that, on this stability event, the actual residual population with the tag excluded,
\[
 P_{z,k}=P_k\setminus\{\text{tag}\},
\]
is contained in the union of the homogeneous reference $\overline P_k$ and all reference packets whose time-$k$ positions lie in $W_R(z)$. All actual interior labels consist solely of the excluded tag. This gives a comparison of possible residual labels, not a comparison of infection times or residual states under different SIR histories.

\begin{lemma}[Radial bounds after conditional refill]\label{A:lem:radial}
For every $s=S_R2^j$, $j\ge0$, choose deterministically a set $\mathcal Y_{z,s}$ of at most $C s^{d/10}$ centers in $B(x_z,2s^{3/5})$ whose balls of radius $\sqrt s$ cover that ball. Such covers may be chosen equivariantly under cell translations. Conditional on $Y_{z,k}$, with probability $1-o_{R\to\infty}(1)$, simultaneously for every such $s,y\in\mathcal Y_{z,s}$ and $h\in\N$,
\begin{equation}\label{A:eq:radialactual}
 \#\{i\in P_{z,k}:X_i(T)\in\overline B(y,h\sqrt s)\}
 \le\delta_\alpha(h\sqrt s)^d.
\end{equation}
The failure bound can be chosen uniformly in $z$ and $k\in\{0,\ldots,k_{\max}\}$ at fixed $\alpha$.
\end{lemma}
\begin{proof}
At the deterministic observation time $T$, the ambient Poisson population has diffuse spatial intensity. Almost surely it puts no label on any of the spheres $\partial B(y,h\sqrt s)$ used here, since the cells, scales, centers and positive integers $h$ form a countable family at fixed parameters. This still holds after conditioning on the positive-probability preparation and after restricting to the residual labels. Thus the following estimate for open balls gives the displayed closed-ball bound.

The cover size follows from taking a maximal $\sqrt s/2$-separated set in the target ball and the volume packing estimate; use a translated deterministic mesh instead if desired. Fix one center and integer $h$, and put $u=h\sqrt s$. Enclose $B(y,2u)$ in an index cube of at most $C_d(u/a+1)^d$ cells. Its side is comparable with $u/a$. By \eqref{A:eq:mass} and the choice of $\kappa_\alpha$, the reference residual mass whose initial time-$k$ positions are in this cube is at most $\delta_\alpha u^d/4$, with failure probability at most $C_\alpha e^{-c_\alpha u^{\gamma_1}}$ (use $u\ge\sqrt{S_R}\gg a$). All these estimates apply to the reference under the conditional law of preparation, with no division by $p_{R,k}$.

The strip $W_R(z)$ is contained in the union of $2d$ coordinate slabs of thickness bounded by \eqref{A:eq:strip}. Its intersection with the containing cube has volume at most $C_d(a m_R+B_\alpha+a)(u+a)^{d-1}$. The relative volume is $O_\alpha((m_R+1)/u)$, uniformly over the location of that cube. Since $u\ge R^{2/3}$, this ratio tends to zero. The reference Poisson mean for this strip restriction is at most $\delta_\alpha u^d/(16e)$ for sufficiently large $R$, uniformly in all the indices. The Poisson Chernoff bound gives at most $\delta_\alpha u^d/4$ such packets except with probability at most $e^{-c_\alpha u^d}$. Combine these two bounds with the deterministic inclusion of the residual population. This controls all its labels whose time-$k$ positions lie in $B(y,2u)$.

For a reference label originating outside $B(y,2u)$ at $k$ to be in $B(y,u)$ at $T$, it must move a distance at least $|X_i(k)-y|-u\ge u$. Integrating the Brownian maximal (or heat-kernel) estimate over exterior positions gives expected count at most $C_\alpha e^{-c_\alpha u^2}$, since $T-k$ is bounded above by the fixed $T$. This also bounds the probability of any such arrival. Actual exterior packets are a subset of the reference. The three estimates, on the deletion-stability event, imply \eqref{A:eq:radialactual} with spare room.

For fixed $s$, sum the three errors over $O(s^{d/10})$ covering centers and over all $h\ge1$. The elementary bound $\sum_{h\ge1} e^{-c(h\sqrt s)^\gamma}\le C e^{-c's^{\gamma/2}}$ for $s$ large, with any fixed $c,\gamma>0$, follows from comparison with the corresponding integral; polynomial factors can be absorbed by decreasing the exponent or constant. Thus at scale $s$ the error is $C_\alpha e^{-c_\alpha s^{\gamma_2}}$ for some $\gamma_2>0$. Sum over dyadic $s=S_R2^j$ and add the single stability error. The conditional failure probability is bounded by
\begin{equation}\label{A:eq:radialerr}
 C(R+4)^d e^{-cm_R}+C_\alpha\sum_{j\ge0}e^{-c_\alpha(S_R2^j)^{\gamma_2}},
\end{equation}
which tends to zero at fixed $\alpha$. This is a bound for the actual radial event; it is obtained by a coupling with the reference but does not make the reference refill part of that event. The estimates are uniform over the finite candidate activation times.
\end{proof}

\subsubsection{Future drivers at the deterministic restart}
Let $\mathcal F_T^{\rm all}$ contain the original positions at time zero and all ambient paths and marks through $T$, together with all auxiliary reservoir uniforms (and the root's past if desired). Conditional on this sigma-field, the independent drivers have their original joint law of future increments, because the time $T$ is deterministic and the uniforms are independent. The identification of the unique tag in $V_R(z)$ at time $k$, when there is one in the central ball, is $\mathcal F_T^{\rm all}$-measurable. Give it a default value ``no tag'' otherwise. Adjoin only that one label's path over $[T,T+S_R]$, whenever it exists, to obtain $\mathcal L_{z,k}$. The event $Y_{z,k}$, the absence of other interior packets, every reservoir and late mark test and thus $P_{z,k}$, and the radial bounds \eqref{A:eq:radialactual} are measurable under $\mathcal L_{z,k}$. In particular, membership in $I_k$ is decided by the full spatial configuration at $k$, which has been revealed, not by any future infection behavior. The extra tag path is revealed solely to make its preparation measurable; the tag is excluded from $P_{z,k}$.

Conditional on this \emph{same} sigma-field, all labels in $P_{z,k}$ have independent original Brownian and rate-$\alpha$ future-clock continuations. To verify this without an independence shortcut for random index sets, condition on $\mathcal F_T^{\rm all}$; the tag index and the residual subset are now fixed. For every finite list of distinct non-tag indices the joint future law is a product, independent of the chosen tag's extra path. Taking conditional expectations on the events that these indices are selected gives the same product conditional on $\mathcal L_{z,k}$. Countable cylinder tests give the countable joint assertion. If no tag exists the preparation fails and no certificate is required. This argument does not condition on the refill, deletion stability, ambient isolation event, or any future no-crossing/no-infection event. It is an ordinary deterministic-time calculation on the original packets.

Apply Theorem~\ref{thm:lc-local-clearance} to the private residual population at $T$ on the event of radial bounds, for each scale $s$ and each center with $M=\sqrt s$. By conditioning on $\mathcal L_{z,k}$, its conditional probability of failure of any of the $Cs^{d/10}$ certificates is at most
\begin{equation}\label{A:eq:lates}
 \epsilon_s=C s^{d+2}e^{-c\alpha\sqrt s}.
\end{equation}
Thus, conditional on $Y_{z,k}$, the probability that radial bounds hold but any of these tests fails at any dyadic scale is at most $\sum_{j\ge0}\epsilon_{S_R2^j}=o_{R\to\infty}(1)$. We take expectations of the conditional failure bound times the measurable radial event; independence between certificates is unnecessary. Each certificate is a test on the private raw residual packets after $T$, determined by the potential-ancestry exclusions in the proof of Theorem~\ref{thm:lc-local-clearance}; it is not a test on the true future of an infinite epidemic. The conclusion excludes finite infectious ancestries in $B(x_z,2s^{3/5})$ during $[T+s,T+2s]$ if their appropriate local suffixes are in the residual population. We verify that requirement for each sufficiently large core below.

Finally, conditional on $Y_{z,k}$, impose the tagged motion event
\begin{equation}\label{A:eq:tagmotion}
 \sup_{T+s\le v\le T+2s}|X_{a^*_{z,k}}(v)-x_z|\le s^{11/20}
 \quad\text{for each }s=S_R2^j.
\end{equation}
After $T+S_R$ its increments are fresh independent Brownian (the preparation uses its path only up to that time). Its starting displacement there is at most $r/10$. By the reflection bound over time at most $2s$, the total conditional failure probability is at most $C\sum_{j\ge0}e^{-c(S_R2^j)^{1/10}}=o(1)$. This estimate does not condition on the late-clearance certificates. The simultaneous bounds are combined by conditional union bounds.

Define $D_{z,k}$ to be the intersection of the preparation, actual ambient isolation of Lemma~\ref{A:lem:early}, all actual radial tests \eqref{A:eq:radialactual}, all private-path clearance certificates, and \eqref{A:eq:tagmotion}. It is measurable in the original ambient packets and the reservoir uniforms. It does not involve the root, the reference refill, or a physical coloring process. All its tests can be selected equivariantly under cell translations. By \eqref{A:eq:radialerr}, \eqref{A:eq:lates}, the tag-motion bound and Lemma~\ref{A:lem:early}, after increasing $R$ at fixed $\alpha$ we obtain
\begin{equation}\label{A:eq:goodprep}
 \Pp(D_{z,k}\mid Y_{z,k})\ge1/2,
 \qquad \Pp(D_{z,k})\ge p_{R,k}/2>0
 \quad(0\le k\le k_{\max}).
\end{equation}
We have not compared the error probabilities to the (possibly extremely small) $p_{R,k}$: every input estimate was established under the preparation law itself. This finishes the local proof of positive-probability permanent-protection certificates.

\subsection{Finite-core passage and original-space density}\label{A:sec:finish}
We first choose a finite support for each observation horizon. This permits comparison across all containing cores.

Apply \cref{lem:local-finite} simultaneously at integer radii and horizons. Almost surely it bounds the number of visitors to every bounded ball on a bounded interval, including the bounded-radius neighborhood of a random compact path on such an interval.
\begin{proposition}[Permanent protection of the tag]\label{A:prop:escape}
Suppose the root activates the reservoir at $k$, has a removal mark by $T$, $D_{z,k}$ occurs, and the tag avoids the root during its infectious lifetime. Then for every finite $U$ there is a finite set $F$ of original labels containing the root and tag such that $T_{a^*_{z,k}}(D)>U$ for every finite core $D\supset F$. In particular the tag satisfies \eqref{eq:robust-label}. The same tag is never infected in any compatible complete chronological history with exact finite infectious ancestry, that is, in any causal history.
\end{proposition}
\begin{proof}
Through $T+S_R$, the ambient-isolation event excludes contact with all other ambient labels; the root was also excluded by hypothesis. Thus the tag is susceptible through $T+S_R$ in every core containing it, regardless of previous infections or competing cascades.

Fix a finite $U>T+S_R$. Only finitely many dyadic scales $s=S_R2^j$ are required to cover $[T+S_R,U]$ by $[T+s,T+2s]$. At each such scale consider every certified-removed ambient label whose raw trajectory visits $B(x_z,4s^{3/5})$ during $[T,T+4s]$. By Lemma~\ref{lem:local-finite} there are only finitely many such labels, even if the total infected population is infinite in a proposed infinite-volume history. For each label take its finite witness set from Lemma~\ref{A:lem:removed}. Take the union of these finite sets over the labels and scales and include the root and the tag. This is a finite $F$. Every finite core containing $F$ has removed all those visitors by $T$.

Suppose a core containing $F$ first infects the tag in one of the late windows, at time $v\in[T+s,T+2s]$. At that time its infectious parent has distance at most $r$ from it. By \eqref{A:eq:tagmotion} and by taking $S_R$ large once, the parent is in $B(x_z,2s^{3/5})$, since $s^{11/20}+r<2s^{3/5}$. Choose a center $y\in\mathcal Y_{z,s}$ whose inner ball of radius $M=\sqrt s$ contains this parent. Use the private-path clearance test with this center and the start at $T$, in the local time window whose latter half contains $v-T$. Its entire local ancestry suffix, including a boundary-exiting parent, visits $B(y,3M/2+r)\subset B(x_z,4s^{3/5})$ at times in $[T,T+4s]$. No carrier of the suffix can be the root (removed by $T$), a certified-removed label (the relevant ones were included in the finite witness set), or the tag (it is still susceptible until the final transmission). Thus every suffix carrier lies in the residual population $P_{z,k}$ whose private paths satisfy Theorem~\ref{thm:lc-local-clearance}. That certificate excludes the parent's infectious point, a contradiction. At a simultaneous cascade, the tag has a final parent strictly earlier in the finite causal order; the same contradiction applies to that parent's finite infectious ancestry. This proves protection through $U$ in every core containing $F$. The set depends on $U$, not on the exhaustion. Taking integer $U$ proves \eqref{eq:robust-label}.

For a causal history the removal certificates apply directly, by \cref{A:lem:removed}. To use clearance, write $v$ for the tag's alleged birth. Exact finite ancestry gives a transmission chain to $(a^*_{z,k},v)$, and \cref{lem:route-extraction}, which uses contact completeness only, turns it into a route of distinct labels in first-contact form, whose entries lie in the native infectious intervals and preserve the native removal times. Its last entry is the tag at $v$, and its penultimate carrier is infectious at $v$, within range of the tag; the prefix before the tag excludes the tag. For this prefix cut the canonical route at the private test window or its first backward exit as above. The clock identity preserves every required mark-free interval, and every suffix carrier is a live residual visitor. The common certificate excludes this parent's visit also when several entries equal $v$.
\end{proof}

\begin{lemma}[Spatial ergodicity and displacement]\label{A:lem:count}
Fix $\alpha$ and $k\in\{0,\ldots,k_{\max}\}$. Almost surely the fraction of cells in $\{z:|z|_\infty\le n\}$ satisfying $D_{z,k}$ tends to $p_k=\Pp(D_{0,k})>0$. Also, on a probability-one event simultaneously for each such $k$ and integer $C>0$,
\begin{equation}\label{A:eq:disp}
 \max_{i:|X_i(k)|\le C n}\ \sup_{k\le u\le n+1}|X_i(u)-X_i(k)|=o(n)
 \quad\text{as integers }n\to\infty.
\end{equation}
Both statements hold even if a surviving collection of labels is selected by its entire future. They are not statements about ergodicity of the epidemic conditioned on activation.
\end{lemma}
\begin{proof}
The ambient marked field at deterministic time $k$, including the full paths back to zero and forward and all clocks/uniforms, is mixing under lattice translations: bounded time-$k$ position restrictions become independent after sufficiently large translation, and these restrictions generate the full marked field. Approximation by such restrictions proves mixing for all bounded observables, hence ergodicity. The indicators of $D_{z,k}$ are measurable equivariant functions of this field. Positivity of $p_k$ is \eqref{A:eq:goodprep}. The multiparameter ergodic theorem gives the fraction limit. The finite set of candidate $k$ can be intersected on one probability-one event.

For any $\varepsilon>0$, the Brownian maximum bound and Campbell's formula give probability at most $C'n^d\exp(-c'\varepsilon^2n)$ that the maximum in \eqref{A:eq:disp} exceeds $\varepsilon n$, for all sufficiently large $n$ with $n+1>k$. The reason is that the time-$k$ positions have intensity $\lambda$ and fresh increments of duration $n+1-k\le n+1$. The bound is summable. Borel--Cantelli and countable intersection over integer $C$ and rational $\varepsilon>0$ prove \eqref{A:eq:disp}. It is uniform over all labels in the specified ball, so retrospective label selection does not affect it. The supremum already includes the entire unit interpolation interval for any real observation time.
\end{proof}

\begin{proof}[Completion of the supercritical branch of \cref{thm:noncritical-herd}]
For fixed $\alpha$ put $p_\alpha=\min_{0\le k\le k_{\max}}p_k>0$. On activation at any candidate $k$, and on root removal by $T$, Lemma~\ref{A:lem:count} gives a fraction at least $p_\alpha$ of successful tag cells in the limit of growing index cubes. Distinct successful central cells contain distinct labels at time $k$, since each tag was selected from its central cell at that time. The root has almost surely finite infectious lifetime and its path over that interval is compact; by Lemma~\ref{lem:local-finite} it contacts at most finitely many ambient labels while infectious. Delete those finitely many potential tags. Proposition~\ref{A:prop:escape} now proves
\begin{equation}\label{A:eq:initial-density}
 \liminf_{n\to\infty}\frac{\#\{i:\mathsf R_i,\ X_i(k)\in\bigcup_{|z|_\infty\le n}C_z\}}{(2n+1)^d}\ge p_\alpha
\end{equation}
for the activated $k$. The conclusion for causal histories holds for these same designated tags, rather than being inferred from a finite-core lower limit of other labels; nothing is asserted here about the other robustly protected labels.

Take $c_\alpha=1$ in the original physical units; any fixed positive radius coefficient would work. For real $t$ large, use
\[
 n(t)=\left\lfloor\frac{t}{4a\sqrt d}\right\rfloor-1.
\]
Every cell with $|z|_\infty\le n(t)$ is contained in the ball of radius $t/4$ about zero. By \eqref{A:eq:disp}, using the integer time bound at $\lceil t\rceil$ and any larger fixed $C$, all its labels have displacement $o(t)$ between time $k$ and time $t$, uniformly. Thus the robust labels in these cells are all in $B(0,t)$ for all sufficiently large real $t$. As $(2n(t)+1)^d/t^d\to(2a\sqrt d)^{-d}$, the lower bound from \eqref{A:eq:initial-density} is $p_\alpha(2a\sqrt d)^{-d}$.

Here is the transfer to a measurable event of the original input. Let $L_\alpha$ be the union over $0\le k\le k_{\max}$ of the countable lower-density tests in \eqref{A:eq:initial-density} with threshold $p_\alpha/2$ and with the intrinsic event \eqref{eq:robust-label} as written. The constant $p_\alpha$ is deterministic. All events $\mathsf R_i$, counts, and limit inferiors in this definition are measurable on the original input, without the reservoir uniforms or any refill. Intersect $L_\alpha$ with the probability-one displacement event and $\{N_\alpha=\infty\}$. On this intersection the preceding displacement argument proves \cref{thm:noncritical-herd} with, for example,
\[
 b_\alpha=\tfrac14p_\alpha(2a\sqrt d)^{-d}>0.
\]
Activation, the root's removal by $T$, and the probability-one conclusions of Lemmas~\ref{lem:local-finite} and~\ref{A:lem:count} on the auxiliary extension imply this original event up to a null set. Lemma~\ref{A:lem:activate} gives infection-count survival there. Activation has probability tending to one, and the root's removal by $T$ has probability $1-e^{-\alpha T}\to1$. A union bound suffices. Integrating out the uniforms therefore gives probability tending to one of the original intersection. No independence of the survival and density events has been assumed. For the simultaneous assertion about complete histories, retain the original inputs on which the conditional probability of auxiliary success is positive. This measurable set has probability at least that of auxiliary success. For almost every such input at least one choice of uniforms realizes the certificates, and that one choice protects its designated labels in every causal history. This gives the same density bound without a measurability assumption on a space of histories.

The lower limit over real times in \cref{thm:noncritical-herd} is a measurable function of the original input (Appendix~\ref{app:realtime}), and the original favorable event chosen above already implies the real-time lower bound by \eqref{A:eq:disp}.
\end{proof}

\begin{proof}[Proof of \cref{thm:noncritical-herd}]
In the subcritical regime the conclusion follows from \cref{thm:active-annulus,prop:subcritical-stability}, with $\mathsf H_\alpha$ the event $\mathsf A_\alpha$ of \cref{thm:active-annulus}; the robust event and permanent susceptibility agree for each original label. The preceding argument supplies the strictly supercritical branch on the original input, with $\mathsf H_\alpha$ the event constructed there.
\end{proof}

\section{Every subcritical survivor}\label{sec:survivor-growth}
Fix $0<\lambda<\lc(d,r)$ and $\alpha>0$. The following restart uses the chronological infection history on the original homogeneous input. Its record $\mathcal F_t^{\rm inf}$ identifies discovered particles by chronological packet identities, reveals their paths and clocks through $t$, and records the contact tests. Global position ranks and unused packets are hidden.

\begin{lemma}[Restart at an infection-history stopping time]\label{Ihist:lem:history}
At a finite stopping time $\sigma$ of this record, conditionally on the record, the susceptible positions form a Poisson process of intensity $\lambda\rho_\sigma(x)\,dx$ for a record-measurable profile $0\le\rho_\sigma\le1$. From these positions the susceptible particles have independent original Brownian and Poisson-clock increments, jointly independent of the fresh future drivers of the current infectives.
\end{lemma}
\begin{proof}
First fix a deterministic $t$ and the root packet. For a finite tuple of inserted packets run the restricted solver through $t$. Its test set $V$ consists of packets contacting any of its infectious carriers by $t$ during that carrier's half-open infectious interval, including the time-zero closure. If all inserted particles are infected, the tuple is exactly the infected ambient set precisely when the remaining soup avoids $V$. Indeed a first additional birth would contact the restricted history, including along a finite sequence of equal-time transmissions. Conversely deleting particles never infected by $t$ preserves that history. The subcritical envelope ensures finitely many births on bounded horizons. Each such finite union of contact tubes has finite packet intensity by \cref{lem:local-finite}.

Apply factorial Mecke to the unordered infected tuple, with an arbitrary bounded history multiplier and a Laplace functional of the unused packets. For the fixed tuple, independence of Poisson restrictions separates the void probability on $V$ from the Laplace functional of a Poisson process of intensity $\mu|_{V^c}$, where $\mu$ is homogeneous packet intensity. Summation over tuple sizes with factor $1/j!$ gives that conditional remainder even with the full discovered packets revealed. The test $V$ itself uses only the elapsed infectious prefixes. At $t$, projecting $\mu|_{V^c}$ gives a measure dominated by $\lambda\,dx$, since that is the position marginal of $\mu$. Brownian independent increments and independent Poisson marks give the original forward driver law for each projected survivor. The resulting kernel depends only on the elapsed record. Conditioning back down gives the same kernel independently of the infectives' forward drivers. Those drivers have product law by elapsed-time selection in the original filtration.

For a bounded stop use upper dyadic approximations $\sigma_n\downarrow\sigma$. The deterministic formula holds at each grid stop by partition over its values. Local finiteness gives stable label states immediately to the right of $\sigma$. The decreasing contact tubes have intersection the tube through $\sigma$: a prospective contact approaching from above uses one of finitely many carriers, live at $\sigma$, and the contact condition is closed. Test the grid identity against a bounded $\mathcal F_\sigma^{\rm inf}$ multiplier, susceptible Laplace functionals localized to bounded windows, and bounded continuous cylinder tests of finitely many selected infectious futures. Continuity of paths and the finite visitor bound give dominated convergence; future clock tests use continuous functions supported at strictly positive relative times, omitting any mark at the stop. These tests determine the joint conditional law. Localizing at integer horizons gives the assertion on every finite stop.
\end{proof}

Let $J(t)$ denote the infectious population, $\zeta$ the extinction time,
and $\mathcal S_\infty=\{\zeta=\infty\}$.

Put
\begin{equation}\label{one:eq:s12-q-extinction}
 p_d=\Pp\left(\sup_{0\le s\le1}|W_s|\le\tfrac18\right)>0,
 \qquad
 q=p_d(1-e^{-\alpha r^2})e^{-C_d\lambda r^d}\in(0,1),
 \qquad b=-\log q.
\end{equation}
Here $C_d$ bounds the unit-density Brownian visitor intensity of
$B(0,9r/8)$ through time $r^2$, divided by $r^d$. Such a bound follows from
\[
 \int\Pp_x\{W[0,r^2]\cap B(0,9r/8)\ne\varnothing\}\,dx
 \le v_d\Ee\left(9r/8+\sup_{s\le r^2}|W_s|\right)^d
 \le C_dr^d.
\]

For separated visits to small live populations and subsequent extinction trials, compare~\cite[proof of Theorem~1.1, (2.6)--(2.9)]{HartarskyLichev}.
\begin{lemma}[Extinction trials and small-population visits]
\label{one:lem:s12-small-population}
At a finite direct chronological stopping time $\sigma$ with
$J(\sigma)=k\ge1$,
\begin{equation}\label{one:eq:s12-uniform-extinction}
 \Pp(\zeta\le\sigma+r^2\mid\mathcal F_\sigma^{\rm inf})\ge q^k.
\end{equation}
For a fixed integer $m\ge1$, define
\begin{align*}
 \sigma_1&=\inf\{t\ge0:1\le J(t)\le m\},\\
 \sigma_{n+1}&=\inf\{t\ge\sigma_n+r^2:1\le J(t)\le m\}.
\end{align*}
For $K_m=\#\{n:\sigma_n<\infty\}$, one has
\begin{equation}\label{one:eq:s12-low-population-tail}
 \Pp(K_m\ge n)\le(1-q^m)^{n-1}.
\end{equation}
In particular $J(t)\to\infty$ almost surely on $\mathcal S_\infty$.
\end{lemma}
\begin{proof}
Confine each active Brownian displacement to $r/8$ through time $r^2$
and require its removal by that deadline. Independently exclude all
susceptible visitors to the union of the $k$ balls $B(x_j,9r/8)$ over the
same interval. Their visitor intensity is at most $C_d\lambda k r^d$,
regardless of overlaps and regardless of the depleted profile $\rho\le1$.
The three independent requirements have probability at least $q^k$.
They permit no new infection and remove every old infective, proving
\eqref{one:eq:s12-uniform-extinction} without any monotonicity argument.

Local finiteness makes the displayed hitting times legitimate stopping
times. At a finite $\sigma_n$, extinction before $\sigma_n+r^2$ has
conditional probability at least $q^m$ and prevents another visit.
Iteration gives \eqref{one:eq:s12-low-population-tail}. Thus $K_m<\infty$
almost surely. On survival, arbitrarily late visits to $J\le m$ would give
infinitely many separated visits, a contradiction. Intersect over $m$.
\end{proof}

\begin{proof}[Proof of \cref{thm:tlogt}]
Let $L_m(T)=\int_0^T\ind_{\{1\le J(s)\le m\}}\,ds$.
The intervals $[\sigma_n,\sigma_n+r^2)$ cover all these times: by
construction there is no further small-population time between the end of
one interval and the next selected visit. Hence $L_m(T)\le r^2K_m$ and,
for $u\ge r^2$,
\begin{equation}\label{one:eq:s12-occupation-tail}
 \Pp\{L_m(T)\ge u\}
 \le\exp\left[-q^m\left(\frac u{r^2}-1\right)\right].
\end{equation}
Fix $0<c<1/b$, $0<\varepsilon<1$, and, for all large integer $T$, take
$m_T=\lfloor c\log(T/r^2)\rfloor$. Since
$q^{m_T}\ge(T/r^2)^{-cb}$, the bound for
$L_{m_T}(T)\ge\varepsilon T$ is
$C\exp[-c_\varepsilon(T/r^2)^{1-cb}]$, summable over integer $T$.
Borel--Cantelli gives $L_{m_T}(T)<\varepsilon T$ eventually. On survival
$J$ never vanishes, so
\[
 \int_0^T J(s)\,ds
 \ge(m_T+1)(T-L_{m_T}(T))
 \ge c(1-\varepsilon)T\log(T/r^2).
\]
Monotonicity interpolates real times. Let $c\uparrow1/b$ and
$\varepsilon\downarrow0$ along countable sequences to prove the first
claim. This is an average-population bound; a pointwise lower bound
$J(T)\ge c\log T$ has not been inferred.

The actual removal count $D(T)$ has compensator
$C(T)=\alpha\int_0^T J(s)\,ds$. On $\{C(\infty)=\infty\}$,
$D(T)/C(T)\to1$ almost surely. For completeness, stop the nonnegative
counting-process exponential
$\exp\{\theta D(T)-(e^\theta-1)C(T)\}$ at the first time the continuous
compensator reaches an integer $n$. Localization and Fatou, retaining the
finite-stop indicator, give exponentially small upper and lower deviation
bounds. Borel--Cantelli and monotonicity between consecutive compensator
levels prove the stated law of large numbers. The first part makes
$C(\infty)=\infty$ on survival. Finally $N(T)=J(T)+D(T)\ge D(T)$ proves
the second claim.
\end{proof}

\begin{proof}[Proof of \cref{prop:radius-lower}]
For the mean number of visitors, Spitzer's heat-content integral is over the exterior of the target~\cite[(1.1)]{Spitzer1964}. Adding the initial ball gives the full expected sausage volume~\cite[(2.1)]{Hamana2010}.

Let $V_a(T)$ count original Poisson paths visiting $B(0,a)$ by time $T$.
It is Poisson. Splitting the Brownian sausage into at most $1+T/a^2$
segments and using scaling on each segment gives
\[
 \Ee V_a(T)\le C_d\lambda(a^d+Ta^{d-2}).
\]
No independence of segment volumes is needed for this upper bound. Poisson
exponential tails at integer times $n$ and radii $a_j=r2^j$, $j\ge0$,
give, for sufficiently large fixed $K$,
\[
 \Pp\{V_{a_j}(n)>K(a_j^d+na_j^{d-2})\}
 \le e^{-c(a_j^d+na_j^{d-2})}.
\]
The double sum over $n,j$ is finite for $d\ge2$. Borel--Cantelli gives the bound at all dyadic radii simultaneously for all sufficiently large integer $n$. At real time $T$ take $n=\lceil T\rceil$ and the least $a_j$ \emph{strictly greater} than $R(T)\vee r$. Then
\[
 R(T)<a_j\le 2(R(T)\vee r).
\]
This takes the next radius even at dyadic equality. Every infected background label was in the open ball $B(0,a_j)$ at birth, so it contributes to $V_{a_j}(n)$. Absorbing the fixed factors and the finitely many additional seeds gives
\begin{equation}\label{one:eq:s12-visitor-envelope}
 N(T)\le C\left[(R(T)\vee r)^d
                  +T(R(T)\vee r)^{d-2}\right]
\end{equation}
eventually almost surely. The simultaneous radius bound justifies
substitution of the random $R(T)$.
For $d=2$, combine this with Theorem~\ref{thm:tlogt}.
For $d\ge3$, if $R(T)\vee r\le\sqrt T$, the first term in
\eqref{one:eq:s12-visitor-envelope} is bounded by the second, giving
$(R(T)\vee r)^{d-2}\ge c\log T$. If the radius is larger than $\sqrt T$,
the claimed logarithmic lower bound is automatic.
\end{proof}

Let $N(t)$ count distinct particles infected by $t$ and $R(t)$ be the
supremum of the Euclidean norms of positions occupied while infectious by
time $t$. This equals the radius of the closure of that trace, as in \eqref{eq:intro-observables}. The complete subcritical history
has a live particle at each finite time on $\{N(\infty)=\infty\}$.

\begin{proof}[Proof of \cref{prop:radius-log}]
Fix $h>0$ and $\ell>0$. At a deterministic mesh time $u=j\ell$ with a live
particle, select one using a fixed physical order and the history up to $u$.
Let $e$ point along its current position, taking $e=e_1$ at the origin. Use
the filtration of all labeled paths and clocks up to time $u$, together with
the initial configuration. The epidemic is adapted to it. Conditional on this
past, the selected particle has no mark in $(u,u+\ell]$ and has a displacement
of at least $h$ along $e$ with probability
\[
 p(h,\ell)=e^{-\alpha\ell}\,\overline\Phi(h/\sqrt\ell).
\]
Here $\overline\Phi$ is the standard normal upper tail. Partition on the
past-selected identity and use isotropy. On success the particle stays live
through $u+\ell$ and its final position has norm at least $h$.

Let $A_j$ mean that some particle is live at $j\ell$ and $R(j\ell)<h$.
Extinction is absorbing and $R$ is nondecreasing, so $A_{j+1}\subseteq A_j$.
On $A_j$ success of the trial rules out $A_{j+1}$. Iterating conditional
probabilities in the unconditioned law gives
\begin{equation}\label{C:eq:excursion}
 \Pp(N(\infty)=\infty,\ R(T)<h)
 \le \Pp(A_{\lfloor T/\ell\rfloor})
 \le (1-p(h,\ell))^{\lfloor T/\ell\rfloor}.
\end{equation}
Put $\ell=h/\sqrt{2\alpha}$. For $z\ge1$ integration of the Gaussian density
from $z$ to $z+1/z$ gives $\overline\Phi(z)\ge c z^{-1}e^{-z^2/2}$ with an
absolute $c>0$. Thus for all sufficiently large $h$,
\[
 p(h,\ell)\ge c_\alpha h^{-1/2}\exp(-\sqrt{2\alpha}\,h).
\]
Fix $0<a<(2\alpha)^{-1/2}$, $T_n=r^2 2^n$ and $h_n=a\log(T_n/r^2)$.
The product $\lfloor T_n/\ell_n\rfloor p(h_n,\ell_n)$ is bounded below by a
positive constant times $2^{n(1-a\sqrt{2\alpha})}n^{-3/2}$. The right side of
\eqref{C:eq:excursion} is summable in $n$. On $\{N(\infty)=\infty\}$, Borel--Cantelli gives
eventually $R(T_n)\ge h_n$. Monotonicity of $R$ and
$\log(T_n/r^2)/\log(T_{n+1}/r^2)=n/(n+1)$ interpolate to every real time.
Let a countable sequence of $a$ increase to $(2\alpha)^{-1/2}$.
\end{proof}

\section{Further questions}\label{sec:scope}
The critical density remains an open case for robust herd immunity. The subcritical proof relies on the quantitative spatial control of the no-removal epidemic available strictly below the Gilbert threshold. The supercritical proof, on the other hand, requires a reservoir that remains supercritical after excluding particles with early removal marks. At the critical density, the intensity of such a reservoir is at most
\[
\lc(d,r)e^{-\alpha A}
<\lc(d,r)
\]
for every \(\alpha>0\) and \(A>0\). Thus neither protection mechanism extends directly to the critical density, even though the small-removal survival theorem applies there.

Infection-count survival is not asserted to be monotone in the removal rate. Whether the ballistic and annular conclusions hold on the entire survival event at a fixed positive removal rate remains open; the preceding every-survivor lower bounds are weaker than ballistic growth. A deterministic asymptotic shape for the physical trace remains open. Below the initial percolation threshold and at all sufficiently high densities, the construction in~\cite[Theorem~1.1]{PaperII} gives almost-sure uniqueness of the causal history. The robust protection of \cref{thm:noncritical-herd} extends to every strictly supercritical density, including those for which uniqueness remains open.

\section*{AI assistance and formal verification}
AI-assisted tools were used in the development of mathematical arguments, preparation of the manuscript, and formalization in Lean.

The accompanying Lean development establishes the survival limit at small removal rates, the subcritical growth and active-annulus results, and the lower bounds for every subcritical survivor in Section~2. The subcritical herd-immunity result requires no external percolation hypothesis. The robust herd-immunity result uses Penrose's finite-box limit (Proposition~10.13, in the form stated in Section~12.1) as an explicit hypothesis on the strictly supercritical side. Appendix~C explains the correspondence and the deductions used here, including the distinction between equality of infection counts and agreement of stopped histories.

Lean checks the formal statements and their proofs. Some of the arguments printed here follow different routes. The \href{https://github.com/amirsepehri/brownian-sir-lean/blob/7ed861a18b01c0aa15fb359e45beea3da48807f8/BrownianSIR/PaperI.lean}{verification repository} provides the Lean sources, statement inventory and build instructions. The authors take full responsibility for the mathematical arguments, accuracy, and final text.

\appendix
\section{Measurability of the exploration}\label{app:measurability}

This appendix proves the measurability properties used in \cref{sec:block-construction,sec:allocation}.  In particular, the chronological exploration defines measurable stopping queries on the path space $\cW$.

\subsection{Filtrations and removal clocks}

At an ignition, the physical past $\cF_t^{\mathrm{phys}}$ determines
the triggering label and the index of its replacement stream. The
allocation record $\cH_n$ includes the independently sampled ignition
streams and the full raw paths and marks of exposed particles. It
determines the next collar test. The choice at ignition uses only the
physical record, even though the stream's future is available in the
allocation record.

\begin{remark}[Why memorylessness is used]\label{rem:memoryless}
The Brownian part of the argument needs only the strong Markov property.  The removal part uses exponential memorylessness in an essential way: after conditioning on survival to a sewing time, the remaining infectious lifetime again has the original exponential law.  This resampling step is the reason the survival argument is stated for exponential infectious lifetimes.
\end{remark}

\begin{remark}[What would make the argument invalid]\label{rem:filtration-warning}
Allowing selection of a replacement stream to inspect its unused future can bias its conditional law: such a selection need not preserve the Brownian law.  Likewise, revealing a raw trajectory in the exploration sigma-field and then using that revealed future in a strong Markov argument would be illegitimate.  The construction avoids both problems by making every physical resampling decision before its replacement stream is inspected.
\end{remark}

\subsection{Encounter times}
Fix one reached finite exploration history and its next frozen query plan. During that query, until its first encounter or scheduled deadline, the tested active collar set is a fixed finite union $D$ of closed cubes; a reaction starts a new query.  For a continuous path $w$ and a current physical time $t_0$, define
\begin{equation}\label{eq:encounter-functional}
  g_D(w)=\inf\{t\ge t_0:w(t)\in D\},
\end{equation}
with the convention $\inf\varnothing=\infty$.

\begin{lemma}\label{lem:encounter-measurable}
The map $w\mapsto g_D(w)$ is measurable on $C(\R,\R^d)$ equipped with the topology of uniform convergence on compact sets.  The same is true when $D$ is replaced by a finite family of collars with a deterministic tie-breaking order, and the corresponding first-owner classes are measurable subsets of $\cW$.
\end{lemma}

\begin{proof}
Fix a nonempty collar union $D$ and a time $a$. For $t_0\le a$,
\[
 \{g_D\le a\}=\left\{\min_{t\in[t_0,a]}\dist(w(t),D)=0\right\}.
\]
The minimum is continuous jointly in $w$ and $t_0\le a$: uniform
convergence on a common compact interval controls the change of path,
and uniform continuity there controls the change of endpoint.
For $t_0>a$ the event is empty, as it is for an empty collar list.
The recorded start time is measurable, and the finite lists of grid
collars with their priority orders take only countably many values.
On each list, comparing the individual hitting times and applying the
recorded tie order determines the first owner measurably. This gives
joint measurability in the history and the candidate path.
\end{proof}

The record $\cH_n$ determines the scheduled test region and its deadline.
If the query reaches that deadline, it reveals the previously unexposed
atoms in the region. At either kind of stop the record includes all
simultaneous hits and the absence of any earlier hit on the tested paths.
A reaction to a discovery starts a new query, even at the same physical
time. The bounded-time tests have finite intensity by \cref{lem:local-finite},
so these rules give the measurable queries used in \cref{lem:stopped-query}.

\subsection{Local finiteness of equal-time operations}
The queue convention in Section~\ref{sec:block-construction} separates discovery from reaction even when physical time does not advance.  The following lemma identifies an infinite queue at a fixed time with infinitely many distinct infections at that time.

\begin{lemma}\label{lem:equal-time-queue}
At a fixed physical time, if the causal equal-time queue performs infinitely many infection operations, then infinitely many distinct particle labels are infected at that time.  Otherwise the equal-time queue contains only finitely many infection and block-activation operations.
\end{lemma}

\begin{proof}
Start from a reached finite record at time $t$. It contains finitely many
infectious labels and finitely many previously scheduled forcing deadlines.
Suppose only finitely many further labels become infected at $t$. An
ignition at $t$ can be triggered either by one of these new labels or by
an already infectious particle entering an uncolored block. Each trigger
has a single position $x$ throughout the queue at $t$, and its ignition
colors the uncolored blocks in the finite rectangle $U_x$. Each block
is colored at most once. The only other activations at $t$ come from
deadlines already scheduled: forcing from a newly colored block has
positive delay $\xi$. There are thus finitely many activations, and
each infection operation consumes a distinct susceptible label.
\end{proof}

Consequently, whenever only finitely many labels are infected at a reached physical time, its equal-time queue has finitely many operations. This local assertion does not imply that chronological event times are cofinal in all physical times after a possible finite accumulation.

\subsection{Stationarity of the predictable owner map}
Fixing $\cH_n$ fixes each hypothetical owner class $E_z^{(n)}$ and its
shift $t_z^{(n)}$. As in the proof of \cref{lem:predictable-owner},
that shift carries the intensity restricted to $E_z^{(n)}$ to the
intensity restricted to its shifted image. The extension agrees with
actual ownership through the next query. A discovery can change later
coloring times, so the next stage constructs its extension from the
updated record.

\subsection{Infection-stopped histories}\label{app:stopped}
The infection-stopped histories of \cref{subsec:solutions} are produced by one chronological procedure on a given input of paths and clocks: the original input, or the sewn input of \cref{subsec:inputs-sources}. We use only that, on every horizon actually reached by a stopped history, every bounded region is visited by finitely many paths during a bounded time interval.

For the original input this holds for all time by \cref{lem:local-finite}. For the sewn input, fix a cutoff $M$ and an integer horizon $n$, and consider the input up to the time at which the $M$-stopped sewn history stops, or up to $n$ if this is earlier. Only labels infected before the stopping operation are sewn, including labels infected by earlier causal operations at the same physical time, and there are fewer than $M$ of them. By \cref{prop:sewing} each is sewn finitely many times on $[0,n]$, and each of its finitely many streams is a continuous path. Every other label keeps its original path, and the original input has the visitor property. Hence the sewn input is locally finite on this stopped horizon. Intersecting over the countably many $M$ and $n$ gives one event of probability one on which every stopped sewn history runs on a locally finite input up to its stopping time. On $\{N_\alpha<\infty\}$, the $(N_\alpha+1)$-stopped history never stops, so the sewn input is locally finite on every bounded horizon; these are the horizons used in \cref{subsec:survival-argument}. On the branch where the exploration accumulates, only the stopped horizons are used, and no all-time sewn epidemic is presupposed.

As long as fewer than $m$ labels are infected, finitely many infectious paths are present, so event times do not accumulate. At one event time, only finitely many particles lie within distance $r$ of a given finite set of particles. The particles reached at that time by contact chains of length $n$ are therefore finite in number for each $n$, and the causal queue, ordered by chain length and then by a fixed measurable rule, enumerates an infinite cascade in order type $\omega$. In particular such a cascade attains every finite cutoff not attained before its time.

\begin{lemma}[Infection-stopped histories]\label{lem:stopped-records}
Fix an input of paths and clocks as above.
\begin{enumerate}[label=\textup{(\alph*)},leftmargin=2.2em,itemsep=0.2em]
\item For $m<m'$, the $m$-stopped history coincides with the $m'$-stopped history up to the step at which the latter makes its $m$th infection.
\item $N_\alpha<\infty$ if and only if there is a complete finite realization: a complete history on the given paths and clocks with finitely many infected labels, which is contact-complete against all particles for all time and has exact finite ancestry.
\item Let $h$ be a complete history on the given paths and clocks that is contact-complete and has exact finite ancestry, and let $\tau_m\in[0,\infty]$ be the time at which the $m$-stopped history stops, with $\tau_m=\infty$ if it never stops. Every label infected in the $m$-stopped history is infected in $h$ at the same time, and every label infected in $h$ at a time strictly less than $\tau_m$ is infected in the $m$-stopped history. If the cutoff interrupts a simultaneous closure at time $\tau_m$, nothing is asserted about the unprocessed labels of that closure. Consequently $N_\alpha$ equals the number of labels with finite infection time in $h$.
\end{enumerate}
\end{lemma}

\begin{proof}
Part (a) holds because the procedure does not depend on $m$ before it stops: $m$ enters only through the stopping rule.

For (c), let $r_m$ be the $m$-stopped history. In both $r_m$ and $h$ a label infected at time $b$ is infectious on $[b,D_i(b))$, determined by $b$ and its clock, so a label with the same infection time in both has the same infectious interval; it is closed at infection and open at removal. We compare the two along the event times of $r_m$.

\emph{Time zero.} In both histories the root is infected at time zero. The procedure $r_m$ processes the time-zero closure $C_0$, the set of labels reached at time zero by finite contact chains from the root. Contact completeness of $h$, applied along such a chain, infects each label of $C_0$ in $h$ by time zero, hence at time zero. Conversely, if $h$ infects a label at time zero, exact finite ancestry gives a finite transmission chain to it from the root, all of whose transmissions occur at time zero; it is therefore a contact chain at time zero, and the label lies in $C_0$. If the cutoff interrupts the processing of $C_0$, which includes the root-only case $m=1$, then $\tau_m=0$, the processed labels are infected in $h$ at time zero, and there are no infections strictly before $\tau_m$. Otherwise $r_m$ and $h$ have the same infections on $[0,0]$.

\emph{From one event to the next.} Suppose that at an event time $t_k$ the procedure $r_m$ has completely processed the closure at $t_k$ without stopping, and that $r_m$ and $h$ have the same set $I_k$ of infected labels, with the same infection times, on $[0,t_k]$. Then $I_k$ has fewer than $m$ elements. Let $t_{k+1}$ be the first time after $t_k$ at which a label of $I_k$, infectious at that time, is within distance $r$ of a label outside $I_k$, with $t_{k+1}=\infty$ if there is none. By local finiteness only finitely many labels come within distance $r$ of the finitely many paths of $I_k$ during a bounded time interval. At $t_k$ every label outside $I_k$ is at distance more than $r$ from every label of $I_k$ infectious at $t_k$, because the closure at $t_k$ is complete, and labels removed at or before $t_k$ have no later infectious contacts. By continuity, $t_{k+1}>t_k$, and if $t_{k+1}<\infty$ the infimum is attained. Removals between $t_k$ and $t_{k+1}$ produce no infections.

First, $h$ has no infection in $(t_k,t_{k+1})$. Suppose that $h$ infects a label $j\notin I_k$ at a time $b_j<t_{k+1}$. Exact finite ancestry gives a finite transmission chain from the root to $j$; its transmission times are nondecreasing and end at $b_j$, while an intermediate carrier may have been infected earlier than the transmission it passes on. The chain may pass through labels of $I_k$, but it starts in $I_k$ and ends outside, so it has a first transmission whose recipient lies outside $I_k$. Its transmitter belongs to $I_k$ and has the same infectious interval in both histories. Its time $u$ satisfies $u\le b_j<t_{k+1}$, and $u>t_k$ because the infections of $h$ on $[0,t_k]$ are exactly those of $I_k$. Thus at time $u\in(t_k,t_{k+1})$ an infectious label of $I_k$ is within distance $r$ of a label outside $I_k$, contradicting the choice of $t_{k+1}$. In particular, no infections of $h$ accumulate immediately after $t_k$.

If $t_{k+1}=\infty$, there is no further chronological event of $r_m$ that infects, $r_m$ runs for all time with the infected set $I_k$, and $h$ infects nothing outside $I_k$; the two agree for all time. If $t_{k+1}<\infty$, let $S$ be the set of labels of $I_k$ infectious at $t_{k+1}$. Carriers removed exactly at $t_{k+1}$ are excluded from $S$ in both histories, since infectious intervals are open at removal. The procedure $r_m$ processes the closure $C$ at $t_{k+1}$: the labels outside $I_k$ reached at time $t_{k+1}$ by finite contact chains from $S$. Contact completeness of $h$ along such a chain infects each label of $C$ in $h$ by time $t_{k+1}$. Such a label is not in $I_k$, and $h$ has no infection in $(t_k,t_{k+1})$, so it is infected in $h$ exactly at $t_{k+1}$. Conversely, let $h$ infect $j\notin I_k$ at $t_{k+1}$. In a finite transmission chain to $j$, the part after the first transmission leaving $I_k$ consists of transmissions at times in $[t_{k+1},t_{k+1}]$, by the preceding paragraph, starting from a label of $I_k$ infectious at $t_{k+1}$, that is, from $S$. Hence $j\in C$. Thus the infections of $h$ at time $t_{k+1}$ form exactly the set $C$.

If $r_m$ processes $C$ completely without attaining its cutoff, the two histories have the same infections on $[0,t_{k+1}]$, and the step repeats. If the cutoff interrupts the processing of $C$, then $\tau_m=t_{k+1}$. The processed labels belong to $C$ and are infected in $h$ at $t_{k+1}$, and the infections of $h$ strictly before $\tau_m$ are those of $I_k$. Each step adds at least one infected label, so there are fewer than $m$ steps. This proves the first two assertions of (c), including the case where no further event occurs.

If $h$ infects infinitely many labels, every $r_m$ attains its cutoff, since otherwise $r_m$ runs for all time with fewer than $m$ labels and agrees with $h$. If $h$ infects $k<\infty$ labels, $r_{k+1}$ never stops and its infected labels are exactly those of $h$. In both cases $N_\alpha$ is the number infected by $h$.

For (b), given a complete finite realization, part (c) shows that $N_\alpha$ is its finite number of infected labels. Conversely, if the union of the stopped histories contains only $k<\infty$ infected labels, the history with cutoff $k+1$ never stops and records their entire evolution. Any transmission to a further particle would appear in it, including one reached at the same time along a finite contact chain. Setting the infection time of every other label equal to $\infty$ gives a complete history with finitely many infected labels; it is contact-complete because every contact of an infectious particle is tested, and it has exact finite ancestry because every infection of the procedure is made along a finite chain.
\end{proof}

Parts (a) and (b) record the prefix comparison and the finite-realization criterion. Part (b) is the observation used in \cref{subsec:survival-argument}; it is applied there on the sewn input, on the horizons described before the lemma. Part (c) is an additional deduction from the same comparison arguments: the identification of $N_\alpha$ with the number of infected particles in any causal history stated in \cref{subsec:solutions}.

\subsection{Measurability of the real-time lower density}\label{app:realtime}
The lower limit over real times in \cref{thm:noncritical-herd} is a measurable quantity. Write $c_\alpha$ for its radius coefficient. On a compact time interval $[n,n+1]$ only finitely many ambient labels visit $B(0,c_\alpha(n+1))$, by Lemma~\ref{lem:local-finite}. For an integer threshold $j$, the event that at least $j$ robust labels lie in the open moving ball throughout the interval is equivalent, on this probability-one event, to existence of a finite subset $F$ of robust labels with that same property. For a given finite $F$ with $|F|\ge j$, define the continuous function
\[
 g_{F,j}(t)=\min_{J\subset F,\ |J|=j}\ \max_{i\in J}(|X_i(t)|-c_\alpha t).
\]
The property is exactly $\max_{[n,n+1]}g_{F,j}<0$. This maximum is the supremum over a countable dense time set by continuity. The union over finite $F$ is countable. For a liminf lower bound $b$, require, for each rational $0<b'<b$, that eventually every unit interval has count at least $\lceil b'(n+1)^d\rceil$ at every time in the interval. This implies liminf at least $b$; conversely a liminf at least $b$ implies these tests using any intermediate $b''\in(b',b)$ and $n^d/(n+1)^d\to1$. Thus the test is measurable in the completed original sigma-field, with a Borel representative obtained from these countable conditions. The strict open-ball condition is essential in the finite order-statistic test; simply sampling counts at rational times could miss an isolated boundary failure.

\section{Parameter order and notation}\label{app:notation}

\subsection*{Survival and cumulative growth}
For survival, fix $d\ge2$, $r>0$, any density $\lambda>0$, and an error
tolerance $\delta\in(0,1)$; in Sections~3.3 and~10 the same letter denotes instead the density of a sparse population. Work at unit range with intensity $\lambda r^d$.
With the block geometry and competing-growth constants fixed, choose the
target seed density $\bar p$ so that $\psi_d(\bar p)<\delta$. This fixes
the allowable probability $b$ of an irregular ignition stream. Choose
$L$ large enough for the geometric error bounds, then choose $\alpha_0$
so the removal-clock errors meet their bounds at this scale
(\cref{eq:pbar,eq:L-choice,eq:alpha0}). Scaling back gives the
physical block size and rate interval.

For cumulative growth assume also $\lambda<\lc(d,r)$.
The block size and the constants $c_1,\ldots,c_4$ in \cref{thm:growth}
may depend on $\delta$. They work throughout $0<\alpha<\alpha_0$,
with a favorable event $\cG_\alpha$ for each rate.

\begin{center}
\begin{tabular}{@{}p{0.24\textwidth}p{0.68\textwidth}@{}}
\toprule
Symbol & Meaning \\
\midrule
$B_z,D_z,A_z$ & block, exposure collar, and source core \\
$\tau_z$ & first coloring time of block $z$ \\
$\xi=\varepsilon L^2$ & deterministic forcing delay \\
$U_x$ & rectangle ignited when infection reaches $x$ \\
$F_z=(W_z,Q_z)$ & independent block-indexed ignition stream \\
$\Pi$ & raw marked Brownian Poisson soup \\
$\mu_\alpha$ & stationary marked path-space intensity \\
$\cP_z$ & completed independent source process for block $z$ \\
$\prin_z$ & principal source particles satisfying the backward cone \\
$h=\log\log L$ & slow scale separating local propagation from forcing \\
$T=\xi/h$ & local transmission window \\
$G_z$ & good-block certificate \\
$S=\{z:G_z^c\}$ & bad-block seed set for the SSP in \cref{sec:survival,sec:competing-growth}; elsewhere $S$ carries a subscript \\
$\beta,\rho_L,\gamma_L$ & ignition irregularity, residual block failure, geometric relay failure \\
$\mathcal C_0$ & initial contact component of the root in the outer-speed proof \\
$\kappa_d,\psi_d$ & constants/function from the SSP encapsulation theorem \\
\bottomrule
\end{tabular}
\end{center}

\subsection*{Active fronts, clearance, and herd immunity}
Fix $d\ge2$, $r>0$, and $0<\lambda<\lc(d,r)$. At unit
range with intensity $\lambda r^d$, choose $\varepsilon$ small. As $L$
grows, the failure probability of the strengthened construction event
$\mathcal E_{\widetilde\alpha}$ tends to zero uniformly over the window
$L^{-(d+4)}\le\widetilde\alpha\le2^{d+4}L^{-(d+4)}$.
For a given small physical rate $\alpha$, put $\widetilde\alpha=\alpha r^2$
and take $L=\lceil\widetilde\alpha^{-1/(d+4)}\rceil$. At this scale the
last-visit tail is uniform in the block and delay, with constants that
may depend on $L$ and the normalized rate (\cref{thm:ext-main}).

With $L$ and $\widetilde\alpha$ fixed, choose the preparation radius $R$
large enough that failed tests cost only a small fraction of the
preparation frequency $p_R$ (\cref{subsec:permanent-centre}). The
resulting event $\mathsf A_\alpha$ in \cref{thm:active-annulus} is expressed on
the original labeled histories at physical range $r$. Its inner and outer
speeds $c_\alpha,C_\alpha$ and density bound $b_\alpha$ may depend on the rate.

Four favorable events appear below the threshold and above it, and they should not be confused: the cumulative-growth event $\cG_\alpha$ of \cref{thm:growth}, with constants fixed before $\alpha$; the strengthened construction event $\mathcal E_\alpha$ of \cref{thm:ext-main}, internal to the proofs of Section~11 and defined for rates in the window tied to $L$, which carries the last-visit and trace estimates; the annulus event $\mathsf A_\alpha$ of \cref{thm:active-annulus}; and the protection event $\mathsf H_\alpha$ of \cref{thm:noncritical-herd}, which above the threshold is built from the reservoir construction of \cref{sec:super-result}.

\begin{center}
\begin{tabular}{@{}p{.24\textwidth}p{.68\textwidth}@{}}
\toprule
Symbol & Meaning \\
\midrule
$\mathcal A(t)$ & positions of currently infectious particles \\
$H(t)$ & closure of positions visited while infectious through time $t$ \\
$F_L(t)$ & filled block trace (\cref{eq:filled-trace}) \\
$\mathcal C(t)$ & union of blocks colored by $t$, including by forcing (\cref{prop:ext-trace-color}) \\
$\Lambda_z,\Upsilon_z$ & last infection birth in, and last active visit to, $B_z$ \\
$\mathcal O_z$ & source trajectories visiting $D_z$ by age $d\xi$, including all actual raw owners (\cref{eq:ext-Hplus}) \\
$S_{\rm c}=L^{2+\omega}$ & covering time for depletion, with exponent $0<\omega<1/(100d)$ \\
$m_L=\lfloor c_*L^d\rfloor$ & guaranteed size of an amplified cohort; $m_L-1\ge c_*L^d/2$ \\
$R_{\rm box}=L^{1-1/d}$ & mesoscopic half-side in the amplification lemma; the boxes $Q_j$ have side $2R_{\rm box}$ \\
$K=L^{d+5}$ & deadline by which a successful source's drivers end \\
$\mathsf b_z,\mathsf n_z$ & exceptional-source flag and its total packet count \\
$\sigma_s=\tau_z+s/2$ & physical restart for the last-visit estimate \\
$S_R=R^{4/3},\ U=S_R/2$ & preparation and refuge times in the herd-immunity proof \\
$T_{z,s}=\lceil\tau_z+s/2\rceil$ & integer restart for the herd-immunity trials \\
\bottomrule
\end{tabular}
\end{center}
The scales of the subcritical construction are collected in \cref{tab:scales}.

\subsection*{The reservoir above the threshold}
Fix $d\ge2$, $r>0$ and $\lambda>\lc(d,r)$, and an intermediate intensity $\lc(d,r)<\lambda_0<\lambda$. The parameters of \cref{sec:super-result} are chosen in the following order. First the block side $a$ of the reservoir geometry, by the Penrose finite-box input, so that a good block is reliable enough for the Peierls estimates; it is fixed independently of $\alpha$. Then the removal rate $\alpha$, small; with it are tied
\[
 k_{\max}=\lfloor\alpha^{-1/4}\rfloor,\qquad \ell=\alpha^{-1/2},\qquad A=k_{\max}+\ell,
\]
the activation horizon, the infectious duration of the reservoir after its last candidate activation, and their sum, together with the certification time $T=A+P\alpha^{-1}\log(1/\alpha)$, where $P=100(d+1)$, and the search radius $B_\alpha=4\ell$ for safe representatives. Finally the refuge radius $R$ is chosen large, with $S_R=R^{4/3}$ and $m_R=\lceil R^{1/10}\rceil$ as in \cref{A:sec:preparation}.

\begin{center}
\begin{tabular}{@{}p{.24\textwidth}p{.68\textwidth}@{}}
\toprule
Symbol & Meaning \\
\midrule
$\lambda_0$ & intensity of the mark-free reservoir, $\lc(d,r)<\lambda_0<\lambda$ \\
$a$ & side of the reservoir blocks; $\mathfrak X$ and $\mathfrak S$ are the exceptional and safe sets of sites \\
$k_{\max},\ \ell,\ A$ & activation horizon, reservoir duration, and $A=k_{\max}+\ell$ \\
$F_k$ & the root meets the infinite reservoir component at integer time $k$ \\
$T,\ P$ & certification time and the exponent $P=100(d+1)$ in it \\
$B_\alpha=4\ell$ & search radius for safe representatives \\
$x_z=az,\ R,\ S_R=R^{4/3}$ & fixed tag center, refuge radius, and protection window $[0,T+S_R]$ \\
$F_U$ & finite set of labels whose inclusion in a core gives protection of the tag through $U$ \\
\bottomrule
\end{tabular}
\end{center}

\subsection*{Terminology}
A \emph{source} (or packet) is the independent particle process attached to a block in \cref{sec:sources}. A \emph{driver} of a label is the source path that carries it at a given time, and a driver is \emph{private} when it is a continuation not shared with the rest of the population (\cref{subsec:lc-routes}). A \emph{witness} is a particle used to infect a target in the depletion argument; a removal is \emph{certified} when a finite chain of contacts with infectious particles forces it in every contact-complete history (\cref{A:lem:removed}). A \emph{refuge} is the prepared configuration of \cref{subsec:permanent-centre}, and its \emph{tag} is the particle that is protected.

\section{Formal verification}\label{app:correspondence}

The accompanying Lean development is available in the pinned
\href{https://github.com/amirsepehri/brownian-sir-lean/tree/7ed861a18b01c0aa15fb359e45beea3da48807f8}{\texttt{trilogy-\allowbreak{}verification-v1}} release (commit
\href{https://github.com/amirsepehri/brownian-sir-lean/tree/7ed861a18b01c0aa15fb359e45beea3da48807f8}{\texttt{7ed861a}}).
The \href{https://github.com/amirsepehri/brownian-sir-lean/blob/7ed861a18b01c0aa15fb359e45beea3da48807f8/BrownianSIR/PaperI.lean}{Paper I import} collects the formal development;
the repository includes the source code, fixed toolchain and build instructions.
The recorded axiom dependencies of the indexed declarations are
\texttt{propext}, \texttt{Classical.choice} and \texttt{Quot.sound}.
Mathematical hypotheses appear in the theorem types rather than in this list of axioms.

\emph{Principal results.}
Table~\ref{tab:crosswalk} gives the main entry points into the formal proofs,
with links to their declarations.
Some conclusions are obtained by combining formal results or
identifying equivalent representations of the physical model.
The
\href{https://github.com/amirsepehri/brownian-sir-lean/blob/7ed861a18b01c0aa15fb359e45beea3da48807f8/verification/index.json}{statement inventory}
is indexed by the numbering of
\href{https://arxiv.org/abs/2612.10581v1}{arXiv:2612.10581v1};
the accompanying supplementary crosswalk records the correspondence
with the present numbering for all 64 entries.

\begin{table}[htbp]
\centering\small
\setlength{\tabcolsep}{4pt}
\renewcommand{\arraystretch}{1.18}
\begin{tabular}{@{}>{\raggedright\arraybackslash}p{0.25\linewidth}>{\raggedright\arraybackslash}p{0.71\linewidth}@{}}
\toprule
Result & Principal Lean declarations \\
\midrule

Theorem~\ref{thm:main}\newline Survival &
\href{https://github.com/amirsepehri/brownian-sir-lean/blob/7ed861a18b01c0aa15fb359e45beea3da48807f8/BrownianSIR/ManuscriptSurvivalRealParameters.lean#L23}
{\texttt{manuscript\_main\_survival\_real}} \\

Theorem~\ref{thm:growth}\newline Cumulative growth &
\href{https://github.com/amirsepehri/brownian-sir-lean/blob/7ed861a18b01c0aa15fb359e45beea3da48807f8/BrownianSIR/ManuscriptUniformRangeGrowth.lean#L8}
{\texttt{manuscript\_fixed\_labels\_uniform\_range\_growth}}\newline
\href{https://github.com/amirsepehri/brownian-sir-lean/blob/7ed861a18b01c0aa15fb359e45beea3da48807f8/BrownianSIR/ManuscriptBallisticGrowth.lean#L10}
{\texttt{manuscript\_original\_ballistic\_growth}} \\

Theorem~\ref{thm:active-annulus}\newline Active annulus &
\href{https://github.com/amirsepehri/brownian-sir-lean/blob/7ed861a18b01c0aa15fb359e45beea3da48807f8/BrownianSIR/HerdImmunityTheorem11.lean#L74}
{\texttt{herd\_immunity\_theorem\_1\_1}} \\

Theorem~\ref{thm:noncritical-herd}\newline Robust herd immunity &
\href{https://github.com/amirsepehri/brownian-sir-lean/blob/7ed861a18b01c0aa15fb359e45beea3da48807f8/BrownianSIR/PublicationRobustSubcritical.lean#L281}
{\texttt{subcritical\_robust\_herd\_family}}\newline
\href{https://github.com/amirsepehri/brownian-sir-lean/blob/7ed861a18b01c0aa15fb359e45beea3da48807f8/BrownianSIR/PublicationA4PenroseEndpoint.lean#L114}
{\texttt{noncritical\_robust\_herd\_of\_unit\_penrose}}\newline
\href{https://github.com/amirsepehri/brownian-sir-lean/blob/7ed861a18b01c0aa15fb359e45beea3da48807f8/BrownianSIR/PublicationA4PenroseEndpoint.lean#L77}
{\texttt{a4\_on\_prescribed\_original\_models}}\newline
\href{https://github.com/amirsepehri/brownian-sir-lean/blob/7ed861a18b01c0aa15fb359e45beea3da48807f8/BrownianSIR/PublicationA4OriginalTransfer.lean#L74}
{\texttt{a4\_tagged\_refuges\_density}} \\

Theorem~\ref{thm:tlogt}\newline Every-survivor growth &
\href{https://github.com/amirsepehri/brownian-sir-lean/blob/7ed861a18b01c0aa15fb359e45beea3da48807f8/BrownianSIR/PaperAdditionSurvivorGrowth.lean#L89}
{\texttt{paper\_original\_subcritical\_survivor\_growth}} \\

Proposition~\ref{prop:radius-lower}\newline Spatial lower bounds &
\href{https://github.com/amirsepehri/brownian-sir-lean/blob/7ed861a18b01c0aa15fb359e45beea3da48807f8/BrownianSIR/PaperAdditionSurvivorRadius.lean#L92}
{\texttt{paper\_original\_subcritical\_survivor\_radius}} \\

Proposition~\ref{prop:radius-log}\newline Repeated excursions &
\href{https://github.com/amirsepehri/brownian-sir-lean/blob/7ed861a18b01c0aa15fb359e45beea3da48807f8/BrownianSIR/PublicationSurvivorExcursionRadius.lean#L92}
{\texttt{original\_survivor\_sharp\_excursion}} \\

\bottomrule
\end{tabular}
\caption{Entry points to the formal proofs of the principal results.
The supercritical part of Theorem~\ref{thm:noncritical-herd}
uses the Penrose premise described below.}
\label{tab:crosswalk}
\end{table}

\emph{Mathematical inputs.}
For the principal conclusions the explicit external published premise
is Penrose's finite-box limit (Proposition~10.13, in the unit-radius
form stated in Section~12.1), used on the strictly supercritical side
of Theorem~\ref{thm:noncritical-herd}.
At every strictly supercritical intensity, a cube of side $u$
contains a component coming within $1/2$ of every face,
with every other component of diameter at most $u/9$,
with probability tending to one.
The subcritical conclusions do not use this premise.

The formal proofs establish competing-growth estimates in place of
the Dauvergne--Sly inputs (I1)--(I5), and obtain the no-removal
outer bound independently of Hartarsky and Lichev.
They establish the required conditional Poisson remainder without
the general stopping-set theorem of Last, Peccati and Yogeshwaran,
as well as the lattice boundary connectivity and uniqueness of
the infinite Gilbert component when it exists.
The formal activation argument uses Brownian increments in place of
the encounter estimate in Lemma~\ref{A:lem:activate}.

\end{document}